\documentclass[11pt]{article}

\usepackage[margin=1in]{geometry}
\usepackage{amsmath,amssymb,amsthm,mathtools}
\usepackage{microtype}
\usepackage{booktabs}
\usepackage[compact]{titlesec}
\usepackage{enumitem}
\usepackage{tikz}
\usetikzlibrary{positioning,calc,arrows.meta}
\usepackage{xcolor}
\usepackage{hyperref}
\hypersetup{colorlinks=true,linkcolor=blue!55!black,citecolor=blue!55!black,urlcolor=blue!55!black}
\hypersetup{pdftitle={Maximum Rectilinear and Pseudolinear Crossing Numbers: Complexity, Separation, and Coordinate Bounds},pdfauthor={Sammy Bald}}

\newtheorem{theorem}{Theorem}[section]
\newtheorem{lemma}[theorem]{Lemma}
\newtheorem{corollary}[theorem]{Corollary}
\newtheorem{proposition}[theorem]{Proposition}

\theoremstyle{definition}

\newcommand{\ER}{\exists\mathbb{R}}
\newcommand{\maxrcr}{\operatorname{max-\overline{cr}}}
\newcommand{\ind}{\mathbf{1}}
\newcommand{\side}{\operatorname{side}}

\newcommand{\maxpcr}{\operatorname{max-\widetilde{cr}}}
\newcommand{\maxcr}{\operatorname{max-cr}}
\title{\textbf{Maximum Rectilinear and Pseudolinear\\Crossing Numbers:\\Complexity, Separation, and Coordinate Bounds}}
\author{Sammy Bald}
\date{December 29, 2026}
\usepackage{etoolbox}
\makeatletter
\patchcmd{\l@section}{\addvspace{1.0em \@plus\p@}}{\addvspace{.45em \@plus\p@}}{}{\errmessage{toc patch failed}}
\makeatother

\begin{document}
\maketitle

\begin{abstract}
The maximum rectilinear crossing number of a graph is the maximum number of edge crossings over all its straight-line drawings. We prove that the corresponding decision problem is $\ER$-complete, even on connected $2$-degenerate $N$-vertex graphs of girth at least $N^{1/2-\varepsilon}$ for any fixed rational $\varepsilon>0$. The analogous problem for pseudolinear drawings, whose edges extend to an arrangement of pseudolines, is NP-complete. Both problems, and the one for straight-line drawings with vertices in convex position, are NP-hard even on connected planar bipartite graphs of treewidth two and on connected cubic graphs, and even on the latter class none of the three maximization problems admits a polynomial-time approximation scheme unless $\mathrm P=\mathrm{NP}$. We also give an explicit separation: a $1{,}164$-vertex graph whose pseudolinear maximum exceeds its rectilinear maximum by at least $104$. Given the hardness results, we turn to approximation: for simple unweighted graphs, we provide a randomized polynomial-time algorithm with expected ratio $11/25$ for both maxima, to our knowledge the first general improvement on the ratio $1/3$ of random convex drawings.

Finally, we study how many bits the coordinates of an optimal drawing need. We construct unweighted $N$-vertex graphs for which every optimal straight-line drawing with rational coordinates needs $2^{\Omega(N^{2/3})}$ bits in some coordinate. The same holds on these graphs for every such drawing with crossing count within relative error $c/(N^{4/3}\log^2 N)$ of the maximum, for some $c>0$. With positive integer edge weights, the bound becomes $2^{\Omega(N)}$ bits, even on sparse graphs and within relative error $c/(N^2\log^2 N)$. This matches the general $2^{O(N)}$ upper bound. In both cases, if the allowed error is a factor of order $\log N$ larger, the same graphs have drawings with $O(\log N)$ bits per coordinate.
\end{abstract}

\noindent\textbf{Use of AI:} This work made extensive use of GPT, Claude and Gemini models, with the major mathematical advances made by GPT models. Claude and Gemini models contributed further arguments and simplifications, as well as independent proof checks. Much of the Lean formalization was written with Claude and GPT models. The author takes full responsibility for the content of the paper.

\clearpage
{\small
\setcounter{tocdepth}{2}
\tableofcontents
}
\clearpage

\section{Introduction}\label{sec:intro}
\suppressfloats

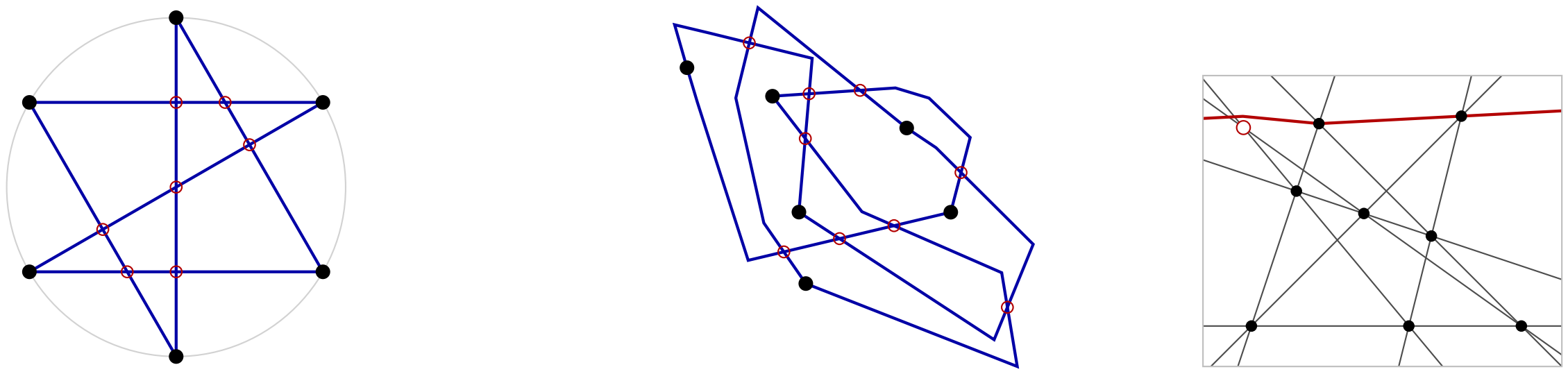
\begin{figure}[t]
\centering
\begin{tikzpicture}[scale=0.95,vtx/.style={circle,fill,inner sep=1.4pt},cr/.style={circle,draw=red!70!black,inner sep=1.1pt}]
\draw[gray!35] (0,0) circle (1.70);
\draw[thick,blue!65!black] (0.000,1.700) -- (1.472,-0.850);
\draw[thick,blue!65!black] (1.472,-0.850) -- (-1.472,-0.850);
\draw[thick,blue!65!black] (-1.472,-0.850) -- (1.472,0.850);
\draw[thick,blue!65!black] (1.472,0.850) -- (-1.472,0.850);
\draw[thick,blue!65!black] (-1.472,0.850) -- (0.000,-1.700);
\draw[thick,blue!65!black] (0.000,-1.700) -- (0.000,1.700);
\node[cr] at (0.736,0.425) {};
\node[cr] at (0.491,0.850) {};
\node[cr] at (-0.491,-0.850) {};
\node[cr] at (0.000,-0.850) {};
\node[cr] at (-0.736,-0.425) {};
\node[cr] at (0.000,0.000) {};
\node[cr] at (0.000,0.850) {};
\node[vtx] at (0.000,1.700) {};
\node[vtx] at (1.472,0.850) {};
\node[vtx] at (1.472,-0.850) {};
\node[vtx] at (0.000,-1.700) {};
\node[vtx] at (-1.472,-0.850) {};
\node[vtx] at (-1.472,0.850) {};
\node at (0,-2.4) {(a) straight, $7$ crossings};
\draw[thick,blue!65!black] (5.982,0.912) -- (7.215,0.995) -- (7.552,0.893) -- (7.965,0.498) -- (7.770,-0.252);
\draw[thick,blue!65!black] (7.770,-0.252) -- (5.738,-0.735) -- (5.390,0.346) -- (5.228,0.852) -- (5.124,1.198);
\draw[thick,blue!65!black] (5.124,1.198) -- (5.000,1.629) -- (5.344,1.547) -- (6.380,1.292) -- (6.247,-0.251);
\draw[thick,blue!65!black] (6.247,-0.251) -- (8.205,-1.531) -- (8.597,-0.574) -- (7.623,0.395) -- (7.328,0.593);
\draw[thick,blue!65!black] (7.328,0.593) -- (5.836,1.800) -- (5.614,0.894) -- (5.895,-0.360) -- (6.316,-0.968);
\draw[thick,blue!65!black] (6.316,-0.968) -- (8.437,-1.800) -- (8.281,-0.859) -- (6.879,-0.247) -- (5.982,0.912);
\node[cr] at (6.349,0.937) {};
\node[cr] at (7.873,0.146) {};
\node[cr] at (6.861,0.971) {};
\node[cr] at (6.654,-0.517) {};
\node[cr] at (6.096,-0.650) {};
\node[cr] at (7.201,-0.387) {};
\node[cr] at (5.749,1.447) {};
\node[cr] at (6.311,0.487) {};
\node[cr] at (8.338,-1.206) {};
\node[vtx] at (5.982,0.912) {};
\node[vtx] at (7.770,-0.252) {};
\node[vtx] at (5.124,1.198) {};
\node[vtx] at (6.247,-0.251) {};
\node[vtx] at (7.328,0.593) {};
\node[vtx] at (6.316,-0.968) {};
\node at (6.8,-2.4) {(b) simple topological, $9$ crossings};
\begin{scope}
\clip (10.300,-1.800) rectangle (13.900,1.119);
\draw[black!70] (-0.983,-1.394) -- (25.183,-1.394);
\draw[black!70] (-0.983,4.034) -- (25.183,-4.688);
\draw[black!70] (-0.904,-13.083) -- (24.581,12.402);
\draw[black!70] (6.889,-13.083) -- (15.384,12.402);
\draw[black!70] (9.443,-13.083) -- (15.814,12.402);
\draw[black!70] (22.107,-13.083) -- (0.869,12.402);
\draw[black!70] (25.183,-13.083) -- (-0.302,12.402);
\draw[black!70] (-0.983,8.947) -- (25.183,-9.743);
\draw[red!70!black,thick] (21.906,1.187) -- (12.892,0.712) -- (11.463,0.637) -- (10.700,0.710) -- (1.686,0.236);
\end{scope}
\draw[gray!50] (10.300,-1.800) rectangle (13.900,1.119);
\node[vtx,inner sep=1.1pt] at (10.786,-1.394) {};
\node[vtx,inner sep=1.1pt] at (12.365,-1.394) {};
\node[vtx,inner sep=1.1pt] at (13.494,-1.394) {};
\node[vtx,inner sep=1.1pt] at (12.591,-0.491) {};
\node[vtx,inner sep=1.1pt] at (11.914,-0.265) {};
\node[vtx,inner sep=1.1pt] at (11.237,-0.040) {};
\node[vtx,inner sep=1.1pt] at (12.892,0.712) {};
\node[vtx,inner sep=1.1pt] at (11.463,0.637) {};
\node[circle,draw=red!70!black,fill=white,inner sep=1.3pt] at (10.706,0.597) {};
\node at (12.100,-2.4) {(c) nonstretchable};
\end{tikzpicture}
\caption{Drawing models. (a) A straight-line drawing of the six-cycle $C_6$ with $7$ crossings (circled), the maximum for both straight-line and pseudolinear drawings (Section~\ref{sec:discussion}). (b) A simple topological drawing of $C_6$ in which every two nonadjacent edges cross, so $\maxcr(C_6)=9$. (c) A nonstretchable arrangement of nine pseudolines: eight lines of a Pappus configuration and one bent line (red), which passes through two of the three points that Pappus's theorem makes collinear but misses the third (hollow). The lines continue beyond the frame, and every two cross exactly once.}
\label{fig:c6}
\end{figure}

How many pairs of edges of a fixed graph can be made to cross? The answer depends on the drawing model. Write $\maxrcr(G)$ for the maximum in a straight-line drawing, $\maxpcr(G)$ for the maximum in a pseudolinear drawing, and $\maxcr(G)$ for the maximum in a simple topological drawing. A pseudolinear drawing permits curved edges, but requires them to extend to an arrangement in which every pair of supporting pseudolines meets exactly once. These models satisfy
\[
 \maxrcr(G)\le\maxpcr(G)\le\maxcr(G).
\]
We determine the complexity of the first two threshold problems, approximate both maxima in polynomial time, show that they can differ, and bound the coordinate precision that the straight-line model can force. Figure~\ref{fig:c6} compares the three models.

The class $\ER$ consists of the problems that reduce in polynomial time to deciding whether an existential formula is true, where the formula is built from polynomial equalities and inequalities with integer coefficients and real variables. It is known that $\mathrm{NP}\subseteq\ER\subseteq\mathrm{PSPACE}$, and both inclusions are conjectured to be strict~\cite{Schaefer2010,SchaeferCardinalMiltzow2026}.

Ringel and Gr\"unbaum introduced the topological maximum crossing number; Gr\"unbaum also introduced its rectilinear variant~\cite{Ringel1964,Grunbaum1972,SchaeferSurvey}. Bald et al.~\cite{BaldJohnsonLiu2016} proved rectilinear NP-hardness via a MaxCut reduction and observed membership in $\ER$. Chimani et al.~\cite{ChimaniEtAl2018} strengthened this to APX-hardness and proved NP-completeness for the topological problem. Rectilinear NP membership remained open; the compendium preprint lists it as CG-Open6~\cite{SchaeferCardinalMiltzowPreprint}.

\begin{theorem}\label{thm:main}
\textup{\textsc{Maximum Rectilinear Crossing Number}} is $\ER$-complete.
\end{theorem}

Thus this problem, MRCN for short, belongs to NP if and only if $\mathrm{NP}=\ER$. The weighted version, in which each edge has a positive integer weight and a crossing counts the product of the two weights, is $\ER$-complete too (Corollary~\ref{cor:weighted}), even at maximum degree $18$ (Corollary~\ref{cor:weighted-bounded}). Without weights, the hard instances can still be taken sparse and locally tree-like.

\begin{theorem}[Large girth]\label{thm:girth}
For every fixed rational $\varepsilon>0$, \textup{\textsc{Maximum Rectilinear Crossing Number}} is $\ER$-complete on connected $2$-degenerate graphs with $N$ vertices and girth at least $N^{1/2-\varepsilon}$. Moreover, for every fixed $g$ it is $\ER$-complete on connected $2$-degenerate graphs of girth at least $g$.
\end{theorem}

Hardness holds for every real $\varepsilon>0$. Rationality is used only for membership, since it makes the class decidable. The proof in Appendix~\ref{sec:girth-proof} replaces the weights of a compact weighted encoding by parallel paths and pendant stars. Each path has odd length, so it rewards the same side relations as the edge it replaces. NP-hardness alone on such classes was within reach of known arguments. Replacing every edge of a MaxCut instance by a path with $2k+1$ edges raises the maximum cut by exactly $2k$ per edge. The reductions of Bald et al.~\cite{BaldJohnsonLiu2016} and Chimani et al.~\cite[Theorem~2]{ChimaniEtAl2018} then give NP-hardness on $2$-degenerate graphs of large girth, but their outputs are disconnected. Theorem~\ref{thm:girth} yields $\ER$-hardness even on connected graphs.

\begin{theorem}[Cubic and subcubic graphs]\label{thm:npcomplete}
On each of the following two classes, convex and pseudolinear threshold decision are NP-complete and rectilinear threshold decision is NP-hard: connected cubic graphs, and connected subcubic graphs with exactly two vertices of degree two and all others of degree three. The latter graphs are $2$-degenerate. In both classes, none of the three optimization problems admits a polynomial-time approximation scheme unless $\mathrm P=\mathrm{NP}$.
\end{theorem}

In particular, none of the three problems admits a polynomial-time approximation scheme on general graphs unless $\mathrm P=\mathrm{NP}$. Corollary~\ref{cor:approx} gives explicit ratios there. For pseudolinear drawings the corresponding minimization problem is NP-complete~\cite[Theorem~1]{HernandezLeanosSalazar2017}, and the model graphs used there already provide polynomial certificates~\cite[Lemma~6]{HernandezLeanosSalazar2017}; Proposition~\ref{prop:abstract} expresses the objective directly in terms of chirotopes. For Theorem~\ref{thm:npcomplete} we reduce \textsc{3SAT} to MaxCut on cubic graphs (Lemma~\ref{lem:sat-cubic}) and then pass from cuts to crossings with a cubic separator.

On the positive side, how much of the maximum can be guaranteed in polynomial time? In a random convex drawing every pair of independent edges crosses with probability $1/3$~\cite{Verbitsky2008}, and Bald et al.~\cite{BaldJohnsonLiu2016} derandomized the resulting ratio $1/3$. Better ratios were known only in special cases, such as planar triangulations~\cite{KangEtAl2008} and graphs given with a $3$-coloring~\cite{KangEtAl2008,ChimaniEtAl2018}. We give a polynomial-time algorithm with ratio $11/25$ for every simple unweighted graph, for both the rectilinear and the pseudolinear maximum (Proposition~\ref{prop:gw-convex}). To our knowledge, this is the first ratio above $1/3$ for all graphs. The algorithm combines an approximate maximum cut with random vertex orders, and standard methods derandomize it. It returns a convex drawing, and some convex drawing always has at least half of the pseudolinear maximum (Proposition~\ref{prop:bitonic}).

NP-hardness in all three models also holds on connected planar bipartite graphs of treewidth two (Theorem~\ref{thm:planar}), via a reduction that forces two vertex orders rather than a large cut. Although a convex drawing is optimal on every graph produced by that reduction, the convex and rectilinear optima can differ in general: Chimani et al.~\cite[Section~3]{ChimaniEtAl2018} constructed graphs whose rectilinear maximum exceeds the convex one, disproving a conjecture of Alpert, Feder and Harborth~\cite{AlpertFederHarborth2009}.

Can the pseudolinear and rectilinear optima differ? For the \emph{minimum} number of crossings, Schaefer suggested in the 2013 edition of~\cite{SchaeferSurvey} that a nonstretchable arrangement should lead to such a graph, and Hern\'andez-V\'elez, Lea\~nos and Salazar proved it~\cite[Theorem~3]{HernandezLeanosSalazar2017}. We establish the corresponding separation for the maximum using an explicit graph. To our knowledge, this is the first such separation. Pilz and Welzl~\cite{PilzWelzl2018} exhibit point sets whose set of crossing segment pairs is dominated by that of another abstract order type, but by that of no other realizable one. This domination result does not yield a graph on which the two maxima differ.

\begin{theorem}[Strict separation]\label{thm:separation}
There is a graph $G$ with $1{,}164$ vertices and $41{,}597$ edges such that
\[
 \maxpcr(G)\ge\maxrcr(G)+104.
\]
The same gap holds between the maximum of its crossing objective over abstract order types and the maximum over realizable order types.
\end{theorem}

Both the rectilinear hardness proof and this separation use a common sidedness encoding. Each logical line is represented by a dense bipartite core; pairs of reader edges test which side contains a shared witness vertex. Missing core crossings pay for excess reader crossings, so a drawing reaching the threshold must realize the prescribed signs. Complete cell signs encode stretchability; Ringel's nonstretchable arrangement~\cite{Ringel1956,FelsnerGoodman2017} supplies the separation.

For coordinate complexity, we encode a repeated-squaring calculation: three join--intersection operations square a projective coordinate, and each step forces the next input to exceed that square. Arranging the dependencies in a binary tree with bypasses lets the calculation skip a damaged branch, and we spend more vertices on the few tests whose failure could make it bypass many steps.

\begin{theorem}[Precision of near-optimal drawings]\label{thm:coordinates}
There are constants $c,c'>0$ and infinite families of graphs of order $N$ with the following properties. Every rational straight-line drawing with score at least $(1-\delta)$ times the optimum needs the indicated number of bits in some coordinate:
\[
\begin{array}{lcc}
\text{graph family}&\delta&\text{required bits}\\ \hline
\text{unweighted}&c/(N^{4/3}\log^2 N)&2^{c'N^{2/3}}\\[2pt]
\text{positive integer weights}&c/(N^2\log^2 N)&2^{c'N}.
\end{array}
\]
The weighted graphs have $O(N)$ edges and weights $O(N^2)$. Both conclusions also hold at specified attainable thresholds.
\end{theorem}

The weighted exponent matches the universal $2^{O(N)}$-bit upper bound~\cite{GoodmanPollackSturmfels1989}, and the weighted lower bound already holds at maximum degree $18$ (Appendix~\ref{sec:bounded-degree}). On the families of the theorem we determine, up to constant factors, the relative loss needed to draw on a polynomial grid (Theorem~\ref{thm:transition}). In contrast, for \emph{every} graph such a grid suffices for half the pseudolinear maximum (Appendix~\ref{sec:grid-half}).

\paragraph{Formal verification.}
Every numbered statement in this paper has a counterpart in our Lean~4 formalization, which uses the library Mathlib. The code is available at \url{https://github.com/samuelBB/MRCN_lean}. The file \texttt{docs/RESULTS.md} there lists the Lean theorems for each statement and notes where they differ from the printed version. Theorems~\ref{thm:separation}, \ref{thm:coordinates} and~\ref{thm:transition} and Proposition~\ref{prop:abstract} are proved there without cited results, the precision bounds with explicit constants. For the completeness and hardness theorems, Lean checks the reductions, the membership proofs and their polynomial running time on multitape Turing machines. Only the hardness of the source problems is cited: simple stretchability for the $\ER$ results, \textsc{3SAT} and its gap version for Theorem~\ref{thm:npcomplete}, the MaxCut gap for Corollary~\ref{cor:approx}, and feedback arc set for Theorem~\ref{thm:planar}. Mathlib has no complexity classes, so the formalization defines polynomial time, NP and $\ER$ itself.

In a few places, the formalization covers less than the paper. For Proposition~\ref{prop:gw-convex}, the guarantee of the cut algorithm is a hypothesis and the running time is an explicit step count. For Corollary~\ref{cor:weighted-bounded}, Lean proves the bounds on degrees and weights for the outputs of the reduction, but it has no test of whether an arbitrary input satisfies them. The recognition of the graph class in Theorem~\ref{thm:planar}, the time to encode a general partial specification in Propositions~\ref{prop:dense-encoding} and~\ref{prop:weighted-compact}, and the routine last step from a gap problem to hardness of approximation in Theorem~\ref{thm:npcomplete} and Corollary~\ref{cor:approx} are not formalized either. Neither are most remarks outside the numbered statements.

For Lemma~\ref{lem:robust-source}, Lean proves the version needed for the coordinate lower bounds, with a different table of signs. There every retained line passes through two rational points of bounded height, which in the graph applications are vertices of the drawing. The global estimate assumes that the deleted vertices have total cost less than $r$, and it bounds the last recovered value by a product of two ratios of distances between intersection points. For Theorem~\ref{thm:transition}, where the deleted cost may exceed $r$, Lean instead applies a local estimate along a surviving path in a band of levels. The general statement about the span of the retained lines is not formalized. Some other formal proofs, such as those of Proposition~\ref{prop:abstract} and Lemma~\ref{lem:dense-completeness}, reach the same statement by a different route.

\paragraph{Roadmap.}
Section~\ref{sec:pseudolinear} contains the results on NP: membership for pseudolinear drawings (Section~\ref{sec:abstract}), Theorem~\ref{thm:npcomplete} and hardness of approximation on general graphs (Section~\ref{sec:np}), and hardness on planar bipartite graphs (Section~\ref{sec:planar}). Section~\ref{sec:dense} encodes sides of lines as crossings. Section~\ref{sec:hardness} uses this encoding to prove Theorem~\ref{thm:main} (Section~\ref{sec:er-complete}) and Theorem~\ref{thm:separation} (Section~\ref{sec:separation}). Section~\ref{sec:approx} gives the approximation algorithm. Section~\ref{sec:coord-framework} treats coordinate precision: the upper bound (Section~\ref{sec:coord-upper}), Theorem~\ref{thm:coordinates} (Section~\ref{sec:precision-proof}) and intermediate accuracies (Section~\ref{sec:intermediate}). Section~\ref{sec:discussion} lists open problems.

Theorem~\ref{thm:girth} is proved in Appendix~\ref{sec:girth-proof}, after the weighted problem at bounded degree (Appendix~\ref{sec:bounded-degree}). Appendix~\ref{sec:robust-source-proof} constructs the repeated squaring, Appendix~\ref{sec:small-coordinates} gives the drawings with small coordinates, Appendix~\ref{sec:ringel-data} contains the arrangement and the data for Theorem~\ref{thm:separation}, and Appendix~\ref{sec:cubic-gadget} reduces \textsc{3SAT} to MaxCut on cubic graphs.

\section{Preliminaries}\label{sec:prelim}

\subsection{Drawings, threshold problems and encodings}\label{sec:drawings}

For a positive integer $k$, write $[k]=\{1,\ldots,k\}$, and let $\ind\{P\}$ be the indicator of a proposition $P$. We use $\log$ to base two.

\paragraph{Graphs and drawings.}
All graphs are finite and simple. A graph is \emph{subcubic} if its maximum degree is at most three, and \emph{$2$-degenerate} if every nonempty subgraph has a vertex of degree at most two. Vertices are distinct points and edges are simple arcs with no vertex in their interiors. A \emph{proper crossing} is a transverse intersection in the interiors of both edges; adjacent edges are never counted. A \emph{simple topological drawing} has at most one common point for any two edges, including a shared endpoint, and no tangencies between independent edges. A \emph{convex drawing} places all vertices in strictly convex position and draws edges straight, so crossings correspond to alternating endpoints in the cyclic order. We use sufficiently general position whenever needed: all existing proper crossings persist under sufficiently small perturbations.

\paragraph{Pseudolinear drawings.}
Fix a closed round disk $\mathbb D$ centered at the origin. A \emph{pseudoline} is a simple arc in $\mathbb D$ whose ends are antipodal points of the boundary circle and whose other points lie in the interior. Two pseudolines \emph{meet once} if either their end pairs differ and they have exactly one common interior point, or their end pairs coincide and they have no common interior point. In the second case they are \emph{parallel}. A \emph{pseudoline arrangement} is a finite family of pseudolines in which every two meet once. A drawing is \emph{pseudolinear} if it lies in the interior of $\mathbb D$ and its edges extend to the members of a pseudoline arrangement, with a different member for each edge~\cite{HernandezLeanosSalazar2017}. The pseudoline containing an edge is its \emph{support}.

A straight-line drawing in which no two edges lie on a common line is pseudolinear. Indeed, for the unit disk, the map $x\mapsto x/\sqrt{1+|x|^2}$ takes the plane onto the interior and takes each line to an arc with antipodal ends, and parallel lines get the same ends. The condition on the edges holds after a perturbation that preserves all proper crossings.

This definition has an equivalent \emph{projective form}. Identifying antipodal boundary points turns $\mathbb D$ into the real projective plane. Pseudolines become simple closed nonseparating curves, every two of which have exactly one common point and cross there. The boundary becomes one further such curve, the \emph{infinity member}, and it misses the drawing. Conversely, let a projective pseudoline arrangement have a distinguished member that misses the drawing. Cutting along this member gives a closed disk in which every other member is an arc whose ends are identified, and a homeomorphism to $\mathbb D$ makes the identification antipodal. Thus our definition agrees with the usual one. In the same way, finitely many points of a topological affine plane and the lines joining them can be placed in $\mathbb D$, with the line at infinity as the infinity member.

When supports are straight, we also record on which side of them a point lies. For an oriented affine line $L$ and a point $q\notin L$, write $\side_L(q)\in\{+,-\}$ for the open side containing $q$, with $+$ denoting the chosen positive side. If $e$ is a nondegenerate segment with supporting line $\ell(e)$, write $\side_e(q):=\side_{\ell(e)}(q)$.

\paragraph{Threshold problems and weights.}
The threshold problems ask, for a graph $G$ and an integer $K$, whether $\maxrcr(G)\ge K$ (MRCN) or $\maxpcr(G)\ge K$ (maximum pseudolinear crossing number). In each case the objective counts unordered crossing edge pairs. For a fixed drawing $D$, write $\operatorname{cr}(D)$ for this count and $\operatorname{cr}(H)$ for the count within a drawn subgraph $H$. For edge sets $F,H$ (identifying a single edge with its singleton), let $\operatorname{cr}_D(F,H)$ denote the number of proper crossing pairs with one edge in $F$ and one in $H$; when $F=H$, each pair is counted once. We omit $D$ when it is clear.

For positive weights $w:E(G)\to\mathbb Z_{>0}$, define
\[
 \operatorname{cr}_w(D)=\sum_{\{e,f\}\text{ crossing in }D}w(e)w(f),\qquad \maxrcr(G,w)=\max_D\operatorname{cr}_w(D).
\]
This is the product-weight model of Bald et al.~\cite{BaldJohnsonLiu2016}, restricted here to positive-integer weights; the unweighted case is $w\equiv1$. The other models use the same weighting rule.

\paragraph{Encodings and complexity.}
Throughout, completeness uses polynomial-time many-one reductions. Graphs, wiring diagrams and integers are given in standard binary encodings. For an algorithm that returns a vertex order, the input lists the vertices explicitly. In a threshold problem the number $N$ of vertices may be written in binary, so a short input can have exponentially many isolated vertices. Since these do not affect crossings, in the unrestricted threshold problems, weighted or not, we discard them before constructing a formula or certificate. For a class of connected graphs we check connectivity first, which gives $N\le|E|+1$. We count elementary operations on numbers of polynomial bit length, which a Turing machine simulates with polynomial overhead.

\subsection{Order types and crossing signs}

For $|V|\ge3$, an \emph{abstract order type} on a finite labeled ground set $V$ is a uniform acyclic rank-$3$ oriented matroid, described by an alternating chirotope
\[
 \chi:V^3\to\{-,0,+\},
\]
with $\chi(a,b,c)\ne0$ for distinct $a,b,c$. For actual points, a triple's sign records a clockwise or counterclockwise turn. We call $\chi$ \emph{realizable} if a labeled point configuration has all its orientation signs. Every abstract order type has a topological realization by a generalized configuration~\cite{BjornerEtAl1999}.

For four distinct labels $a,b,c,d$, say that the potential edges $ab$ and $cd$ \emph{cross in $\chi$} when
\begin{equation}\label{eq:crossing-criterion}
 \chi(a,b,c)\chi(a,b,d)=-1
 \quad\text{and}\quad
 \chi(c,d,a)\chi(c,d,b)=-1.
\end{equation}
Let $C(\chi)$ be the set of such crossing pairs. For a graph $G=(V,E)$ define
\[
 f_G(\chi)=\bigl|\{\{e,f\}\in C(\chi):e,f\in E\}\bigr|.
\]
For realizable $\chi$, this is exactly the number of crossing edge pairs in the induced straight-line drawing. Ground sets with at most two elements are handled separately: their objective is zero, and the maximization over abstract types is assigned that value by convention.

\subsection{Simple Stretchability}\label{sec:stretch}

Our proofs of $\ER$-hardness reduce from \textsc{Simple Stretchability}. It asks whether a given arrangement of curves can be realized by straight lines. A standard \emph{wiring diagram} on labels $[n]$ consists of $n$ $x$-monotone pseudolines, every pair crossing exactly once and no three concurrent~\cite[Remark~2]{Schaefer2010}. Its \emph{cells} are the components of the complement. Orient each pseudoline from left to right. Each cell has a vector $s(C)\in\{+,-\}^n$ recording its side of each pseudoline (with $+$ above and $-$ below). The collection is the \emph{affine cell-sign system}, the input to our graph encoding.

The diagram is \emph{stretchable} if its pseudolines can be replaced by straight lines in $\mathbb R^2$ while preserving the labeled combinatorial arrangement. For the simple arrangements considered here, this is equivalent to the existence of a straight-line arrangement with the same affine cell-sign system. Proposition~\ref{prop:cell-sign-stretchability} proves this. The problem is
\begin{quote}
\textsc{Simple Stretchability}: given a wiring diagram of a labeled simple affine pseudoline arrangement, decide whether it is stretchable.
\end{quote}
By a theorem of Mn\"ev it is $\ER$-complete; see~\cite[Section~2]{Schaefer2010} and~\cite[CG9]{SchaeferCardinalMiltzowPreprint}, and Matou\v{s}ek~\cite[Section~4]{Matousek2014} for a complete proof. The input lists the order of the pseudolines at the left end and then the $\binom n2$ crossings from left to right, each as a swap of two neighbors. Some sources give instead, for each pseudoline, the order in which it meets the others. Listing the crossings in any linear order compatible with these $n$ orders gives an input of our form. A simple wiring diagram has $1+n+\binom n2$ cells: when the $i$th pseudoline is inserted, its $i-1$ crossings divide it into $i$ pieces, creating $i$ new cells. Thus its complete cell-sign system can be enumerated in polynomial time.

\section{NP-completeness and hardness of approximation}\label{sec:pseudolinear}

\subsection{Abstract order types and NP membership}\label{sec:abstract}

A pseudolinear drawing consists of curves, so it is not yet a finite certificate. Its crossings, however, are determined by the orientation signs of the triples of vertices, and these signs form an abstract order type. For complete graphs this is the standard correspondence between pseudolinear drawings, generalized configurations and abstract order types~\cite{Knuth1992,BalkoFulekKyncl2015}. The following proposition is its routine extension to the maximum over an arbitrary graph. We use it for NP membership (Corollary~\ref{cor:np}), for the comparison with convex drawings (Proposition~\ref{prop:bitonic}) and for the separation (Theorem~\ref{thm:separation}).

\begin{proposition}[Order-type characterization]\label{prop:abstract}
For every graph $G$,
\[
 \maxpcr(G)=\max_{\chi\text{ abstract}} f_G(\chi),
\]
where $f_G(\chi)$ counts the graph-edge pairs that cross in the abstract order type $\chi$.
\end{proposition}

The certificate records the side of each vertex relative to every ordered pair. A \emph{generalized configuration} is a finite set $P$ of at least three points in the interior of $\mathbb D$ with a pseudoline $L_{ab}=L_{ba}$ through every two of its points. We require that $L_{ab}$ contain no third point of $P$ and that these pseudolines form an arrangement. The part of $L_{ab}$ between $a$ and $b$ is the \emph{joining arc} $ab$.

\begin{lemma}[Crossing criterion]\label{lem:bridge}
\begin{enumerate}[label=(\roman*),nosep]
\item A pseudoline $L$ divides the interior of $\mathbb D$ into two open sides. If a pseudoline $L'$ meets $L$ once and is not parallel to it, the parts of $L'$ before and after the common point lie on different sides of $L$. If $L'$ is parallel to $L$, its interior lies on one side of $L$.\looseness=-1
\item Let $P$ be a generalized configuration. Direct each $L_{ab}$ from $a$ to $b$ and let $\chi(a,b,c)$ be positive when $c$ lies to its left. Then $\chi$ is a uniform acyclic rank-$3$ abstract order type. For four distinct points, the joining arcs $ab$ and $cd$ cross properly exactly when~\eqref{eq:crossing-criterion} holds, and otherwise they are disjoint. Consequently any graph drawn by joining arcs has crossing count $f_G(\chi)$.
\end{enumerate}
\end{lemma}
\begin{proof}
(i) The two sides exist by the Jordan curve theorem, and each has one of the two open boundary arcs between the ends of $L$ on its boundary. If $L'$ is not parallel to $L$, its ends are a different antipodal pair, so they lie in different boundary arcs. Thus $L'$ starts and finishes on different sides of $L$. It changes side only at the common point. If $L'$ is parallel to $L$, its interior is connected and misses $L$.\looseness=-1

(ii) The side map is the chirotope of a uniform acyclic rank-$3$ oriented matroid~\cite{BjornerEtAl1999}. Suppose that the joining arcs $ab$ and $cd$ have a common point $z$. Then $L_{ab}$ and $L_{cd}$ are not parallel, $z$ is their only common point, and it lies strictly between $a,b$ and strictly between $c,d$. By~(i), both products in~\eqref{eq:crossing-criterion} are $-1$ and the crossing is proper. Conversely, suppose that both products are $-1$. By~(i) the two pseudolines are not parallel, and their common point separates $a$ from $b$ on $L_{ab}$ and $c$ from $d$ on $L_{cd}$. It therefore lies on both joining arcs. Joining arcs of adjacent edges have no common interior point, since their pseudolines already meet at the shared vertex. Summing over pairs of edges gives $f_G(\chi)$.\looseness=-1
\end{proof}

\begin{proof}[Proof of Proposition~\ref{prop:abstract}]
For $|V|<3$ the assertion is immediate. Otherwise every abstract order type is represented by finitely many points and the lines joining them in a projective pseudoline arrangement with an infinity member that misses the points~\cite{BjornerEtAl1999}. By Section~\ref{sec:drawings} this is a generalized configuration in $\mathbb D$. Drawing the graph edges as joining arcs gives a pseudolinear drawing with $f_G(\chi)$ crossings by Lemma~\ref{lem:bridge}.\looseness=-1

Conversely, consider a pseudolinear drawing. If no two supports cross in the interior of $\mathbb D$, the drawing has no crossings. Otherwise pass to the projective form. Two supports cross away from the infinity member, so the supports and the infinity member do not all pass through one point. This arrangement extends to a topological projective plane~\cite{GoodmanEtAl1994TAP}; see also~\cite[Theorem~5.5.4(i)]{FelsnerGoodman2017}. Delete the infinity member to obtain a topological affine plane. Every edge is still the bounded segment joining its ends, since the infinity member misses the drawing. A generic perturbation of the vertices in this plane preserves all proper crossings and removes collinear triples. The perturbed vertices and the lines joining them form a generalized configuration in $\mathbb D$, again by Section~\ref{sec:drawings}. Lemma~\ref{lem:bridge} gives an abstract order type in which every crossing of the original drawing is still a crossing. Maximizing both ways proves the equality.
\end{proof}

\begin{corollary}[NP membership]\label{cor:np}
The decision problem whether $\maxpcr(G)\ge K$ belongs to $\mathrm{NP}$.
\end{corollary}
\begin{proof}
Use the $O(|V|^3)$-bit chirotope as certificate. For distinct $a,b,c,d,e$, after checking alternation and nonzero signs on distinct triples, require that
\[
 \chi(a,b,c)\chi(a,d,e),\quad-\chi(a,b,d)\chi(a,c,e),\quad
 \chi(a,b,e)\chi(a,c,d)
\]
contain both signs. These are the uniform rank-three Grassmann--Pl\"ucker checks. For each four-set, require that its signed circuit
$(\chi(b,c,d),-\chi(a,c,d),\chi(a,b,d),-\chi(a,b,c))$
contains both signs, excluding a positive circuit and ensuring acyclicity~\cite{BjornerEtAl1999}. The checks take $O(|V|^5)$ time, and evaluating $f_G$ takes $O(|E|^2)$ time. Correctness follows from Proposition~\ref{prop:abstract}.
\end{proof}

\subsection{NP-hardness and hardness of approximation, including cubic graphs}\label{sec:np}

We turn cuts into crossings: we reduce from MaxCut by adding a separator, each of whose edges can cross only the edges of a single cut. We use two separators. A star has no internal crossings, so it transfers approximation ratios. To control vertex degrees we instead use a cubic graph whose internal crossing count is determined up to a linear error. In both arguments the lower bound is a convex drawing and the upper bound holds for every pseudolinear drawing. Write $X$ for any one of these three optima: convex, rectilinear or pseudolinear.

\begin{proposition}[Star separator]\label{prop:maxcut-recovery}
Let $c=\operatorname{mc}(G)$, let $b(G)=\binom{|E(G)|}{2}-\sum_v\binom{\deg_G(v)}2$ count independent edge pairs, and let $S_t$ be a disjoint star with $t\ge1$ edges. Then
\[
 tc\le X(G\mathbin{\dot\cup}S_t)\le tc+b(G).
\]
In particular $t=b(G)+1$ recovers $c$ by integer division by $t$.
\end{proposition}
\begin{proof}
In cyclic order place the star center, one class of a maximum cut, the star leaves, and the other cut class on four disjoint arcs of a circle. Endpoints alternate for each star edge and cut edge. Conversely, a separator edge can cross only edges of a single cut: its support separates their endpoints (Lemma~\ref{lem:bridge} for pseudolines). Vertices on a support may be assigned either side since no incident edge crosses it properly. The star contributes no internal crossings.
\end{proof}

\begin{corollary}[Approximating the crossing count]\label{cor:approx}
Fix $16/17<\rho\le1$. For each of the three optima $X$, it is NP-hard on simple unweighted graphs to return a number $V$ satisfying $\rho X(G)\le V\le X(G)$. By the MaxCut theorem of a recent OpenAI preprint~\cite{OpenAIMaxCut2026}, the same holds for every fixed $\alpha_{\rm GW}<\rho\le1$, where $\alpha_{\rm GW}\approx0.878567$ is the Goemans--Williamson constant.
\end{corollary}
\begin{proof}
For $\rho>16/17$ we use H{\aa}stad's MaxCut theorem~\cite[Theorem~8.2]{Hastad2001}, transferred to simple unweighted graphs by Crescenzi, Silvestri and Trevisan~\cite[Theorem~14]{CrescenziSilvestriTrevisan2001}. For $\alpha_{\rm GW}<\rho\le16/17$ we use the theorem of the preprint, which reports a Lean proof~\cite{OpenAIMaxCut2026}. Both give fixed rationals $h>0$, $\ell\ge0$ with $\ell<\rho h$ and a polynomial reduction from \textsc{3SAT} to a simple unweighted graph $G$ and a positive integer $Q$. In the YES case $\operatorname{mc}(G)\ge hQ$; in the NO case $\operatorname{mc}(G)\le\ell Q$.

For $\rho>16/17$ the scale $Q$ comes from the two constructions. H{\aa}stad replaces each linear equation by a weighted gadget. A best cut of the gadget has a known value when the equation holds, and one unit less when it fails. There are two gadgets, with values $8$ and $9$, and complementing all variables if necessary makes the second one account for at most half of the equations. Let $Q_0$ be the sum of the known values, with multiplicities. For every fixed $\eta>0$, the weighted maximum cut is at least $(1-\eta)Q_0$ in the YES case and at most $(16/17+\eta)Q_0$ in the NO case. The passage to simple unweighted graphs multiplies the maximum cut by a common computable factor, up to a relative error that can be made arbitrarily small. Multiplying $Q_0$ by the same factor gives $Q$, and a small $\eta$ leaves room for $h$ and $\ell$.\looseness=-1

Fix an integer $L$ with $\ell+1/L<\rho h$. Take the disjoint union with the star of Proposition~\ref{prop:maxcut-recovery} with $t=L(b(G)+1)$ edges. After dividing the crossing optimum by $tQ$, the YES lower bound is $h$ and the NO upper bound is less than $\ell+1/L$. A reported value, divided by the same scale, distinguishes the cases by comparison with a fixed rational between $\ell+1/L$ and $\rho h$. The star size depends on the graph size, not on the numerical value of $Q$.
\end{proof}

For the rectilinear and convex maxima, Chimani et al.~\cite[Theorem~2 and Corollary~1]{ChimaniEtAl2018} already excluded every ratio above $16/17$ unless $\mathrm P=\mathrm{NP}$, and every ratio above $\alpha_{\rm GW}$ under the Unique Games Conjecture. Their star refines the matching construction of Bald et al.~\cite{BaldJohnsonLiu2016}, whose reduction also gives these bounds for the weighted rectilinear problem. Corollary~\ref{cor:approx} adds the pseudolinear maximum and, by the preprint~\cite{OpenAIMaxCut2026}, replaces the conjecture by NP-hardness. Only the range $\alpha_{\rm GW}<\rho\le16/17$ depends on the preprint.

\begin{lemma}[Cubic separator]\label{lem:cubic-separator}
Let $F$ be a connected graph with $f$ edges, cubic except at two vertices of degree two. For $s\ge3$, form two indexed sets $\{a_i\},\{b_i\}$, $0\le i<s$, with edges $a_i b_{i+j\bmod s}$ for $j=0,1,2$, and delete $a_0b_0$. Join the two degree-two vertices of $F$ to $a_0,b_0$, respectively, using either both connectors or only the first. For either output $J$, with $t=3s-1$, $D=\binom t2$ and $C=\operatorname{mc}(F)$,
\[
 D+tC-4t\ \le\ X(J)\ \le\ D+tC+\binom f2+2(f+t)+1 .
\]
\end{lemma}
\begin{proof}
Place four consecutive blocks on a circle: $a_0,\ldots,a_{s-1}$, one maximum-cut class of $F$, then $b_1,\ldots,b_{s-1},b_0$, and the other class. Every separator edge crosses every cut edge. It remains to count the pairs of separator edges that do not cross. Write $(i,j)$ for the edge $a_ib_{i+j\bmod s}$. Since $a_0b_0$ is deleted, $b_{i+j\bmod s}$ is in position $i+j$ of its block for every edge except $(s-1,2)$. At most $t-1$ pairs contain this edge. At most $2t-2$ pairs share an endpoint, since all separator vertices have degree three except $a_0,b_0$, which have degree two. In any other pair $(i,j),(i',j')$ with $i<i'$, the endpoints alternate if $i+j<i'+j'$. The opposite inequality forces $i'=i+1$, $j=2$ and $j'=0$, which gives at most $s-1$ pairs. Altogether at most $3t+s-4<4t$ pairs are lost. Perturb along the circle to avoid multiple crossings. No connector is counted in the lower bound.

For the upper bound, each separator edge crosses at most $C$ source edges by the cut argument above. Internal pairs contribute at most $D+\binom f2$; pairs involving a connector contribute at most $2(f+t)+1$.\looseness=-1
\end{proof}

\begin{proof}[Proof of Theorem~\ref{thm:npcomplete}]
The separator turns cuts of a cubic graph into crossings, so we need a fixed-gap hardness result for MaxCut on simple cubic graphs. This hardness is known~\cite[Theorem~4.2 and p.~133]{AlimontiKann2000}, but the direct reduction in Appendix~\ref{sec:cubic-gadget} gives a gap that lets one reduction prove NP-hardness and hardness of approximation together. For some fixed $\varepsilon>0$ it is NP-hard to distinguish satisfiable formulas from formulas in which every assignment violates at least an $\varepsilon$ fraction of the clauses, even if every clause has exactly three literals and every variable occurs exactly five times~\cite[Proposition~2.1.2]{Feige1998}. Lemma~\ref{lem:sat-cubic} with $b=5$ turns such a formula into a simple cubic graph. Let $m$ be its number of edges. The maximum cut has size $u=\tfrac{23}{24}m$ in the first case and at most $v=u-gm$ in the second, where $g=\varepsilon/1440$.

To supply the two connectors, replace one edge in each of the $h$ components by a path $x_i p_i q_i y_i$, and add the bridges $q_i p_{i+1}$ for $i<h$. Replacing an edge adds exactly two to its best cut contribution for either choice of endpoint colors; flipping component cuts successively cuts every bridge. Thus the resulting $F$ has $f=m+3h-1\le4m$ edges, cut thresholds shifted by $3h-1$, and just two degree-two vertices, $p_1,q_h$.\looseness=-1

Take the least $t=3s-1\ge Am$ with $s\ge3$, for a fixed integer $A>16/g$. The shift cancels when we subtract the lemma's NO upper bound from its YES lower bound. The difference is at least
\[
 tgm-\binom f2-2(f+t)-1-4t
 \ \ge\ (Ag-8)m^2-O_A(m).
\]
The computable YES threshold is $O_A(m^2)$, so for sufficiently large $m$ the gap is a fixed positive fraction of it. Bounded sizes can be decided directly. This single linear-size reduction proves threshold hardness in each model. It also shows that, for some fixed $\rho<1$, returning a number $V$ with $\rho X(J)\le V\le X(J)$ is NP-hard, which excludes a polynomial-time approximation scheme unless $\mathrm P=\mathrm{NP}$.\looseness=-1

The offsets $0,1$ form a spanning cycle before deletion of $a_0b_0$, so the separator stays connected. Both connectors give a simple connected cubic graph. One connector gives a connected subcubic graph with exactly two degree-two vertices; it is $2$-degenerate since a subgraph of minimum degree three would contain every neighbor of each of its vertices, hence a whole component. Convex threshold decision belongs to NP by the cyclic vertex order, and pseudolinear membership is Corollary~\ref{cor:np}.\looseness=-1
\end{proof}

\subsection{NP-hardness on planar bipartite graphs of treewidth two}\label{sec:planar}

We give a different reduction for planar graphs, where MaxCut is polynomial~\cite[Section~5]{ChimaniEtAl2018}. We first force two orders using bundles of length-two paths. We then encode a hard ordering problem in the freedom to choose one of them.

\paragraph{A bundle calculation.}
Call a family of paths $z d_i v_i$ with common center $z$ and distinct terminals $v_i$ a fan. Write $p_i=z d_i$, $e_i=v_i d_i$. In a pseudolinear drawing in general position put $c_i=\chi(v_i,d_i,z)$.
\begin{enumerate}[label=(\roman*),nosep]
\item Paths $i,j$ have at most $2+\ind\{c_i\ne c_j\}$ crossings between them. If $c_i=c_j$ and the bound is attained, $e_i$ crosses $e_j$ and exactly one of $e_i,p_j$ or $e_j,p_i$ crosses.
\item If one edge $f=uv$ crosses all center legs, all signs in a subfamily agree, say with $c$, and all its pair bounds are tight, its indices admit a linear order with
\[
 \chi(v_i,d_i,v_j)=c\quad\Longleftrightarrow\quad j<i\qquad(i\ne j).
\]
\end{enumerate}
If $e_i$ crosses $p_j$, their four endpoints occur in convex cyclic order $v_i,z,d_i,d_j$ up to reversal, so $\chi(z,d_j,d_i)=\chi(v_i,d_i,z)=c_i$. Thus for equal signs the two mixed crossings are incompatible, proving~(i). For~(ii), order by $j<i$ when $\chi(z,d_j,d_i)=c$. Since every $p_i$ crosses $uv$, $\chi(z,d_i,u)=-\chi(u,v,z)$ is constant: crossing segments have alternating endpoints on their convex four-point configuration. This makes the radial order linear: a directed triangle would make the three Grassmann--Pl\"ucker products at $z$ on $u$ and the triple all equal. For $j<i$, tightness forces both $e_i$ against $p_j$ and $e_i$ against $e_j$, so $v_j$ and $z$ lie on the same side of $e_i$. Reversing $i,j$ reverses the terminal sign since $e_i,e_j$ cross, proving~(ii).

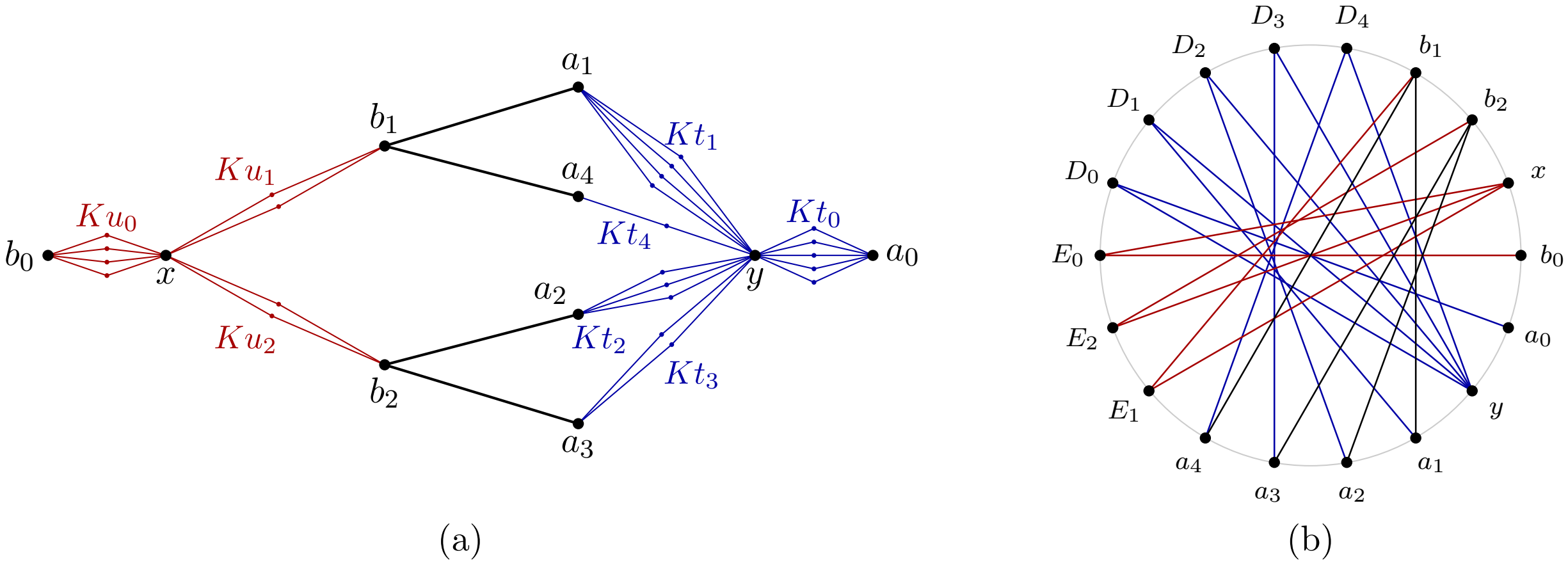
\begin{figure}[t]
\centering
\resizebox{\textwidth}{!}{\begin{tikzpicture}[scale=0.9,vtx/.style={circle,fill,inner sep=1.2pt},lab/.style={font=\small}]
\draw[red!65!black] (0.00,0.00) -- (1.34,0.58) -- (2.60,1.30);
\fill[red!65!black] (1.34,0.58) circle (0.8pt);
\draw[red!65!black] (0.00,0.00) -- (1.26,0.72) -- (2.60,1.30);
\fill[red!65!black] (1.26,0.72) circle (0.8pt);
\node[lab,red!65!black] at (0.95,1.00) {$Ku_1$};
\draw[red!65!black] (0.00,0.00) -- (1.26,-0.72) -- (2.60,-1.30);
\fill[red!65!black] (1.26,-0.72) circle (0.8pt);
\draw[red!65!black] (0.00,0.00) -- (1.34,-0.58) -- (2.60,-1.30);
\fill[red!65!black] (1.34,-0.58) circle (0.8pt);
\node[lab,red!65!black] at (0.95,-1.00) {$Ku_2$};
\draw[red!65!black] (0.00,0.00) -- (-0.70,0.24) -- (-1.40,0.00);
\fill[red!65!black] (-0.70,0.24) circle (0.8pt);
\draw[red!65!black] (0.00,0.00) -- (-0.70,0.08) -- (-1.40,0.00);
\fill[red!65!black] (-0.70,0.08) circle (0.8pt);
\draw[red!65!black] (0.00,0.00) -- (-0.70,-0.08) -- (-1.40,0.00);
\fill[red!65!black] (-0.70,-0.08) circle (0.8pt);
\draw[red!65!black] (0.00,0.00) -- (-0.70,-0.24) -- (-1.40,0.00);
\fill[red!65!black] (-0.70,-0.24) circle (0.8pt);
\node[lab,red!65!black] at (-0.70,0.45) {$Ku_0$};
\draw[blue!65!black] (7.00,0.00) -- (6.12,1.17) -- (4.90,2.00);
\fill[blue!65!black] (6.12,1.17) circle (0.8pt);
\draw[blue!65!black] (7.00,0.00) -- (6.01,1.06) -- (4.90,2.00);
\fill[blue!65!black] (6.01,1.06) circle (0.8pt);
\draw[blue!65!black] (7.00,0.00) -- (5.89,0.94) -- (4.90,2.00);
\fill[blue!65!black] (5.89,0.94) circle (0.8pt);
\draw[blue!65!black] (7.00,0.00) -- (5.78,0.83) -- (4.90,2.00);
\fill[blue!65!black] (5.78,0.83) circle (0.8pt);
\node[lab,blue!65!black] at (6.25,1.42) {$Kt_1$};
\draw[blue!65!black] (7.00,0.00) -- (5.95,0.35) -- (4.90,0.70);
\fill[blue!65!black] (5.95,0.35) circle (0.8pt);
\node[lab,blue!65!black] at (5.45,0.24) {$Kt_4$};
\draw[blue!65!black] (7.00,0.00) -- (5.90,-0.20) -- (4.90,-0.70);
\fill[blue!65!black] (5.90,-0.20) circle (0.8pt);
\draw[blue!65!black] (7.00,0.00) -- (5.95,-0.35) -- (4.90,-0.70);
\fill[blue!65!black] (5.95,-0.35) circle (0.8pt);
\draw[blue!65!black] (7.00,0.00) -- (6.00,-0.50) -- (4.90,-0.70);
\fill[blue!65!black] (6.00,-0.50) circle (0.8pt);
\node[lab,blue!65!black] at (5.15,-1.00) {$Kt_2$};
\draw[blue!65!black] (7.00,0.00) -- (5.89,-0.94) -- (4.90,-2.00);
\fill[blue!65!black] (5.89,-0.94) circle (0.8pt);
\draw[blue!65!black] (7.00,0.00) -- (6.01,-1.06) -- (4.90,-2.00);
\fill[blue!65!black] (6.01,-1.06) circle (0.8pt);
\node[lab,blue!65!black] at (6.25,-1.42) {$Kt_3$};
\draw[blue!65!black] (7.00,0.00) -- (7.70,-0.32) -- (8.40,0.00);
\fill[blue!65!black] (7.70,-0.32) circle (0.8pt);
\draw[blue!65!black] (7.00,0.00) -- (7.70,-0.16) -- (8.40,0.00);
\fill[blue!65!black] (7.70,-0.16) circle (0.8pt);
\draw[blue!65!black] (7.00,0.00) -- (7.70,0.00) -- (8.40,0.00);
\fill[blue!65!black] (7.70,0.00) circle (0.8pt);
\draw[blue!65!black] (7.00,0.00) -- (7.70,0.16) -- (8.40,0.00);
\fill[blue!65!black] (7.70,0.16) circle (0.8pt);
\draw[blue!65!black] (7.00,0.00) -- (7.70,0.32) -- (8.40,0.00);
\fill[blue!65!black] (7.70,0.32) circle (0.8pt);
\node[lab,blue!65!black] at (7.70,0.50) {$Kt_0$};
\draw[thick] (4.90,2.00) -- (2.60,1.30);
\draw[thick] (4.90,0.70) -- (2.60,1.30);
\draw[thick] (4.90,-0.70) -- (2.60,-1.30);
\draw[thick] (4.90,-2.00) -- (2.60,-1.30);
\node[vtx] at (0.00,0.00) {}; \node[below] at (0.00,0.00) {$x$};
\node[vtx] at (7.00,0.00) {}; \node[below] at (7.00,0.00) {$y$};
\node[vtx] at (2.60,1.30) {}; \node[above] at (2.60,1.30) {$b_1$};
\node[vtx] at (2.60,-1.30) {}; \node[below] at (2.60,-1.30) {$b_2$};
\node[vtx] at (-1.40,0.00) {}; \node[left] at (-1.40,0.00) {$b_0$};
\node[vtx] at (8.40,0.00) {}; \node[right] at (8.40,0.00) {$a_0$};
\node[vtx] at (4.90,2.00) {}; \node[above] at (4.90,2.00) {$a_1$};
\node[vtx] at (4.90,0.70) {}; \node[above] at (4.90,0.70) {$a_4$};
\node[vtx] at (4.90,-0.70) {}; \node[above left=-1pt] at (4.90,-0.70) {$a_2$};
\node[vtx] at (4.90,-2.00) {}; \node[below] at (4.90,-2.00) {$a_3$};
\node at (3.5,-3.4) {(a)};
\draw[gray!40] (13.60,0.00) circle (2.50);
\draw[blue!65!black,line width=0.5pt] (15.52,-1.61) -- (11.25,0.86);
\draw[blue!65!black,line width=0.5pt] (11.25,0.86) -- (15.95,-0.86);
\draw[blue!65!black,line width=0.5pt] (15.52,-1.61) -- (11.68,1.61);
\draw[blue!65!black,line width=0.5pt] (11.68,1.61) -- (14.85,-2.17);
\draw[blue!65!black,line width=0.5pt] (15.52,-1.61) -- (12.35,2.17);
\draw[blue!65!black,line width=0.5pt] (12.35,2.17) -- (14.03,-2.46);
\draw[blue!65!black,line width=0.5pt] (15.52,-1.61) -- (13.17,2.46);
\draw[blue!65!black,line width=0.5pt] (13.17,2.46) -- (13.17,-2.46);
\draw[blue!65!black,line width=0.5pt] (15.52,-1.61) -- (14.03,2.46);
\draw[blue!65!black,line width=0.5pt] (14.03,2.46) -- (12.35,-2.17);
\draw[red!65!black,line width=0.5pt] (15.95,0.86) -- (11.68,-1.61);
\draw[red!65!black,line width=0.5pt] (11.68,-1.61) -- (14.85,2.17);
\draw[red!65!black,line width=0.5pt] (15.95,0.86) -- (11.25,-0.86);
\draw[red!65!black,line width=0.5pt] (11.25,-0.86) -- (15.52,1.61);
\draw[red!65!black,line width=0.5pt] (15.95,0.86) -- (11.10,-0.00);
\draw[red!65!black,line width=0.5pt] (11.10,-0.00) -- (16.10,0.00);
\draw[black,line width=0.5pt] (14.85,-2.17) -- (14.85,2.17);
\draw[black,line width=0.5pt] (12.35,-2.17) -- (14.85,2.17);
\draw[black,line width=0.5pt] (14.03,-2.46) -- (15.52,1.61);
\draw[black,line width=0.5pt] (13.17,-2.46) -- (15.52,1.61);
\node[vtx] at (11.25,0.86) {}; \node[font=\scriptsize] at (10.89,0.99) {$D_0$};
\node[vtx] at (11.68,1.61) {}; \node[font=\scriptsize] at (11.39,1.85) {$D_1$};
\node[vtx] at (12.35,2.17) {}; \node[font=\scriptsize] at (12.16,2.49) {$D_2$};
\node[vtx] at (13.17,2.46) {}; \node[font=\scriptsize] at (13.10,2.84) {$D_3$};
\node[vtx] at (14.03,2.46) {}; \node[font=\scriptsize] at (14.10,2.84) {$D_4$};
\node[vtx] at (14.85,2.17) {}; \node[font=\scriptsize] at (15.04,2.49) {$b_1$};
\node[vtx] at (15.52,1.61) {}; \node[font=\scriptsize] at (15.81,1.85) {$b_2$};
\node[vtx] at (15.95,0.86) {}; \node[font=\scriptsize] at (16.31,0.99) {$x$};
\node[vtx] at (16.10,0.00) {}; \node[font=\scriptsize] at (16.48,0.00) {$b_0$};
\node[vtx] at (15.95,-0.86) {}; \node[font=\scriptsize] at (16.31,-0.99) {$a_0$};
\node[vtx] at (15.52,-1.61) {}; \node[font=\scriptsize] at (15.81,-1.85) {$y$};
\node[vtx] at (14.85,-2.17) {}; \node[font=\scriptsize] at (15.04,-2.49) {$a_1$};
\node[vtx] at (14.03,-2.46) {}; \node[font=\scriptsize] at (14.10,-2.84) {$a_2$};
\node[vtx] at (13.17,-2.46) {}; \node[font=\scriptsize] at (13.10,-2.84) {$a_3$};
\node[vtx] at (12.35,-2.17) {}; \node[font=\scriptsize] at (12.16,-2.49) {$a_4$};
\node[vtx] at (11.68,-1.61) {}; \node[font=\scriptsize] at (11.39,-1.85) {$E_1$};
\node[vtx] at (11.25,-0.86) {}; \node[font=\scriptsize] at (10.89,-0.99) {$E_2$};
\node[vtx] at (11.10,-0.00) {}; \node[font=\scriptsize] at (10.72,-0.00) {$E_0$};
\node at (13.60,-3.4) {(b)};
\end{tikzpicture}}
\caption{The reduction of Theorem~\ref{thm:planar} for the word $1\,2\,2\,1$, so $L=4$, $r=2$, $s=2$. (a) The graph: bundles of two-edge paths from $y$ to the positions and from $x$ to the symbols, and source edges joining each position to its symbol. The numbers of drawn paths only suggest the multipliers $K t_i$ and $K u_j$. (b) The cyclic order of the claim, with one representative path per bundle. Every edge of one fan crosses every edge of the other.}
\label{fig:planar}
\end{figure}

\begin{theorem}[Planar bipartite graphs]\label{thm:planar}
On simple connected planar bipartite graphs of treewidth two and treedepth at most five, convex and pseudolinear threshold decision are NP-complete and rectilinear threshold decision is NP-hard.
\end{theorem}
\begin{proof}
\emph{Construction.} Take a word of length $L$ on $r$ symbols, each occurring $s$ times. There are position vertices $a_1,\ldots,a_L$ and symbol vertices $b_1,\ldots,b_r$; join each position to its symbol, giving $L$ source edges. Add two fans, centered at $y$ with terminals $a_i$ and at $x$ with terminals $b_j$, and one extra terminal $a_0,b_0$ in each. Replace each fan path by $Kt$ internally disjoint two-edge paths with the same ends. The multipliers $t$ are $t_i=L+1-i$ at $a_i$ for $i>0$ and $u_j=1$ at $b_j$ for $j>0$; each dummy multiplier $t_0,u_0$ exceeds the sum of the other multipliers in its fan by one. Write $S$ for the sum of all multipliers and take $K=2LS+\binom L2+1$. The graph is bipartite with $y,a_i$ opposite $x,b_j$. Ignoring the two dummy bundles, it consists of parallel branches from $x$ to $y$, one per symbol, each a bundle from $x$ to the symbol in series with the parallel routes via its positions to $y$. The dummy bundles attach at single vertices. This gives planarity. For a tree decomposition start with a bag $\{x,y\}$, attach $\{x,y,b_j\}$ for each symbol, and to that bag attach $\{y,b_j,a_i\}$ for each position of $b_j$. Attach a bag containing each internal vertex and the two ends of its path to a bag containing those ends, adding bags $\{y,a_0\},\{x,b_0\}$ at the root for the dummies. Thus the width is two, and a four-cycle rules out width one. Treedepth is at most five: put $x$ above $y$, the symbols below $y$, positions below their symbols, and path interiors below their terminals; dummy terminals may be children of $y$. Every edge joins an ancestor to a descendant.

Here treedepth means the minimum height of a rooted forest in which the endpoints of every edge are comparable by ancestry, counting vertices on a root-to-leaf path.

We claim that each optimum is attained by a convex drawing of the following cyclic form, where $D_i,E_j$ are the internal vertices of the bundles to $a_i,b_j$:
\[
 D_0,D_1,\ldots,D_L,\quad b_1,\ldots,b_r,x,b_0,\quad
 a_0,y,a_1,\ldots,a_L,\quad E_1,\ldots,E_r,E_0 .
\]
Symbols and their $E_j$ blocks may be permuted together. In this order all edges in opposite fans cross. Within each bundle we have a $K_{2,Kt}$, contributing the maximum $\binom{Kt}2$. Between bundles of the same fan every pair of paths contributes three crossings if one is dummy, two otherwise.

\emph{Forcing the fan crossings.} To see that these bounds take precedence over all source crossings, choose one path uniformly and independently per bundle. Crossings between different bundles are the expectation of the representative counts with pair weights $K^2tt'$, and crossings against source edges use weights $Kt$. The latter plus all source--source pairs total at most $2KLS+\binom L2<K^2$. By (i), within each fan the only possible gain beyond two crossings per pair of representative paths is the product of the total multipliers in the two sign classes, times $K^2$. This product is maximized uniquely up to reversal by separating the dummy from all other terminals: its multiplier alone exceeds half the total. Thus every representative score missing any opposite-fan crossing or falling short of either fan maximum loses at least $K^2$, and is below the claimed convex score.

\emph{Forcing the orders.} Consider a representative choice attaining both fan maxima and all opposite-fan crossings. Write $d_i\in D_i$ and $e_j\in E_j$ for the representatives. All ordinary paths of each fan have the same sign, and an edge of the other fan supplies the transversal. For each $i>0$, the support of $a_i d_i$ has $x$ and all symbols on one side and all $e_j$ on the other side, since it crosses all the edges there. The sign of $x$ against the oriented $a_i d_i$ is independent of $i$, since $\chi(a_i,d_i,x)=-\chi(x,e_0,a_i)$ and all $a_i$ lie on the same side of $xe_0$ as $y$, since $yd_i$ and $a_id_i$ both cross $xe_0$. By (ii), reversing the order if necessary, the source edge at $a_j$ can cross $a_i d_i$ only if $i$ precedes $j$. Likewise order the symbols so that a source edge at $b_j$ can cross the terminal leg at $b_i$ only if $j$ precedes $i$.

Thus each position pair $i<j$ (in word indices) supplies at most $Kt_i$ mixed crossings with the ordinary terminal legs, with equality only if position $i$ precedes $j$. Each symbol pair supplies at most $Ks$, regardless of order. All center legs and both dummy terminal legs can cross every source edge. These bounds hold with equality in the displayed convex drawing. Any deficit costs at least $K>\binom L2$. At equality every allowed mixed crossing occurs.

\emph{Reading the source crossings.} Consider source edges $a_i b$ and $a_j b'$ with $i<j$ but $b'$ preceding $b$. Then $a_j b'$ crosses the terminal legs at $a_i$ and $b$. Every chosen internal vertex lies on the same side of $a_j b'$: indeed $a_j d_j$ and the terminal leg at $b'$ cross, putting their two internal vertices on the same side of $a_j b'$; all center legs cross $a_j b'$, propagating that sign within each fan. Hence $a_i,b$ lie on the same side of $a_j b'$, precluding a crossing. The remaining source crossings are bounded by the number of pairs of distinct symbols occurring in the chosen symbol order, attained in the convex drawing. This proves the claim by averaging over representatives; internal bundle counts were bounded separately.

\emph{Hardness.} Finally encode a loopless digraph with $r$ vertices and $h\ge1$ arcs. For each arc $u\to v$, concatenate McGarvey's paired permutations~\cite{McGarvey1953} $(u,v,W)$ and $(W^{\rm rev},u,v)$, where $W$ lists the remaining vertices. The resulting word has $s=2h$ and $L=2hr$. Each pair of distinct permutation blocks contributes $\binom r2$ agreeing pairs independently of the symbol order. Within the two permutations for each arc every pair except $u,v$ agrees once, while $u,v$ agree twice if forward and never otherwise. Thus the optimum is a computable constant plus twice the maximum number of forward arcs. This is equivalent to minimum feedback arc set~\cite{Karp1972}, since deleting backward arcs leaves an acyclic digraph and every acyclic remainder has a topological order. To compute the constant in polynomial time, evaluate the displayed cyclic order for any symbol permutation and subtract twice its forward-arc count. All sizes are polynomial. A cyclic order certifies the convex problem; Corollary~\ref{cor:np} covers the pseudolinear one. To recognize the class, check connectivity, bipartiteness and the existence of a cycle directly, and add to the certificate a tree decomposition of width two and a rooted forest of height at most five as in the definition of treedepth. Treewidth at most two implies planarity, since $K_5$ and $K_{3,3}$ have treewidth four and three and treewidth does not increase under taking minors.
\end{proof}

\paragraph{Two-layer crossing minimization.}
The displayed order places the two parts in consecutive blocks, so its maximum is also the maximum among such two-block orders on these instances. Reversing one block exchanges crossing and noncrossing independent pairs in a two-layer drawing~\cite[Lemma~2]{ChimaniEtAl2018}. Thus two-layer crossing minimization with the given bipartition is NP-complete on the same class: subtract the maximum from the independent-pair count.

\section{Encoding sides of lines as crossings}\label{sec:dense}

This section builds the encoding behind Theorems~\ref{thm:main} and~\ref{thm:separation} and the unweighted part of Theorem~\ref{thm:coordinates}. We turn sidedness constraints into a crossing threshold by making each violation cost more than it can gain elsewhere. Chimani et al.~\cite[Theorem~4]{ChimaniEtAl2018} used a complete tripartite graph to replace a weighted triangle in an unweighted hardness reduction. Our dense cores additionally represent independent logical lines; balanced reader pairs test their sides, and the deficit argument below enforces simultaneous decoding. Proposition~\ref{prop:dense-encoding} states the resulting encoding. The completeness placement uses the same general principle of clustering vertices in small neighborhoods~\cite[proof of Theorem~4]{ChimaniEtAl2018}.

\subsection{The graph construction and its decoder}\label{subsec:dense-construction}

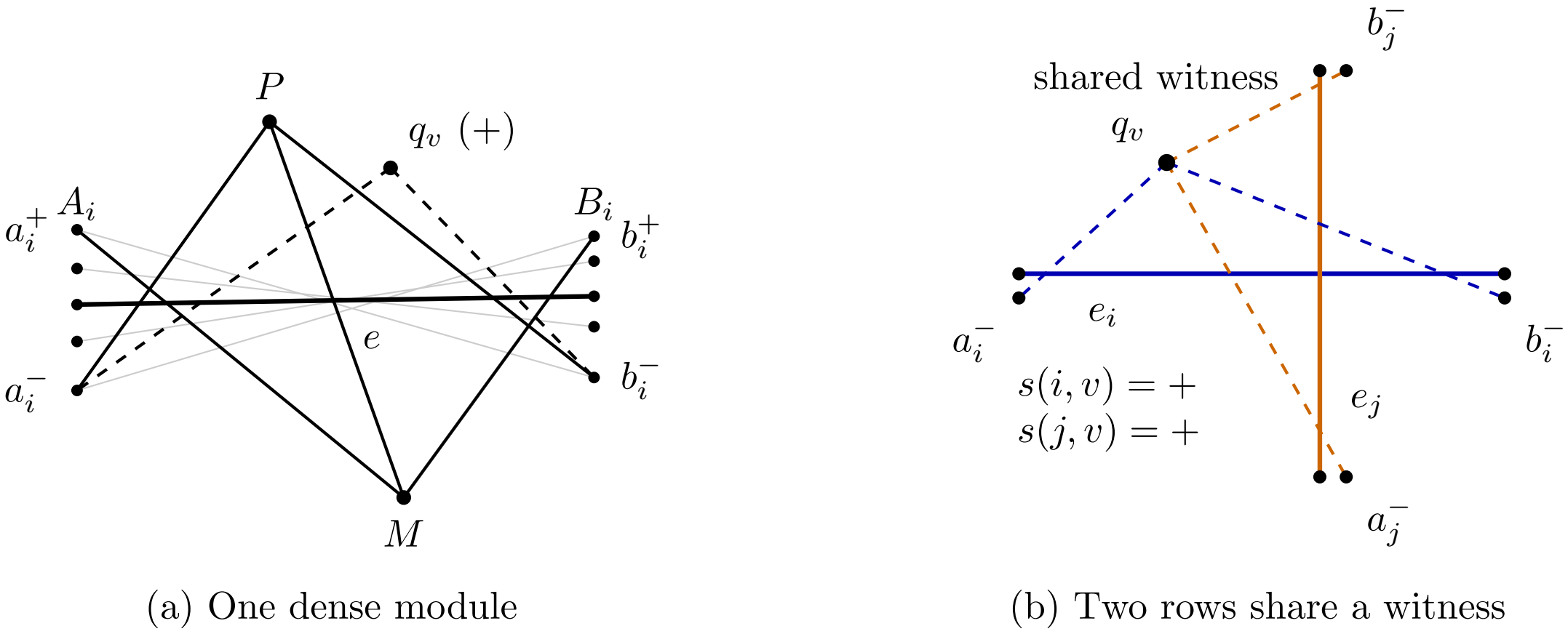
\begin{figure}[t]
\centering
\begin{minipage}[b]{.49\linewidth}\centering
\begin{tikzpicture}[x=1.0cm,y=.84cm, every node/.style={font=\small}]
  \coordinate (am) at (-2.35,-.86);
  \coordinate (a1) at (-2.35,-.33);
  \coordinate (a0) at (-2.35,.07);
  \coordinate (a2) at (-2.35,.46);
  \coordinate (ap) at (-2.35,.88);
  \coordinate (bm) at (2.35,-.72);
  \coordinate (b1) at (2.35,-.17);
  \coordinate (b0) at (2.35,.16);
  \coordinate (b2) at (2.35,.54);
  \coordinate (bp) at (2.35,.81);
  \coordinate (P) at (-.60,2.05);
  \coordinate (M) at (.62,-2.02);
  \coordinate (z) at (.50,1.55);

  \draw[gray!40] (a1)--(b2);
  \draw[gray!40] (a2)--(b1);
  \draw[gray!40] (am)--(bp);
  \draw[gray!40] (ap)--(bm);
  \draw[very thick] (a0)--(b0) node[pos=.57,below=4pt] {$e$};

  \draw[thick] (P)--(M);
  \draw[thick] (P)--(am); \draw[thick] (P)--(bm);
  \draw[thick] (M)--(ap); \draw[thick] (M)--(bp);
  \draw[thick,dashed] (z)--(am); \draw[thick,dashed] (z)--(bm);

  \foreach \p in {am,a1,a0,a2,ap,bm,b1,b0,b2,bp}{\fill (\p) circle (1.5pt);}
  \fill (P) circle (1.9pt); \fill (M) circle (1.9pt); \fill (z) circle (1.9pt);

  \node at (-2.35,1.16) {$A_i$};
  \node at (2.35,1.16) {$B_i$};
  \node[left=3pt] at (am) {$a_i^-$};
  \node[left=3pt] at (ap) {$a_i^+$};
  \node[right=3pt] at (bm) {$b_i^-$};
  \node[right=3pt] at (bp) {$b_i^+$};
  \node[above=2pt] at (P) {$P$};
  \node[below=2pt] at (M) {$M$};
  \node[above right=1pt] at (z) {$q_v$ $(+)$};
\end{tikzpicture}\\[3pt]
\small (a) One dense module
\end{minipage}\hfill
\begin{minipage}[b]{.49\linewidth}\centering
\begin{tikzpicture}[x=.96cm,y=.88cm,every node/.style={font=\small}]
\coordinate (z) at (-.9,1.15);
\coordinate (ai) at (-2.3,0); \coordinate (bi) at (2.3,0);
\coordinate (aim) at (-2.3,-.25); \coordinate (bim) at (2.3,-.25);
\coordinate (aj) at (.55,-2.1); \coordinate (bj) at (.55,2.1);
\coordinate (ajm) at (.8,-2.1); \coordinate (bjm) at (.8,2.1);
\draw[blue!70!black,very thick] (ai)--(bi);
\draw[orange!80!black,very thick] (aj)--(bj);
\draw[blue!70!black,thick,dashed] (z)--(aim);
\draw[blue!70!black,thick,dashed] (z)--(bim);
\draw[orange!80!black,thick,dashed] (z)--(ajm);
\draw[orange!80!black,thick,dashed] (z)--(bjm);
\foreach \p in {ai,bi,aim,bim,aj,bj,ajm,bjm}{\fill (\p) circle (1.7pt);}
\fill (z) circle (2.2pt);
\node[above left=2pt] at (z) {$q_v$};
\node[below left=2pt] at (aim) {$a_i^-$};
\node[below right=2pt] at (bim) {$b_i^-$};
\node[below right=2pt] at (ajm) {$a_j^-$};
\node[above right=2pt] at (bjm) {$b_j^-$};
\node[below=4pt] at (-1.5,0) {$e_i$};
\node[right=4pt] at (.55,-1.35) {$e_j$};
\node[align=left] at (-1.45,-1.4) {$s(i,v)=+$\\$s(j,v)=+$};
\node[align=left] at (-1.0,2.05) {shared witness};
\end{tikzpicture}\\[3pt]
\small (b) Two rows share a witness
\end{minipage}
\caption{The sidedness encoding (schematic). (a) Only a few $K_{q,q}$ edges are shown. Crossings with $PM$ and its port readers orient the candidate $e$; the dashed witness readers test its side. (b) Two rows constrain the same vertex $q_v$. Their readers cross each foreign candidate once in this intended placement; Lemma~\ref{lem:pair-charge} bounds excess foreign crossings in every drawing. Filled dots are graph vertices; other intersections are not.}
\label{fig:dense-module}\label{fig:module-interaction}
\end{figure}

We use the following encoding of partial point--line sidedness data. A \emph{partial sidedness specification} is a tuple $\mathcal S=(V,[n],\Gamma,s)$, where $\Gamma\subseteq[n]\times V$ and $s:\Gamma\to\{+,-\}$. A realization consists of oriented lines $L_1,\ldots,L_n$ and points $q_v$ satisfying $\side_{L_i}(q_v)=s(i,v)$ for every $(i,v)\in\Gamma$; pairs outside $\Gamma$ are unconstrained. Put
\[
 d_i=|\{v:(i,v)\in\Gamma\}|,\quad R_i=d_i+2,\quad
 R=|\Gamma|+2n.
\]
Choose an integer $q\ge4$, left free until the application. Section~\ref{subsec:unequal} also allows unequal core sizes.
We call a realization \emph{bipolar} if it contains two additional points $P,M$ with
\[
 \side_{L_i}(P)=+,
 \qquad
 \side_{L_i}(M)=-
 \quad\text{for every }i.
\]
The graph below is constructed from the sign table alone. Bipolarity is used only for completeness. A \emph{row} means all prescribed signs against one logical line; the graph has one module for each row. Figure~\ref{fig:dense-module}(a) illustrates one module.

For each logical line $i$, create a core $C_i=K_{q,q}$ with bipartition $A_i,B_i$ and choose distinct vertices $a_i^-,a_i^+\in A_i$ and $b_i^-,b_i^+\in B_i$.
We call these four designated core vertices the \emph{ports} of module $i$; they are the endpoints through which the sidedness-testing edges attach to the core. Add global vertices $P,M$ and the edge $PM$, and one vertex $q_v$ for each $v\in V$. The vertices and edges associated with logical line $i$ form \emph{module $i$}. A \emph{reader pair} is a pair of sidedness-testing edges with a common outside vertex (its \emph{reader vertex}) and one port endpoint in each bipartition class. Module $i$ has $R_i$ balanced reader pairs: $Pa_i^-,Pb_i^-$; $Ma_i^+,Mb_i^+$; and, for every prescribed $(i,v)$, the pair $q_va_i^-,q_vb_i^-$ when $s(i,v)=+$ and $q_va_i^+,q_vb_i^+$ when $s(i,v)=-$. Let $\mathcal R_i$ be the resulting $2R_i$ reader edges.

Define
\[
 E_i^0=(A_i\setminus\{a_i^-,a_i^+\})\times(B_i\setminus\{b_i^-,b_i^+\}),
 \qquad |E_i^0|=(q-2)^2.
\]
In a straight-line drawing, call $e\in E_i^0$ a \emph{candidate}, and call it \emph{fully designated} if it crosses $PM$, all four $P/M$ port edges, and both edges of every prescribed witness reader pair in module $i$.

\begin{lemma}[Candidate decoder]\label{lem:candidate-decoder}
A fully designated edge $e\in E_i^0$ decodes the entire prescribed sign row of line $i$ from the original drawing coordinates.
\end{lemma}
\begin{proof}
Orient $\ell(e)$ so that $P$ is positive. Since $PM$ crosses $e$, $M$ is negative. The two $P$-port crossings put both minus ports on the negative side, and the two $M$-port crossings put both plus ports on the positive side. A positive witness reader then forces $q_v$ positive and a negative witness reader forces $q_v$ negative. Thus $\side_{\ell(e)}(q_v)=s(i,v)$ for every prescribed $(i,v)$.
\end{proof}

The same witness vertex $q_v$ is used in every row that prescribes a sign for $v$, and all rows share the global vertices $P,M$. Modules therefore interact in two ways. Shared witness vertices require their decoded lines to realize one consistent point--line configuration; crossings between different cores make deviations costly in the global count. There are no graph edges joining a vertex of one core directly to a vertex of another core. Figure~\ref{fig:module-interaction}(b) shows this interaction.

\begin{lemma}[Absolute core bounds]\label{lem:dense-maxima}
In every straight-line drawing,
\[
 \operatorname{cr}(C_i,C_i)\le\binom q2^2,
 \qquad \operatorname{cr}(PM,C_i)\le q^2,
 \qquad \operatorname{cr}(\mathcal R_i,C_i)\le2R_iq(q-1).
\]
The first bound is attained by a two-cluster convex drawing of $K_{q,q}$.
\end{lemma}
\begin{proof}
Each internal crossing uses two vertices from each class. The induced $K_{2,2}$ has at most one crossing, giving $\binom q2^2$; a convex placement with each class contiguous attains equality. This is the standard $C_4$ count; compare~\cite[Section~4]{ChimaniEtAl2018}. There are $q^2$ core edges for $PM$ to cross. Each of the $2R_i$ readers is adjacent to one port and has only $q(q-1)$ independent core edges.
\end{proof}

\subsection{Completeness: realizable signs attain the threshold}\label{subsec:dense-completeness}

Completeness will be used in both drawing models. Straight-line realizations admit small circular endpoint clusters. For topological affine planes we first justify the corresponding finite construction.

Every finite projective pseudoline arrangement whose members do not all pass through one point extends to a topological projective plane~\cite{GoodmanEtAl1994TAP}; see also~\cite[Theorem~5.5.4(i)]{FelsnerGoodman2017}. We retain a distinguished member $L_\infty$ during the extension and then delete it. In the resulting topological affine plane, joins are unique and continuous; pseudohalfplanes are convex and parallel sweeps are continuous~\cite{DhandapaniEtAl2007}. 

\begin{lemma}[Finite convex chain]\label{lem:convex-chain}
Let $t_1,\ldots,t_q$ be distinct points, in this order on a pseudosegment of a line $h$ in a topological affine plane. They can be perturbed arbitrarily slightly to points $v_1,\ldots,v_q$ for which every ordered triple $v_i,v_j,v_k$, $i<j<k$, has the same prescribed orientation sign. If a finite set $F$ lies strictly on one side of $h$, the perturbation can also keep $F$ on that side of every pair-line $v_iv_j$, oriented consistently with $t_it_j$.
\end{lemma}
\begin{proof}
Induct on $q$. The assertion for at most two points is immediate. For $q>2$, first fix $v_q$ arbitrarily close to $t_q$ on the side of $h$ that gives the desired orientation. By induction the first $q-1$ points can approach their distinct prescribed positions with all their triple signs correct. Their pair-lines approach $h$ by continuity of joins at distinct points. Therefore, once that perturbation is sufficiently small, $v_q$ has the required side relative to every one of these pair-lines. This gives all triples involving $v_q$, and the induction gives the others. The same continuity, now for every pair including $v_q$, preserves the finite strict sidedness conditions for $F$ by choosing all deviations sufficiently small. Reversing the selected side gives the other orientation.
\end{proof}

\begin{lemma}[Finite window and endpoint caps]\label{lem:window}
Given finitely many distinct source lines and reader points off those lines in a topological affine plane, there is a compact convex window containing the readers and all source crossings in its interior and meeting every source line there. At the two endpoints of each source chord, one may insert arbitrarily small ordered endpoint clusters such that their union is in convex position, every within-cluster pair-line has the readers and opposite cluster on its interior side, and every intercluster join preserves every reader's source-line side.
\end{lemma}
\begin{proof}
Choose two directions different from all source directions and take parallel sweep lines before and after the readers, the source crossings and one chosen point of each source line in each direction. The four inward closed halfplanes form a convex quadrilateral $W$. The two sweep parameters give coordinates: lines of different directions intersect uniquely and continuously, so the intersection of two bounded parameter strips is compact. Choose the sweeps generically so no source endpoint is a corner of $W$.

At a source endpoint $\alpha$, its window side is transverse to the source and has all readers and the opposite endpoint $\beta$ strictly inside. Move a nearby parallel support slightly inward and choose distinct ordered sites on a short segment of it, with the first and last sites on opposite sides of the source. Apply Lemma~\ref{lem:convex-chain}, taking deviations small enough to stay inside $W$. Do the same at $\beta$. Choose the triple signs to follow the boundary order around the two caps. A triple wholly in one cap has this orientation by construction; a triple with two points in one cap and one in the other has it by the support-side condition. Thus the union has the convex cyclic order with each class contiguous. Continuity at the two distinct chord endpoints preserves the side of each reader under every intercluster join. All choices involve finitely many strict conditions and can be made simultaneously.
\end{proof}

The last lemma supplies the local crossings that collapse when a whole cluster shrinks to one point. Continuity alone will be used only for crossings whose limiting endpoints are distinct.

\begin{figure}[t]
\centering
\begin{tikzpicture}[scale=.85,every node/.style={font=\small}]
\draw[gray!60] (0,0) circle (3);
\draw[dashed,gray!75] (-3,0)--(3,0) node[pos=.6,below] {$L_i$};
\draw[very thick] (165:3) arc (165:195:3);
\draw[very thick] (-15:3) arc (-15:15:3);
\coordinate (am) at (192:3); \coordinate (ap) at (168:3);
\coordinate (bm) at (-12:3); \coordinate (bp) at (12:3);
\coordinate (a) at (183:3); \coordinate (b) at (3:3);
\foreach \v in {am,ap,bm,bp,a,b}{\fill (\v) circle (1.7pt);}
\node[left=3pt] at (am) {$a_i^-$}; \node[left=3pt] at (ap) {$a_i^+$};
\node[right=3pt] at (bm) {$b_i^-$}; \node[right=3pt] at (bp) {$b_i^+$};
\node at (-2.6,1.1) {$A_i$}; \node at (2.6,1.1) {$B_i$};
\coordinate (z) at (.3,1.7); \fill (z) circle (1.8pt) node[above] {$z\ (+)$};
\draw[thick] (z)--(am); \draw[thick] (z)--(bm);
\draw[very thick] (a)--(b) node[pos=.5,below=3pt] {$ab$};
\draw[gray!70] (-1.25,-2.4)--(1.25,2.4) node[above right] {$L_j$};
\node[gray!80] at (1.6,-2.4) {$W$};
\end{tikzpicture}
\caption{Completeness uses outward convex endpoint chains. The diagram enlarges the short circle arcs for visibility; in the construction they are small enough to preserve every required reader side. A positive reader joins the two negative extreme ports. The same finite four-point argument applies to either reader edge and every independent own-core edge.}
\label{fig:transverse-cap}
\end{figure}
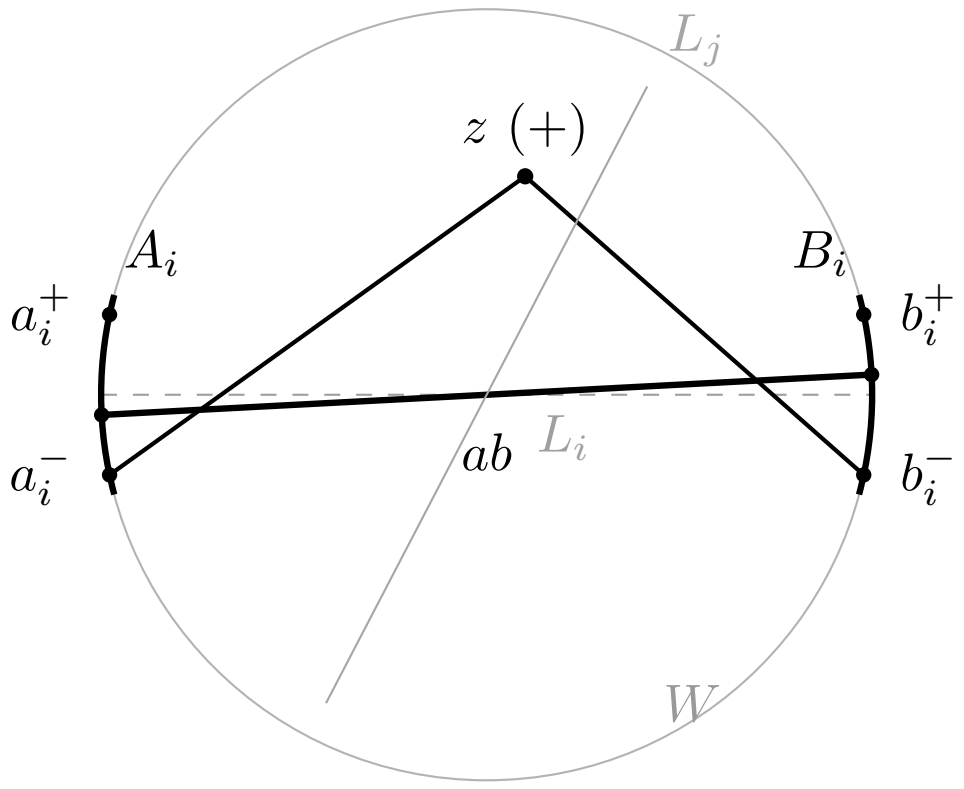

\begin{lemma}[Bipolar completeness placement]\label{lem:dense-completeness}
If $\mathcal S$ has a bipolar straight-line realization, its graph has a straight-line drawing with at least
\begin{align}
 U_{\mathcal S}={}&n\binom q2^2+\binom n2q^4+nq^2
 +2Rq(q-1)+(n-1)Rq^2.\label{eq:dense-threshold}
\end{align}
If instead $\mathcal S$ has a bipolar realization in a topological affine plane, its graph has a pseudolinear drawing reaching the same threshold.
\end{lemma}
\begin{proof}
Fix a bipolar realization. Perturb the source lines and witnesses while preserving all prescribed signs, so that source crossings are finite and simple and every witness avoids every source line. In the straight-line case, take a large closed disk $W$ containing all witnesses, $P,M$, and source crossings. At the two endpoints $\alpha_i,\beta_i$ of each chord, place its core classes on sufficiently short circle arcs. Within-arc joins have all readers and the opposite arc on their strict interior side: shrinking-arc secants approach a supporting tangent. Interarc joins approach the source chord and preserve every reader's source side. Taking the disk large and the arcs small realizes these finitely many strict conditions. Figure~\ref{fig:transverse-cap} shows the ordering.

In the topological case, Lemma~\ref{lem:window} supplies a convex window and endpoint caps with exactly these properties. In either case choose the minus and plus ports at the extremes on their respective sides of $L_i$, with all other vertices between them. Each core's two classes have a convex cyclic order with each class contiguous. Thus every choice of two vertices from each class gives exactly one crossing, for $\binom q2^2$ internal crossings.

For a positive reader $z$, fix its negative extreme port $a_i^-$. Against any independent own-core edge $ab$, extreme-port ordering puts $a_i^-$ and $z$ on opposite sides of the join $ab$. Put $p=a_i^-$. The within-cap support condition puts $z,b$ on the same side of $pa$. Also $a,z$ are on the same side of $pb$: $a$ lies inward from the negative extreme, and $z$ is positive for every intercap join. Thus
$\chi(p,a,z)=\chi(p,a,b)=\chi(p,z,b)$,
putting $a,b$ on opposite sides of $pz$. The two segments or pseudosegments cross properly. The argument at $b_i^-$ and for negative readers is identical. Each pair contributes $2q(q-1)$ own-core crossings, including edges incident with its other port. Lemma~\ref{lem:bridge} justifies the same criterion in the topological plane.

Every source crossing $L_i\cap L_j$ is interior to both limiting chords. Small clusters preserve these proper crossings, so every edge of $C_i$ crosses every edge of $C_j$, contributing $q^4$. Similarly $PM$ crosses every core edge, contributing $q^2$ per row. For a reader $z$ of row $i$ and a foreign source line $L_j$, the endpoints $\alpha_i,\beta_i$ lie on opposite sides of $L_j$. Exactly one of the limiting joins $z\alpha_i,z\beta_i$ crosses $L_j$, inside $W$. Small clusters preserve exactly one reader crossing with every foreign core edge, contributing $q^2$ per reader pair.

These five controlled layers sum to~\eqref{eq:dense-threshold}; crossings among readers and $PM$ add a nonnegative amount. All choices concern finitely many strict conditions and can be made simultaneously. In the topological case, a generic perturbation removes collinear triples. By Section~\ref{sec:drawings} the resulting points and pair-lines can be placed in $\mathbb D$, which gives a pseudolinear drawing. In the Euclidean case all edges remain straight.
\end{proof}

\subsection{Soundness: reaching the threshold forces the signs}\label{subsec:dense-soundness}\label{subsec:unequal}

There are five controlled crossing layers: internal cores, distinct cores, $PM$ against cores, and readers against their own and foreign cores. Only the last layer can exceed its completeness value. We charge that excess to missing core--core crossings, leaving a budget for failed rows.

All soundness statements below concern straight-line drawings. We prove the estimate once with a core $K_{q_i,q_i}$ in row $i$, where $q_i\ge4$. The uniform construction has $q_i=q$; taking $q=2R+3$ suffices. Its ports, readers, and decoder are unchanged, and Lemma~\ref{lem:dense-completeness} gives the attainable threshold
\begin{align}
 U={}&\sum_i\left[\binom{q_i}{2}^{\!2}+q_i^2+2R_iq_i(q_i-1)\right]\notag\\
 &+\sum_{i<j}\left[q_i^2q_j^2+R_iq_j^2+R_jq_i^2\right].\label{eq:unequal-U}
\end{align}
For equal sizes this is $U_{\mathcal S}$ in~\eqref{eq:dense-threshold}.

\begin{lemma}[Halfplane deficit]\label{lem:halfplane-deficit}
Fix $f\in C_j$, $i\ne j$. Designate its two halfplanes as the intended sides of $A_i,B_i$, choosing the orientation with at most $q_i$ misplaced vertices. If their respective numbers are $x,y$, then
\begin{equation}\label{eq:halfplane-deficit}
 \delta_i(f):=q_i^2-\operatorname{cr}(C_i,\{f\})
 \ge q_i(x+y)-2xy\ge\tfrac{q_i}{2}(x+y).
\end{equation}
Vertices on $\ell(f)$ may be assigned to either halfplane for bookkeeping.
\end{lemma}
\begin{proof}
The two orientations have error totals summing to $2q_i$, so $x+y\le q_i$. At most $(q_i-x)(q_i-y)+xy$ core edges have separated endpoints and can cross $f$. An on-line endpoint cannot give a proper crossing, so its provisional assignment only enlarges this bound. Finally $2xy\le(x+y)^2/2\le q_i(x+y)/2$.
\end{proof}

\begin{lemma}[Pair charging]\label{lem:pair-charge}
Put $\Delta_{ij}=q_i^2q_j^2-\operatorname{cr}(C_i,C_j)$ and
$\lambda_{ij}=1-2R_i/q_i-2R_j/q_j$. Then
\begin{align}
 &\operatorname{cr}(C_i,C_j)+\operatorname{cr}(\mathcal R_i,C_j)+\operatorname{cr}(\mathcal R_j,C_i)\notag\\
 &\qquad\le q_i^2q_j^2+R_iq_j^2+R_jq_i^2-\lambda_{ij}\Delta_{ij}.
 \label{eq:dense-pair-charge}
\end{align}
\end{lemma}
\begin{proof}
Against $f\in C_j$, a reader pair with both ports correctly classified contributes at most one crossing: its ports are on opposite sides, or an on-line port makes its incident segment unable to cross. Two crossings therefore require a misplaced port. Lemma~\ref{lem:halfplane-deficit} gives
\[
 \operatorname{cr}(\mathcal R_i,\{f\})\le R_i+R_i(x+y)
 \le R_i+\frac{2R_i}{q_i}\delta_i(f).
\]
Summing over the $q_j^2$ edges of $C_j$ gives
$\operatorname{cr}(\mathcal R_i,C_j)\le R_iq_j^2+(2R_i/q_i)\Delta_{ij}$.
Add the symmetric bound and the core contribution $q_i^2q_j^2-\Delta_{ij}$.
\end{proof}

\begin{lemma}[Defect budget]\label{lem:unequal-budget}
Assume $\lambda_{ij}\ge0$ for every $i\ne j$. Let $H$ consist of the readers and $PM$, and let $B_H$ bound its crossings in every drawing. Call a row \emph{bad} if it has no fully designated candidate, and \emph{good} otherwise. For every $L\ge0$, a drawing with $\operatorname{cr}(D)\ge U-L$ satisfies
\begin{equation}\label{eq:bad-budget}
 \sum_{i\text{ bad}}(q_i-2)^2\le B_H+L.
\end{equation}
Every drawing has at most $U+B_H$ crossings, and one may always use $B_H=B:=\binom{2R+1}{2}$. The graph has $|V|+2+2\sum_iq_i$ vertices, and a bipolar realization gives a drawing reaching $U$.
\end{lemma}
\begin{proof}
Let $\Delta_i^{\rm int}=\binom{q_i}{2}^{\!2}-\operatorname{cr}(C_i,C_i)$ and
\[
 \eta_i=[q_i^2-\operatorname{cr}(PM,C_i)]
       +[2R_iq_i(q_i-1)-\operatorname{cr}(\mathcal R_i,C_i)].
\]
These deficits are nonnegative by Lemma~\ref{lem:dense-maxima}, with $q_i$ in place of $q$. Partitioning the crossing layers and applying Lemma~\ref{lem:pair-charge} gives
\begin{equation}\label{eq:unequal-global}
 \operatorname{cr}(D)\le U+\operatorname{cr}(H)
 -\sum_i\eta_i-\sum_i\Delta_i^{\rm int}-\sum_{i<j}\lambda_{ij}\Delta_{ij}.
\end{equation}
Each of the $(q_i-2)^2$ candidates in a bad row misses a required crossing with $PM$ or an own reader. These missing pairs are distinct because their candidate edges differ. Thus $\eta_i\ge(q_i-2)^2$ for every bad row. Discarding the other nonnegative deficits in~\eqref{eq:unequal-global} proves~\eqref{eq:bad-budget} and the upper bound $U+B_H$. The size formula is immediate. For straight-line completeness use the Euclidean endpoint placement of Lemma~\ref{lem:dense-completeness} with $q_i$ points in each cluster.
\end{proof}

\begin{corollary}[Candidate gap]\label{lem:candidate-gap}
For uniform size $q$, every drawing reaching $U_{\mathcal S}$ decodes every row whenever
\[
 q\ge2\max_{i<j}(R_i+R_j),\qquad (q-2)^2>B_H;
\]
the first condition is vacuous for one row. More precisely, any drawing with a bad row has at most $U_{\mathcal S}+B_H-(q-2)^2$ crossings. In particular, $q=2R+3$ satisfies both conditions with $B_H=B$.
\end{corollary}
\begin{proof}
The first condition makes every $\lambda_{ij}$ nonnegative; equation~\eqref{eq:unequal-global} gives the quantitative bound, and the second condition excludes a bad row. For $q=2R+3$, $\lambda_{ij}\ge3/q$ and $(q-2)^2=(2R+1)^2>B$.
\end{proof}

\begin{proposition}[Dense bipolar sidedness encoding]\label{prop:dense-encoding}
From a partial sidedness specification $\mathcal S$ one can construct in polynomial time the simple unweighted graph with $q=2R+3$ and threshold~\eqref{eq:dense-threshold}, with
\[
 |V(G_{\mathcal S})|=|V|+2+2nq,\qquad
 |E(G_{\mathcal S})|=nq^2+2R+1.
\]
Every straight-line drawing reaching $U_{\mathcal S}$ realizes $\mathcal S$ on existing core-edge supporting lines and the original witness vertices. A bipolar straight-line realization of $\mathcal S$ gives $\maxrcr(G_{\mathcal S})\ge U_{\mathcal S}$.
\end{proposition}
\begin{proof}
Combine Corollary~\ref{lem:candidate-gap}, Lemma~\ref{lem:candidate-decoder}, and completeness. The sizes follow from the construction, with $q=O(|\Gamma|+n)$.
\end{proof}

For the coordinate bound, erasing bad rows leaves a realized partial sign system: choose a fully designated candidate independently in every good row, keeping all witness vertices fixed. Taking $q_i\ge8R_i$ gives $\lambda_{ij}\ge1/2$. A fixed number of indispensable rows can be protected by $q_i\ge\max\{8R_i,2R+3\}$, since one failure would exceed $B$; their total vertex cost is $O(R)$.

\section{\texorpdfstring{$\ER$}{ER}-completeness and separation from the pseudolinear maximum}\label{sec:hardness}

Both results of this section apply the encoding of Section~\ref{sec:dense} to a pseudoline arrangement. For $\ER$-completeness the arrangement is an arbitrary instance of \textsc{Simple Stretchability}. For the separation it is one fixed nonstretchable arrangement: pseudolines realize its signs and reach the threshold, and straight lines cannot.

For the hardness proof we use the complete affine cell-sign system of a wiring diagram $\mathcal A=\{L_1,\ldots,L_n\}$. The forward implication is immediate: a stretching realizes these signs by one point per cell. The only nontrivial issue is exact recovery in the converse---showing that straight lines realizing all cell signs must realize the original labeled pseudoline arrangement.

\subsection{Recovering an arrangement from cell signs}

Let $\mathcal C(\mathcal A)$ be the affine cells. For every cell $C$ introduce a formal witness $v_C$ and prescribe its complete sign vector against the $n$ pseudolines:
\[
 \mathcal S_{\mathcal A}=(\{v_C:C\in\mathcal C(\mathcal A)\},[n],[n]\times\mathcal C(\mathcal A),s),
 \qquad s(i,C)=\side_{L_i}(C).
\]
Put $m=|\mathcal C(\mathcal A)|=1+n+\binom n2$; thus this complete sign system has polynomial size.

\begin{proposition}[Cell signs determine stretchability]\label{prop:cell-sign-stretchability}
The complete affine cell-sign system of $\mathcal A$ is realizable by oriented straight lines if and only if $\mathcal A$ is stretchable.
\end{proposition}
\begin{proof}
If $\mathcal A$ is stretchable, choose one point in each cell of a realizing straight-line arrangement.

Conversely, suppose oriented straight lines $\ell_1,\ldots,\ell_n$ and points $q_C$ realize all complete cell signs. The $m$ prescribed vectors are distinct, so the points occupy at least $m$ cells. An arrangement of $n$ affine lines has at most $m$ cells; hence equality holds, the lines are simple, and their complete affine cell-sign set is exactly that of $\mathcal A$.

\emph{A common frame.} The top and bottom cells of $\mathcal A$ have the all-positive and the all-negative vector. Let $p$ and $q$ be the points $q_C$ for these two cells. Every $\ell_i$ has $p$ on its positive side and $q$ on its negative side. Rotate the plane so that $p-q$ points vertically upward. Then no $\ell_i$ is vertical, and its positive side lies above it. This remains true after a small further rotation that gives all crossings different abscissas. Now $\ell_1,\ldots,\ell_n$ form a wiring diagram $\mathcal B$, and $\mathcal A$ and $\mathcal B$ have the same sign vectors, with $+$ meaning above. We show that $\mathcal B$, or its reflection in a vertical line, has the same order at the left end as $\mathcal A$ and the same order of crossings along each line. Then this straight-line arrangement stretches $\mathcal A$.

\emph{Three lines.} Consider three lines $x,y,z$ of a wiring diagram, in this order from bottom to top at the left end. The lines $x$ and $z$ are not neighbors among the three at either end, so $xz$ is the second of the three crossings. Hence either $xy$ comes first and $yz$ last, or $yz$ first and $xy$ last. In the first case, just after $xy$ the line $y$ is below both $x$ and $z$, so some cell lies above $y$ and below $x,z$. No cell lies below $y$ and above $x,z$: that would need a place before $xy$ and after $yz$. In the second case the roles are exchanged. The three lines have seven cells, so all other sign patterns occur. Every such cell contains a cell of the whole diagram. Thus exactly one of the eight sign patterns on $x,y,z$ is missing. In it, $y$ has one sign and $x,z$ have the other, and the sign of $y$ tells which of $xy$ and $yz$ comes first.

\emph{Comparing the two diagrams.} The sign vectors of $\mathcal A$ and $\mathcal B$ agree, so the same pattern is missing for every three lines. Therefore the same line is the middle one at the left end. A linear order is determined up to reversal by the middle element of every three, so the left orders of $\mathcal A$ and $\mathcal B$ are equal or reverse to each other. In the second case reflect $\mathcal B$ in a vertical line. This reverses its left order and keeps all sign vectors. Now the left orders are equal. For every three lines the missing pattern determines the order of their three crossings. Any two crossings on one line belong to three lines, so they have the same order in both diagrams.
\end{proof}

\subsection{\texorpdfstring{$\ER$}{ER}-completeness of the rectilinear problem}\label{sec:er-complete}

We prove Theorem~\ref{thm:main} and extend it to weighted graphs. Theorem~\ref{thm:girth}, the version for sparse graphs of large girth, is proved in Appendix~\ref{sec:girth-proof}.

Membership is the easy half, and Bald et al.~\cite{BaldJohnsonLiu2016} already observed it. The coordinates of the vertices serve as the real variables.

\begin{lemma}[Membership in $\ER$]\label{lem:mrc-er}
MRCN belongs to $\ER$.
\end{lemma}
\begin{proof}
Give each graph vertex $v$ two real coordinate variables $(x_v,y_v)$. For points $a,b,c$, write $\Delta(a,b,c)=(x_b-x_a)(y_c-y_a)-(y_b-y_a)(x_c-x_a)$. For every independent edge pair $e=ab$, $f=cd$, introduce a selector $z_{ef}$ and impose $z_{ef}(z_{ef}-1)=0$, so $z_{ef}\in\{0,1\}$. If $z_{ef}=1$, require $\Delta(a,b,c)\Delta(a,b,d)<0$ and $\Delta(c,d,a)\Delta(c,d,b)<0$; these are exactly the strict orientation conditions that the two segments cross properly. Thus $z_{ef}=1$ certifies a crossing that is counted toward the threshold. Finally require $\sum z_{ef}\ge K$. Existential real formulas allow polynomial-size Boolean combinations of polynomial equalities and inequalities, so these implications have a polynomial-size encoding. Conversely, a satisfying assignment certifies $K$ proper segment crossings. The strict inequalities are open conditions, so the coordinates may be perturbed slightly to put the drawing in general position while preserving all selected crossings. This is the maximization analogue of Schaefer's existential-real formulation for rectilinear crossing minimization~\cite[Section~3]{Schaefer2010}.
\end{proof}

For hardness we first bring the sign system into bipolar form.

\begin{lemma}[Computable bipolarization of a wiring diagram]\label{lem:wiring-bipolar}
From the wiring diagram of $\mathcal A$ one can compute in polynomial time a row-flip-equivalent complete sign system $\widehat{\mathcal S}_{\mathcal A}$ with two distinguished opposite cells $C_P,C_M$ whose sign vectors are respectively $(+,\ldots,+)$ and $(-,\ldots,-)$. If $\mathcal A$ is stretchable, every straight realization of the same complete cell-sign system contains points $P\in C_P$ and $M\in C_M$ giving a bipolar realization of $\widehat{\mathcal S}_{\mathcal A}$.
\end{lemma}
\begin{proof}
Beyond all wiring crossings, the top and bottom cells have opposite sign vectors, computable by a sweep. Flip each row on which the top cell is negative. The two vectors become all-positive and all-negative, and row flips preserve stretchability. Every realization of the normalized complete table contains these two cells; choosing a point in each supplies $P,M$.
\end{proof}

\begin{proof}[Proof of Theorem~\ref{thm:main}]
Given $\mathcal A$, construct $\widehat{\mathcal S}_{\mathcal A}$ by Lemma~\ref{lem:wiring-bipolar}, then construct $(G_{\mathcal A},U_{\mathcal A})$ by Proposition~\ref{prop:dense-encoding}. If $\mathcal A$ is stretchable, the normalized complete sign system has a bipolar straight-line realization, so completeness gives $\maxrcr(G_{\mathcal A})\ge U_{\mathcal A}$. Conversely, a drawing reaching the threshold yields a straight-line realization of the complete sign system by the soundness direction of Proposition~\ref{prop:dense-encoding}; undoing the fixed row flips and applying Proposition~\ref{prop:cell-sign-stretchability} stretches $\mathcal A$. Thus
\[
 \mathcal A\text{ stretchable}\quad\Longleftrightarrow\quad
 \maxrcr(G_{\mathcal A})\ge U_{\mathcal A}.
\]
For $m=|\mathcal C(\mathcal A)|=O(n^2)$ we have $|\Gamma|=nm$, $R=nm+2n$, $q=O(nm)$, and
\[
 |V(G_{\mathcal A})|=m+2+2nq=O(n^2m)=O(n^4),
\]
so the reduction is polynomial. \textsc{Simple Stretchability} is $\ER$-complete~\cite[Section~2]{Schaefer2010}, giving $\ER$-hardness; Lemma~\ref{lem:mrc-er} gives membership.
\end{proof}

\begin{corollary}[Weighted graphs]\label{cor:weighted}
The positive-integer weighted MRCN problem is $\ER$-complete.
\end{corollary}

\begin{proof}
Hardness follows from Theorem~\ref{thm:main} by assigning every edge weight $1$. For membership, use the existential coordinate formulation from Lemma~\ref{lem:mrc-er} and replace $\sum z_{ef}\ge K$ by $\sum_{\{e,f\}}w(e)w(f)z_{ef}\ge K$. The weight products have polynomial bit length. Corollary~\ref{cor:weighted-bounded} gives the bounded-degree version.
\end{proof}

\begin{corollary}[Explicit promise gap]\label{cor:promise-gap}
For $q=2R+3$, a drawing with any bad row has at most $U_{\mathcal S}-g$ crossings, where
\[
 g=(q-2)^2-\binom{2R+1}{2}=2R^2+3R+1.
\]
Consequently the stretchability reduction proves $\ER$-hardness of distinguishing $\maxrcr(G)\ge U_{\mathcal S}$ from $\maxrcr(G)\le U_{\mathcal S}-g$.
\end{corollary}
\begin{proof}
Apply~\eqref{eq:unequal-global}. Every drawing of a NO instance has a bad row; completeness supplies the YES threshold.
\end{proof}

\subsection{A graph whose pseudolinear maximum exceeds its rectilinear maximum}\label{sec:separation}

The hardness proof uses every cell. For the separation it suffices to keep ten partial cell signs on eight affine lines, in addition to the two reference points. The following strings are read by columns $1,\ldots,8$; a dot means that no sign is prescribed.
\begin{center}\ttfamily
-...-.-+\quad --+.+...\quad -+-.-+++\quad -..-+-+-\quad +-....+-\\
+.-+..+.\quad ..+.-.+.\quad ..+..-.+\quad +.+-.+--\quad ++.+-.-.
\end{center}

\begin{lemma}[Sparse obstruction]\label{lem:obstruction}
These signs, with $P$ all positive and $M$ all negative, admit a pseudoline realization but no straight realization.
\end{lemma}
\begin{proof}
Take Ringel's nine projective pseudolines~\cite{Ringel1956,FelsnerGoodman2017}, with member $0$ as the line at infinity. The ten strings extend to cells of this arrangement. In the other direction, the signs force its entire triple table: first the slope order and then the crossing orders on the lines. Appendix~\ref{sec:ringel-data} gives the finite deductions and a direct determinant contradiction, so nonrealizability does not depend on identifying the labeling with a published drawing.
\end{proof}

\begin{proof}[Proof of Theorem~\ref{thm:separation}]
The reader counts are $(10,6,8,6,8,6,10,8)$, so $R=62$. Take $q=72$. All pair-charge coefficients are positive. In a straight drawing some row must fail by Lemmas~\ref{lem:candidate-decoder} and~\ref{lem:obstruction}. We sharpen the estimate for the residual graph $H$ of readers and $PM$ in both directions.

\emph{Straight upper bound.} Its $125$ edges give $\binom{125}2$ pairs. Exclude $\sum_v\binom{\deg_H(v)}2=876$ adjacent pairs and one more pair per four-cycle, since at most one opposite pair can cross. Each opposite pair determines its cycle uniquely here: the reader graph is bipartite and $PM$ lies on no four-cycle. There are $309$ cycles, obtained by summing $\binom{|N_H(z)\cap N_H(w)|}2$ over pairs of distinct reader vertices $z,w$ (including $P,M$). Thus $B_H=6565$.

\emph{Pseudolinear lower bound.} In the placement of Lemma~\ref{lem:dense-completeness} each reader pair is a two-edge path between caps. Two such paths in different modules with distinct reader vertices must cross: at the limiting chord endpoints they join alternating boundary points inside the window. Choose the reader points generically so these intersections are proper and persist for small caps. This gives
$\binom{62}2-\sum_i\binom{R_i}2-\sum_z\binom{r_z}2=1525$
crossings, where $r_z$ counts rows using $z$.

In the same module a positive and a negative reader give two more crossings, one at each cap. Indeed, write $p^-,p^+$ for its extreme ports and $z,w$ for the positive and negative readers. At the limiting cap point $\alpha$ the rays to $z,w$ straddle the chord direction inside the inward halfplane. Thus their order there is opposite to their attachment order: $z$ joins $p^-$ and $w$ joins $p^+$. More explicitly, orient the plane locally so $z$ is left of the inward chord. Then $\chi(\alpha,z,w)=-$ by the linear radial order in that halfplane (as in Section~\ref{sec:planar}), while $\chi(p^-,p^+,z)=\chi(p^-,p^+,w)=-$ by the cap support condition. For small caps these signs give both tests in~\eqref{eq:crossing-criterion} for $p^-z,p^+w$. If $R_i^\pm$ count the two signs, this adds $2\sum_i R_i^+R_i^-=244$.

With $U_{\mathcal S}=807{,}658{,}272$, equation~\eqref{eq:unequal-global} and these counts give
\[
 \maxpcr(G)-\maxrcr(G)\ \ge\ 1525+244+(72-2)^2-6565=104 .
\]
There are $12+16q=1164$ vertices and $8q^2+125=41{,}597$ edges. Proposition~\ref{prop:abstract} gives the abstract-order-type formulation.
\end{proof}

\section{A polynomial-time approximation algorithm via convex drawings}\label{sec:approx}

We compare convex drawings with the pseudolinear maximum. Convex drawings are straight-line drawings and $\maxrcr(G)\le\maxpcr(G)$, so the results apply equally to the rectilinear problem. Some convex drawing has at least $\tfrac12\maxpcr(G)$ crossings (Proposition~\ref{prop:bitonic}), and a polynomial-time algorithm finds one with at least $\tfrac{11}{25}\maxpcr(G)$ in expectation (Proposition~\ref{prop:gw-convex}).

In a uniformly random circular order every independent pair of edges crosses with probability $1/3$. Hence some convex drawing has at least a third of all independent pairs crossing, as Verbitsky observed~\cite[Theorem~1]{Verbitsky2008}. On $3$-colorable graphs some convex drawing reaches half of these pairs~\cite[Lemma~4.1]{KangEtAl2008}, \cite[Lemma~1]{ChimaniEtAl2018}. We add a simple observation for all graphs, which we have not found stated before: compared with the crossings of a given drawing, instead of all independent pairs, one half is always possible.

\begin{proposition}[Convex drawings keep half the crossings]\label{prop:bitonic}
Every pseudolinear drawing has a convex drawing with at least half its crossing count, also for positive weights.
\end{proposition}
\begin{proof}
We may assume at least four vertices. By the proof of Proposition~\ref{prop:abstract} there is an abstract order type $\chi$ in which every crossing of the drawing is a crossing. Since $\chi$ is acyclic, it has vertices $p,q$ with $\chi(p,q,x)=+$ for every other $x$~\cite{BjornerEtAl1999}. Put $p$ first, and for the other vertices let $x<y$ when $\chi(p,x,y)=+$. This is a linear order with $q$ second: if $x<y<z<x$, the three products of Corollary~\ref{cor:np} for $p$ and $q,x,y,z$ would all be positive.

\emph{Crossing edges have overlapping endpoint intervals.} Let $a<b<c<d$. We show that $ab$ and $cd$ do not cross. If $a=p$, then $\chi(a,b,c)=\chi(a,b,d)$. Now let $a\ne p$ and suppose that they cross. The three products for $a$ and $b,c,d,p$ have the signs of $\chi(a,b,c)$, $-\chi(a,b,d)$ and $\chi(a,c,d)$. The first two agree, so $\chi(a,c,d)=\chi(a,b,d)=:s$. The three products for $b$ and $a,c,d,p$ have the signs of $-\chi(a,b,c)$, $\chi(a,b,d)$ and $-\chi(b,c,d)$. The first two equal $s$, so $\chi(b,c,d)=s$. Hence $\chi(c,d,a)=\chi(c,d,b)=s$, and $ab$ and $cd$ do not cross, a contradiction.

Give each vertex an independent fair bit. Place the zeros on a circle in increasing order and then the ones in decreasing order. On four endpoints $1<2<3<4$, the pair $12,34$ cannot have crossed originally. The two open arcs between $1$ and $4$ separate $2$ and $3$ exactly when their bits differ. Thus $13,24$ alternate for equal middle bits and $14,23$ for different ones. Each original crossing survives with probability $1/2$. Take expectations.
\end{proof}

The proof starts from a given drawing, and an optimal one is NP-hard to find. We now turn to an algorithm that needs only the input graph. It improves the guarantee $1/3$ of a random order, which Bald et al.~\cite{BaldJohnsonLiu2016} derandomized.

Finding the best convex drawing is an \emph{ordering constraint satisfaction problem}: each independent pair of edges asks that its four endpoints alternate. If the constraints of this form may be placed on arbitrary quadruples, it is hard under the Unique Games Conjecture to beat a random order by any constant factor~\cite[Theorem~1.3]{GuruswamiEtAl2011}. Here the constraints come from the edges of one graph, and this structure allows a better ratio.

\begin{proposition}[An $\tfrac{11}{25}$-approximation algorithm]\label{prop:gw-convex}
On simple unweighted graphs a randomized polynomial-time algorithm returns a cyclic vertex order with expected crossing count at least $\tfrac{11}{25}\maxpcr(G)$. In particular, this is at least $\tfrac{11}{25}\maxrcr(G)$, and the resulting drawing is straight-line.
\end{proposition}
\begin{proof}
Write $m=|E(G)|$ and $C=\maxpcr(G)$.

\emph{The algorithm.} If $m<10^{13}$, try all circular orders of the nonisolated vertices (there are at most $2m$ such vertices) and return the best one with the isolated vertices inserted anywhere. This suffices by Proposition~\ref{prop:bitonic}. The bound $10^{13}$ is chosen for a short proof, not for use in practice. Now let $m\ge10^{13}$. Let $H$ be the set of vertices of degree at least $7m/8$ if there are any, and otherwise the set of vertices of degree at least $m/10^4$. We call the vertices in $H$ \emph{hubs}. Let $S$ be the set of the other vertices all of whose neighbors are hubs, and let $F=G-(H\cup S)$. Compute an approximate maximum cut $A,B$ of $F$. Place $H,A,S,B$ consecutively on the circle and order each of the four blocks uniformly and independently.

The cut comes from the algorithm of Goemans and Williamson~\cite{GoemansWilliamson1995}, which was derandomized by Mahajan and Ramesh~\cite{MahajanRamesh1999}. For every fixed $\varepsilon>0$ a deterministic polynomial-time algorithm attains the ratio $(1-\varepsilon)\alpha_{\rm GW}$~\cite[Theorem~1.3]{GilibertiHarris2025}. The cut has at least $\alpha=0.878<\alpha_{\rm GW}$ times the maximum number $M$ of cut edges of $F$. Only the circular order is random.

\emph{Notation.} Let $k=|H|$. Every edge of $G$ that avoids $H$ is an edge of $F$. Let $h$ edges join two hubs, let $x$ edges join a hub to $A\cup B$, let $y$ edges join a hub to $S$, and let $p$ be the number of edges of $F$, so $m=h+x+y+p$. Let $q\ge\alpha M$ of the edges of $F$ be cut, and recall $p/2\le M\le p$. Finally, let $b_1$ count the independent pairs among the $x+y$ edges with exactly one end in $H$, and $b_2$ those among the $p$ edges of $F$.

\emph{Scoring the order.} The expected score is at least
\begin{equation}\label{eq:block-score}
 \tfrac12b_1+yq+\bigl(\tfrac x2-k\bigr)q+\tfrac12b_2-\tfrac16p(p-q).
\end{equation}
Exchanging the hubs of two independent edges with one end in $H$ changes whether they cross, so they cross with probability $1/2$. An edge from $H$ to $S$ crosses every cut edge. An edge from $H$ to $v\in A$ crosses a cut edge with end $a\in A$, $a\ne v$, for exactly one of the two orders of $a$ and $v$, and similarly in $B$. A cut edge shares an end with at most $2k$ of the $x$ edges. This gives the first three terms. Now take two independent edges of $F$. They cross with probability $1/2$ if both are cut. If one is uncut they cross with probability $1/3$, unless both are uncut and in different blocks, when they never cross. Let $u=p-q$ edges be uncut, of which $u_A$ lie in $A$ and $u_B$ in $B$. The loss from $b_2/2$ is at most
\[
 \tfrac16\Bigl[(p-u)u+\tbinom u2\Bigr]+\tfrac13u_Au_B\le\tfrac16\Bigl[(p-u)u+\tfrac{u^2}2\Bigr]+\tfrac{u^2}{12}=\tfrac16pu .
\]

\emph{Two counting bounds.} Fix a maximizing pseudolinear drawing. The support of an edge $e$ gives a cut of $F$ that contains every edge of $F$ crossing $e$, with the ends of $e$ assigned arbitrarily. So $e$ crosses at most $M$ edges of $F$, and
\begin{equation}\label{eq:block-upper}
 C\le b_1+\bigl(x+y+\tfrac p2\bigr)M+hm .
\end{equation}
Every vertex of $A\cup B$ is an end of an edge of $F$, so $|A\cup B|\le2p$. Each hub therefore meets at most $2p$ of the $x$ edges, and each vertex of $A\cup B$ meets at most $k$ of them. Counting the pairs of these edges that share an end gives
\begin{equation}\label{eq:block-pairs}
 b_1\ge\tbinom x2-\tfrac{2p-1}2x-\tfrac{k-1}2x\ge\tfrac12x(x-2p)-\tfrac12kx .
\end{equation}

\emph{A vertex of degree at least $7m/8$.} Two such vertices would meet at least $7m/4-1>m$ edges, so $H$ has one element. Hence $h=b_1=0$, $p\le m/8$ and $x\le2p$, so $y=m-p-x\ge5m/8$. By~\eqref{eq:block-upper} we have $C\le mM$. The $yq$ crossings between the edges from $H$ to $S$ and the cut edges are always present, and $yq\ge\frac58\alpha mM\ge\frac12C$.

\emph{The remaining case.} Now every degree is less than $7m/8$. The degrees sum to $2m$, so $k\le2\cdot10^4$ and $h\le k^2/2\le2\cdot10^{-5}m$. The degrees of the hubs sum to at most $m+h$, and every other degree is less than $10^{-4}m$. Hence the squares of all degrees sum to at most $\frac78m(m+h)+2\cdot10^{-4}m^2<0.8753m^2$, and $G$ has more than $0.0623m^2$ independent pairs of edges. In a uniformly random circular order each of them crosses with probability $1/3$, so
\begin{equation}\label{eq:block-dense}
 C\ge0.0207m^2 .
\end{equation}
In the same way $b_2\ge\frac12p^2-10^{-4}mp$. Put $\beta=\frac7{15}\alpha+\frac1{30}$, so $0.4430<\beta<0.4431$. In~\eqref{eq:block-score} first bound the term $-kq$ below by $-km$. Then the remaining coefficient of $q$ is nonnegative. Substitute $q\ge\alpha M$ and the bound on $b_2$, and subtract $\beta$ times~\eqref{eq:block-upper}. The expected score is at least $\beta C+R-E$, where
\[
 R=\bigl(\tfrac12-\beta\bigr)b_1+\tfrac1{12}p^2+(\alpha-\beta)yM-\gamma xM-\delta pM,\qquad
 E=km+\tfrac12\cdot10^{-4}m^2+\beta hm,
\]
with $\gamma=\beta-\frac\alpha2$ and $\delta=\frac\beta2-\frac\alpha6$. Both are positive, and $\beta$ is chosen so that $2\gamma+\delta=\frac1{12}$.

We claim that $R\ge-km$. The term with $y$ is nonnegative, and $M\le p$. If $x\le2p$, then $\gamma xM+\delta pM\le(2\gamma+\delta)p^2=\frac1{12}p^2$, so $R\ge0$. If $x>2p$, then $\gamma xM+\delta pM\le\frac1{12}p^2+\gamma(x-2p)p$. Since $\frac12-\beta>\gamma$ and $\frac x2>p$, the last term is at most $(\frac12-\beta)\cdot\frac12x(x-2p)$, which is at most $(\frac12-\beta)(b_1+\frac12kx)$ by~\eqref{eq:block-pairs}. This proves the claim.

The bounds on $k$ and $h$ give $E+km<5.9\cdot10^{-5}m^2$, which is less than $0.0029C$ by~\eqref{eq:block-dense}. The expected score is therefore at least $(0.4430-0.0029)C>\frac{11}{25}C$.
\end{proof}

\paragraph{Derandomization.}
The algorithm can be derandomized by standard methods. The cut is already deterministic. The method of conditional expectations chooses the circular order one position at a time. The conditional crossing probability of a pair of edges depends only on the blocks of its four endpoints and on the positions of those already placed, and it is computed exactly. The final order has at least the expected score, so the algorithm attains $\tfrac{11}{25}\maxpcr(G)$ on every run. This version also needs no uniform random orders, which cannot be sampled exactly in bounded time from fair coin flips.

\paragraph{Dependence on the cut ratio.}
Suppose that the cuts attain a ratio $\alpha\in[0.878,1]$. With a smaller threshold for hubs and a larger bound on $m$, the same proof gives the ratio $\frac7{15}\alpha+\frac1{30}-\varepsilon$ for every fixed $\varepsilon>0$. For $\alpha$ close to $\alpha_{\rm GW}$ this is about $0.4433$. For exact maximum cuts it is $\frac12-\varepsilon$, so in this argument the loss below $1/2$ comes from the approximation of the cut.

\section{Coordinate precision: upper and lower bounds}\label{sec:coord-framework}

We measure the coordinates of graph vertices. The arithmetic also uses intersections of entire edge supports, which need not lie on the drawn edges. Lemma~\ref{lem:height-span} explains why large span among these intersections forces high precision at the vertices themselves.

Bald et al.~\cite{BaldJohnsonLiu2016} observed that strict crossing constraints permit rational, and hence scaled integer, optimal drawings, but might require exponential precision. Such precision was already known for the minimum rectilinear crossing problem~\cite{Bienstock1991,Schaefer2010}. We quantify the maximum-side cost in terms of graph order $N$.

\subsection{Upper bound and arrangement span}\label{sec:coord-upper}

If $x=a/b\in\mathbb Q$ is in lowest terms with $b>0$, put $\operatorname{ht}(x)=\max\{|a|,b\}$. For a rational drawing $D$, let $\operatorname{ht}(D)$ be the maximum height of all vertex coordinates and put
\[
 b(D)=\left\lceil\log_2(\operatorname{ht}(D)+1)\right\rceil.
\]
Up to constant factors and additive constants, $b(D)$ is the maximum number of bits needed to store one rational coordinate. Large denominators count as well as large numerators: rescaling a drawing can replace large distances by small separations without reducing the required precision.

\begin{proposition}[Universal coordinate upper bound]\label{prop:coordinate-upper}
There is a constant $c_0>0$ such that, for every graph $G$ on $N$ vertices and every $K\le \maxrcr(G)$, there is an integer straight-line drawing of $G$ with at least $K$ crossings whose vertex coordinates have absolute value at most
\[
 2^{2^{c_0N}}.
\]
Thus every YES instance $(G,K)$ has a rational-coordinate witness using at most $2^{O(N)}$ bits per coordinate; in particular, some drawing attaining $\maxrcr(G)$ has this bound.
\end{proposition}
\begin{proof}
Take a drawing with at least $K$ crossings and perturb it into general position without losing any. Its labeled order type records the orientation sign of every vertex triple. By the standard realization theorem of Goodman, Pollack, and Sturmfels~\cite{GoodmanPollackSturmfels1989}, every realizable $N$-point order type has an integer realization on a doubly exponential grid. Proper crossing of two independent segments is determined by the orientation signs of their four endpoints, so a realization of the same order type preserves every crossing pair. It therefore still has at least $K$ crossings and satisfies the displayed bound. Taking $K=\maxrcr(G)$ gives the final statement.
\end{proof}

The same upper bound holds for positive weights, since it preserves every crossing pair. For the lower bound we compare this coordinate height with arrangement span. For an oriented line family $\mathcal L$, let $X(\mathcal L)$ be the set of unique finite intersections of distinct nonparallel members (coincident pairs contribute no point) and, when there are at least two distinct such points, put
\[
 \operatorname{span}(\mathcal L)=
 \frac{\max_{p,q\in X(\mathcal L)}\|p-q\|}
 {\min_{p\ne q\in X(\mathcal L)}\|p-q\|},
\]
as in McDiarmid and M\"uller~\cite{McDiarmidMuller2013}.

\begin{lemma}[Coordinate height controls line-arrangement span]\label{lem:height-span}
Let $D$ be a rational straight-line drawing with $\operatorname{ht}(D)\le h$, $h\ge1$, and let $\mathcal L$ be any finite family of lines through pairs of vertices of $D$ whose set of finite pairwise intersection points contains at least two distinct points. Then
\[
 \operatorname{span}(\mathcal L)<2^{11}h^{24}.
\]
\end{lemma}
\begin{proof}
Write a vertex $p=(a/b,c/d)$ in lowest terms with $|a|,b,|c|,d\le h$. It has integer homogeneous coordinates $P=(ad,cb,bd)$, whose entries have absolute value at most $h^2$. A supporting line through two graph vertices therefore has homogeneous coefficients of absolute value at most $2h^4$, and the intersection of two nonparallel supporting lines has homogeneous coordinates of absolute value at most $8h^8$. Put $\kappa=8h^8$. Every affine intersection coordinate is then a rational with numerator and denominator of absolute value at most $\kappa$. Distinct intersection points have distance at least $\kappa^{-2}$, while every pair has distance at most $2\sqrt2\,\kappa$. Hence
\[
 \operatorname{span}(\mathcal L)
 \le 2\sqrt2\,\kappa^3
 <2^{11}h^{24}.
\]
Parallel or coincident pairs contribute no unique finite intersection point, so no pairwise-nonparallel hypothesis is needed.
\end{proof}

\subsection{Lower bounds for near-optimal drawings}\label{sec:precision-proof}

\begin{figure}[t]
\centering
\begin{tikzpicture}[x=.94cm,y=.94cm,every node/.style={font=\small}]
\begin{scope}
\fill[blue!7] (0,0) rectangle (1.4,1.4);
\foreach \shift in {-.025,.025}{
 \draw[blue!35] (-.24,\shift)--(1.64,\shift);
 \draw[blue!35] (-.24,{1.4+\shift})--(1.64,{1.4+\shift});
 \draw[blue!35] (\shift,-.24)--(\shift,1.64);
 \draw[blue!35] ({1.4+\shift},-.24)--({1.4+\shift},1.64);
}
\draw[blue!70!black,thick] (-.24,0)--(1.64,0);
\draw[blue!70!black,thick] (-.24,1.4)--(1.64,1.4);
\draw[blue!70!black,thick] (0,-.24)--(0,1.64);
\draw[blue!70!black,thick] (1.4,-.24)--(1.4,1.64);
\foreach \x/\y/\lab/\pos in {.57/2.25/a/above,.82/-.85/b/below,2.5/.9/c/right,-1.1/.48/d/left}{
 \filldraw[fill=gray!8,draw=gray!60] ({\x-.12},{\y-.12}) rectangle ({\x+.12},{\y+.12});
 \foreach \dx in {-.16,0,.16}{\foreach \dy in {-.16,0,.16}{\fill ({\x+\dx},{\y+\dy}) circle (.65pt);}}
 \node[\pos=5pt] at (\x,\y) {$\lab$};
}
\draw[orange!85!black,dashed,thick] (.57,2.25)--(.82,-.85);
\draw[violet,dashed,thick] (-1.1,.48)--(2.5,.9);
\foreach \x/\y in {.57/2.25,.82/-.85,2.5/.9,-1.1/.48,0.69584554/0.68951531}{\draw[fill=white] (\x,\y) circle (1.6pt);}
\node[below right=.5pt] at (0.69584554,0.68951531) {$p$};
\node at (.40,1.05) {$E$};
\node[left=2pt] at (0,1.06) {$1$};
\node[right=2pt] at (1.4,.28) {$2$};
\node[below=2pt] at (.30,0) {$3$};
\node[above=2pt] at (1.04,1.4) {$4$};
\node at (.7,-1.90) {(a) Four-module gate};
\end{scope}
\begin{scope}[shift={(5.25,0)}]
\draw[gray!70] (-.28,.72)--(5.04,.72);
\foreach \x/\lab in {.10/o,4.77/i}{\draw[fill=white] (\x,.72) circle (1.6pt);\node[below=4pt] at (\x,.72) {$\lab$};}
\foreach \x/\lab in {1.15/{p_u},2.60/{s_u},4.02/{p_v}}{
 \filldraw[fill=blue!5,draw=blue!65!black] ({\x-.22},.50) rectangle ({\x+.22},.94);
 \foreach \dx in {-.28,0,.28}{\foreach \dy in {-.28,0,.28}{\fill ({\x+\dx},{.72+\dy}) circle (.65pt);}}
 \draw[fill=white] ({\x+.06},.72) circle (1.6pt);
 \node[below=11pt] at (\x,.50) {$\lab$};
}
\foreach \dx in {-.025,.025}{\draw[blue!35] ({3.33+\dx},-.05)--({3.33+\dx},1.49);}
\draw[blue!70!black,thick] (3.33,-.05)--(3.33,1.49);
\node[above=2pt] at (3.33,1.49) {$F_{uv}$};
\node at (3.0,1.19) {$-$};\node at (3.65,1.19) {$+$};
\draw[->,orange!85!black,thick] (1.15,1.18) to[bend left=25] node[above=5pt,align=center] {three gates} (2.60,1.18);
\node at (2.55,-.57) {$x_u\ \longmapsto\ x_u^2<x_v$};
\node at (2.55,-1.13) {$t=x/(1+x),\quad 1-t=1/(1+x)$};
\node at (2.55,-1.90) {(b) Squaring forces small endpoint gaps};
\end{scope}
\end{tikzpicture}
\caption{From modules to forced precision (schematic). (a) Four blue line modules enclose $E$; prescribed sides force the two dashed joins to meet in $E$ for every allowed predecessor choice. Solid dots are graph witnesses; open circles are auxiliary points. Most graph edges are omitted. (b) A comparator separates the square region from the next variable region, forcing $x_v>x_u^2$. In the bounded chart $t=x/(1+x)$, successive squarings produce tiny endpoint gaps. Appendix~\ref{sec:robust-source-proof} proves the gate and transfers the arithmetic to line span.}
\label{fig:region-comparator}
\end{figure}
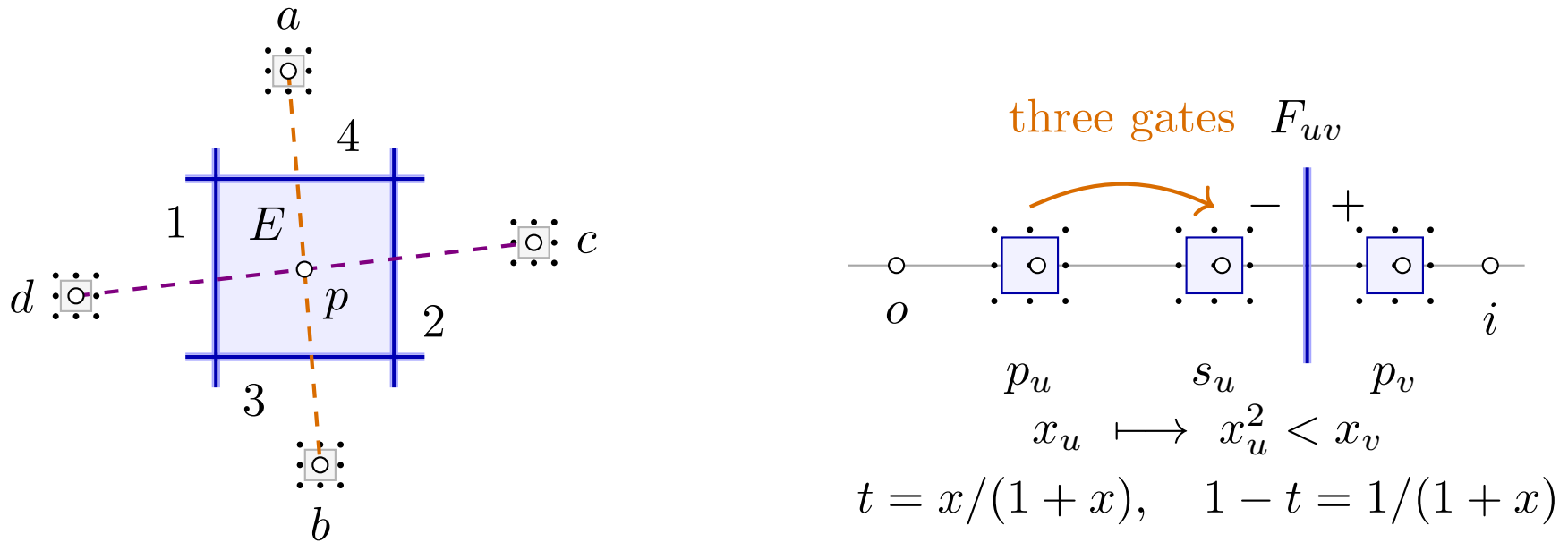

We prove Theorem~\ref{thm:coordinates}. Repeated squaring is the geometric source of the bound. Relative to a fixed projective frame, three join--intersection gates compute $x^2$ from a point representing $x$. Strict sides constrain whole regions containing the reconstructed points; a comparator enforces $x_v>x_u^2$ along each dependency $u\to v$ (Figure~\ref{fig:region-comparator}). A path of $d$ dependencies starting above $2$ forces a value greater than $2^{2^d}$. The protected regions transfer this growth to span among the original logical lines.

The dependency graph $H$ below is distinct from the final graph $G$ whose crossings are maximized. Each vertex of $H$ contributes four arithmetic blocks, each with four logical lines; each arc contributes one comparator line. Section~\ref{sec:dense} turns every such line into a graph module. On a path with uniform cores of size $\Theta(m)$, enforcing all rows costs $\Theta(m^2)$ vertices for $m$ steps, giving only a square-root exponent. We protect the common frame but allow ordinary rows to fail.

\begin{lemma}[Arithmetic source surviving row erasures]\label{lem:robust-source}
Let $r=2^h$, and let $H$ be the DAG on $m=4r-2$ vertices constructed in Lemma~\ref{lem:depth-robust} below. There is a realizable strict partial sidedness specification with $O(r)$ rows, $O(r)$ witnesses and $O(r)$ signs. At most $37$ rows are designated protected, and every other row has a bounded number of incidences. An erased block row deletes its owner and an erased comparator deletes its head. After any erasures of unprotected rows, every realization of the remaining signs determines numbers $x_u>2$ for the surviving vertices, with
\[
 x_v>x_u^2\quad\text{on every arc }u\to v\text{ with surviving endpoints}.
\]
If the surviving DAG contains a path of $d$ edges, the retained realizing lines have span greater than $2^{2^{d-1}}$.
\end{lemma}

Appendix~\ref{sec:robust-source-proof} proves the lemma directly from the local four-line method of McDiarmid--M\"uller~\cite[proof of Theorem~3.2]{McDiarmidMuller2013}.

\begin{lemma}[A binary tree with bypasses]\label{lem:depth-robust}
For $r=2^h$ there is a DAG on $m=4r-2$ vertices of indegree at most two with positive integer costs $s_v$ such that
\[
 \sum_v\sqrt{s_v}=O(r),\qquad \sum_v s_v=2r(h+1).
\]
Deleting vertices of total cost $t<r$ leaves a path of at least $r-2t$ edges.
\end{lemma}
\begin{proof}
Give each node $x$ of a perfect binary tree with $r$ leaves an entry $x^-$ and an exit $x^+$, each of cost the number of leaves below $x$. Add the bypass $x^-\to x^+$. At an internal node with left and right children $y,z$, add
\[
 x^-\to y^-,\qquad y^+\to z^-,\qquad z^+\to x^+.
\]
The recursive entry--left--right--exit order is topological. Each level has cost $2r$, and the sum of square roots is $2r\sum_{j=0}^h2^{-j/2}$.

Both root terminals survive. Traverse both children in order whenever all four child terminals survive. Otherwise take the current bypass and charge the skipped leaves to one deleted child terminal. Their number is twice its cost. Skipped subtrees are disjoint, so at most $2t$ leaves are skipped. Each remaining leaf contributes its own arc.
\end{proof}

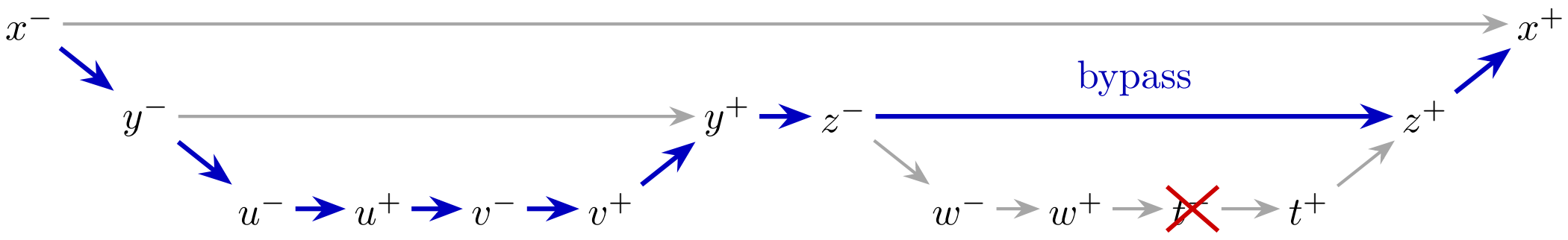
\begin{figure}[t]
\centering
\begin{tikzpicture}[x=1.03cm,y=.82cm,>=Stealth,thick,every node/.style={font=\small}]
\foreach \a/\x/\y/\lab in {a/0/2/{x^-},b/1/1/{y^-},c/2/0/{u^-},d/3/0/{u^+},e/4/0/{v^-},f/5/0/{v^+},g/6/1/{y^+},h/7/1/{z^-},i/8/0/{w^-},j/9/0/{w^+},k/10/0/{t^-},l/11/0/{t^+},m/12/1/{z^+},n/13/2/{x^+}}{
\node[inner sep=1.7pt] (\a) at (\x,\y) {$\lab$};}
\foreach \a/\b in {a/n,b/g,h/i,i/j,j/k,k/l,l/m}{\draw[->,gray!70] (\a)--(\b);}
\foreach \a/\b in {a/b,b/c,c/d,d/e,e/f,f/g,g/h,h/m,m/n}{\draw[->,blue!75!black,very thick] (\a)--(\b);}
\draw[red!80!black,line width=1.1pt] (9.78,-.24)--(10.22,.24) (9.78,.24)--(10.22,-.24);
\node[above,blue!70!black] at (9.5,1.05) {bypass};
\end{tikzpicture}
\caption{A four-leaf calculation. The path in blue skips the two leaves under $z$ because one entry is missing. Terminal costs are $4$ at the root, $2$ at the middle level and $1$ at the leaves. Each arrow represents a comparison of the next input with the preceding square.}
\label{fig:bypass}
\end{figure}

Classical depth-robust graphs protect long paths against a prescribed \emph{number} of deletions~\cite{ErdosGrahamSzemeredi1975,BlockiEtAl2022}. Here the cost of losing a row is quadratic in its core size. The tree is useful because the sum of the \emph{square roots} of its costs is linear.

\paragraph{Reference points.}
For a fixed strict realization perturb the lines to be distinct and choose a transversal meeting all of them. Put $P,M$ beyond the intersections at opposite ends and reverse rows as necessary to make $P$ positive. Undoing the same reversals after decoding recovers the original signs on the same supports, even after erasures. Only existence is needed here; Section~\ref{sec:hardness} uses a computable choice for its reduction.

\begin{proof}[Proof of Theorem~\ref{thm:coordinates}]
Apply Lemma~\ref{lem:robust-source} to the DAG of Lemma~\ref{lem:depth-robust}. From now on $H=h+1$ denotes the number of levels. Assign an ordinary row $i$ the cost $s(i)$ of its block owner, or of the head for a comparator. Each vertex is charged by $16$ to $18$ rows. Thus $R=\Theta(r)$, $\sum_i s(i)=\Theta(rH)$ and $\sum_i\sqrt{s(i)}=\Theta(r)$, with sums over ordinary rows. We use the same loss schedule in both encodings. In each, $B=\Theta(r^2)$ denotes its own residual bound and $U$ its attainable target. Set
\[
 p_i=\begin{cases}
 \lceil 32B s(i)/r\rceil &\text{ordinary},\\
 32BH &\text{protected}.
 \end{cases}
\]
The extra factor $H$ on the protected rows will allow the full range of accuracies below.

\emph{Unweighted graphs.} Normalize by the reference points and take
$q_i=\max\{8R_i,2+\lceil\sqrt{p_i}\rceil\}$, with $B=\binom{2R+1}{2}$. By Lemma~\ref{lem:unequal-budget}, a drawing of score at least $U-L$ has failed rows of total price at most $B+L$. Ordinary rows have $R_i=O(1)$. The protected cores (at most $37$ of them) together use $O(r\sqrt H)$ vertices. Hence
\[
 N=\Theta(r^{3/2}),\qquad S=\sum_i q_i^2=\Theta(r^2H),\qquad U=\Theta(r^4H^2).
\]
Indeed the core terms of~\eqref{eq:unequal-U} have order $S^2$ and the other terms are $O((R+1)S)$.

\emph{Weighted graphs.} Use the partial-sign construction of Appendix~\ref{sec:weighted}, Proposition~\ref{prop:weighted-compact}, with $B$ as there and core weights $p_i$. Split each protected pendant core into $H$ edges of weight $32B$ with the same center and distinct new leaves. Such copies do not cross one another; all counts against other rows use their total weight. Put the leaves close to the original leaf for completeness. A protected row decodes if any copy meets its own bound; otherwise all copies lose a unit before weighting. Thus again the failed prices sum to at most $B+L$. We have $N=\Theta(r)$, $O(r)$ edges and maximum weight $O(r^2)$. The ordinary core weights alone sum to $\Theta(r^2 H)$, with maximum $O(r^2)$, so their distinct products total $\Theta(r^4H^2)$. The total core weight is $O(r^2H)$ and noncore weight $O(r)$; hence $U=\Theta(r^4 H^2)$ here too.

\emph{Recovery.} For either graph take $L=B$. No protected row fails and the deleted DAG vertices have total cost at most $r/16$. The tree retains a path of $\Omega(r)$ edges. By Lemmas~\ref{lem:robust-source} and~\ref{lem:height-span}, the decoded edge supports have span $2^{2^{\Omega(r)}}$ and the original drawing requires $2^{\Omega(r)}$ bits. Thus $K=U-B$ works. Since $\mathrm{OPT}\ge U$, relative error $B/U=\Theta(1/(r^2 H^2))$ suffices. Substituting the two orders $N$ proves the theorem.
\end{proof}

\paragraph{A larger tolerance.}
One can also trade order for tolerance. Raising just the unweighted block sizes at the leaves to at least $\lceil\sqrt{rH}\rceil$ keeps $S=\Theta(r^2H)$ and increases $N$ to $\Theta(r^{3/2}\sqrt H)$. The same proof then gives $2^{\Omega(N^{2/3}/(\log N)^{1/3})}$ bits at relative tolerance $c''/(N^{4/3}(\log N)^{4/3})$ for some $c''>0$.

\subsection{Precision needed at intermediate accuracies}\label{sec:intermediate}

\begin{theorem}[Precision at intermediate accuracies]\label{thm:transition}
For $r=2^h$ leaves and $H=h+1$ levels, the two families in Theorem~\ref{thm:coordinates} can be chosen so that, for every $1\le k\le H$, with $\varepsilon_k=1/(r^2 H k)$, the following hold for absolute constants $c,C>0$:
\begin{enumerate}[nosep]
\item At relative error at most $c\varepsilon_k$, every rational drawing uses at least $2^{\Omega(2^k)}$ bits in some coordinate.
\item There is an integer drawing within relative error $C\varepsilon_k$ using at most $2^{O(2^k)}+O(\log N)$ bits per coordinate.
\end{enumerate}
Here and below asymptotic bit lower bounds are understood up to an absolute multiplicative constant.
\end{theorem}
\begin{proof}
For the lower bound allow additive loss $L=BH/k$ below $U$. By the same price calculation no protected row fails, and the deleted cost is at most $rH/(16k)$. Divide the levels into $\lfloor H/k\rfloor$ disjoint bands of $k$ consecutive levels, ignoring any remainder. Some band loses at most $r/8$, since $\lfloor H/k\rfloor\ge H/(2k)$. At its top the subtree sizes sum to $r$, so for some root of size $s$ its part of this band loses at most $s/8$. Truncate there at the bottom of the band. Its $2^{k-1}$ bottom nodes have equal original size; dividing all costs by this size gives exactly the costs of Lemma~\ref{lem:depth-robust}. Thus a path of $\Omega(2^k)$ edges survives. Convert span to bits as before; $L/U=\Theta(\varepsilon_k)$.

For the upper bound, divide the levels into bands of $k$ from the root, now keeping a possible shorter band. Ignore only comparators for arcs crossing between bands. At each boundary, the child entries and parent exits charged by those arcs have total cost at most $2r$. Each remaining weak component occupies at most two sibling subtrees of one band, since only the sibling arcs can join different roots there. Hence a longest remaining path has $O(2^k)$ vertices. Rank each DAG vertex by the number of vertices in a longest remaining path ending there. These ranks increase along retained arcs.

Appendix~\ref{sec:intermediate-upper} shows how to use one geometric template per rank, simultaneously for the same sign system at every $k$. It realizes the controlled layers with the stated bit count except possibly for the ignored comparators' own-reader terms. Each costs at most $2R_i q_i(q_i-1)$ in the unweighted graph or $36p_i$ in the weighted graph, in either case $O(r s(i))$. The loss below $U$ is $O(r^2 H/k)$. Since $U\le\mathrm{OPT}\le U+B$, this gives relative error $O(\varepsilon_k)$.
\end{proof}

\paragraph{Loss on a polynomial grid.}
In particular, the relative loss needed to use a polynomial grid on these families has order
\[
 \frac{1}{r^2 H\log\log\log r}.
\]
Indeed take $k=\lfloor(\log\log\log r)/2\rfloor$ for the upper bound and $k=\lceil2\log\log\log r\rceil$ for the lower bound. The former gives $O(\log N)$ bits, the latter $\omega(\log N)$ bits. Replacing the triple logarithm by $\log\log r$ gives the corresponding transition for polynomially many bits. These statements compare error scales up to constants, not the exact error at a fixed grid size.

\section{Open problems}\label{sec:discussion}

\paragraph{Precision.}
Can unweighted graphs force $2^{\Omega(N)}$ bits, as weighted graphs do? This would match Proposition~\ref{prop:coordinate-upper}. For our proof it is not enough to change the dependency graph. Apply the construction of Appendix~\ref{sec:robust-source-proof} to another DAG, with $m$ vertices. Let $B=\binom{2R+1}{2}$ and require a path of at least $d\ge2$ edges after \emph{every} set of ordinary row failures costing at most $T=B+L$, at prices $(q_i-2)^2$. Then
\[
 N=\Omega(d^{3/2}),\qquad L/U=O(1/(d^2\log^2 d)).
\]
Indeed, choose one variable row per vertex. The $m-d$ cheapest must cost more than $T$, since otherwise at most $d$ vertices remain. Each of the $d$ most expensive thus costs more than $T/m$, giving $N\ge d\sqrt{T/m}=\Omega(d\sqrt m)$.

For the second bound number the vertices topologically with $b=\lceil\log_2m\rceil$ bits. Group arcs by the first bit where their endpoints differ, as in Valiant's depth reduction~\cite{Valiant1977}. Price each arc by its comparator. Remove the $j=b-\lfloor\log_2 d\rfloor$ cheapest groups. Deleting these bit positions preserves strict increase along every remaining arc, so any path uses at most $2^{b-j}\le d$ vertices. The erased price is at most $jS/b$, where $S=\sum_i q_i^2$. Hence $S>Tb/j$. Use $U=\Omega(S^2)$, $L/T^2\le1/(4B)$, $B=\Omega(m^2)$ and $j=O(\log(2m/d))=O(m/d)$ to obtain the bound. The tree attains both orders.

Even substituting the exact maximum of the residual graph for $B$ cannot change these orders. One local witness reader per variable block gives a matching of size $m$, and all its edges can cross pairwise in a convex drawing. Thus any bound valid for the residual graph alone is still $\Omega(m^2)$. A better exponent needs more than this worst-case budget, such as a bound on the failures that can coexist geometrically in an optimum, or gadgets on $q$ vertices whose failure costs $\omega(q^2)$ crossings. Of course, large drawing coordinates alone do not rule out other short certificates for MRCN.

\paragraph{Drawing models.}
How small can a graph with $\maxrcr<\maxpcr$ be? How large can the ratios $\maxpcr/\maxrcr$ and $\maxcr/\maxpcr$ be when the denominators are positive? The first is at most two by Proposition~\ref{prop:bitonic}, and the second is at most three by random convex placement. For $C_6$ the latter is $9/7$: all six-element abstract order types are realizable, by duality from the stretchability of arrangements of at most eight pseudolines~\cite[Theorem~5.3.2]{FelsnerGoodman2017}, and the rectilinear and topological maxima are $7$ and $9$~\cite[Section~1]{ChimaniEtAl2018}. How hard is testing $\maxrcr=\maxpcr$? The minimum-side analogue is $\ER$-hard~\cite[Theorem~4]{HernandezLeanosSalazar2017}.

\paragraph{Restricted graph classes.}
The graphs of Theorem~\ref{thm:girth} have polynomially large stars and treewidth growing with $N$, and girth $N^{1/2}$ is the limit of its method. Does rectilinear $\ER$-hardness persist on unweighted graphs of bounded degree, or on graphs of bounded treewidth?

For bipartite graphs the rectilinear problem might instead belong to NP. Call a drawing \emph{two-layer} if the two parts lie on two parallel lines. Chimani et al.~\cite[Sections~2 and~5]{ChimaniEtAl2018} ask whether every bipartite graph has a two-layer drawing with $\maxrcr(G)$ crossings. If so, the two vertex orders are a certificate, and MRCN on bipartite graphs is NP-complete by Theorem~\ref{thm:planar}. On trees it would even be solvable in polynomial time, since two-layer crossing minimization is~\cite[Section~2]{ChimaniEtAl2018}. Conversely, $\ER$-hardness on bipartite graphs would require a bipartite graph that beats all its two-layer drawings, unless $\mathrm{NP}=\ER$. We know of no such graph, even with $\maxpcr$ in place of $\maxrcr$. For the straight-line optimum $\maxrcr(G)$, the answer to their question is yes for the graphs constructed in Theorem~\ref{thm:planar}, and also when one part consists of two vertices $u,v$. For the latter, take a straight-line drawing. Edges $ux$ and $vy$ cross only if $x$ and $y$ lie on the same side of the line $uv$ and the angle $vux$ is smaller than $vuy$. So put $v$ before $u$ on one line, and on the other put the vertices on one side of $uv$ before the others, each side by increasing angle at $u$. This keeps all crossings.\looseness=-1

\paragraph{Approximation.}
What fraction of the maximum can a polynomial-time algorithm guarantee? Proposition~\ref{prop:gw-convex} gives $11/25$. By Corollary~\ref{cor:approx} no ratio above $16/17$ is possible unless $\mathrm P=\mathrm{NP}$, and with the preprint cited there none above $\alpha_{\rm GW}\approx0.8786$. Can an algorithm achieve or exceed the existential factor $1/2$ of Proposition~\ref{prop:bitonic} on every graph?

Our method has two limits, neither of which is evidence of hardness. First, a comparison with the upper bound~\eqref{eq:block-upper} cannot prove a ratio above $1/2$. On $K_{n,n}$ this bound is asymptotically twice the maximum, because at most one of the pairs $\{ab,cd\}$ and $\{ad,cb\}$ can cross. Second, the algorithm returns a convex drawing, and convex drawings do not always reach the maximum~\cite[Section~3]{ChimaniEtAl2018}. What is the largest constant that can replace $1/2$ in Proposition~\ref{prop:bitonic}, for unweighted graphs and for positive weights? The weighted constant is at most the unweighted one, and we do not know whether they are equal. In either case, no algorithm that returns convex drawings can guarantee a larger fraction of $\maxpcr$.

On a properly $3$-colored graph the ratio $1/2$ can be achieved: placing the color classes on three arcs, each in uniformly random order, makes every independent pair cross with probability $1/2$~\cite[Lemma~4.1]{KangEtAl2008}, \cite[Lemma~1]{ChimaniEtAl2018}. Such colorings are found in polynomial time for bipartite and $2$-degenerate graphs, and for connected cubic graphs other than $K_4$~\cite{Brooks1941,Lovasz1975}, where the optimum is found directly. This covers the classes of Theorems~\ref{thm:npcomplete} and~\ref{thm:planar}, and the expectation can be derandomized as for Proposition~\ref{prop:gw-convex}. For the rectilinear maximum on planar triangulations, Kang et al. attain every ratio below $39/56$ in polynomial time~\cite[Theorem~4.5]{KangEtAl2008}. On the two classes of Theorem~\ref{thm:npcomplete}, which admit no approximation scheme, the best polynomial-time ratio therefore lies between $1/2$ and a constant below $1$, unless $\mathrm P=\mathrm{NP}$. Can a fixed ratio above $1/2$ force superlogarithmic coordinate precision, or can a constant-factor gap be $\ER$-hard?

\clearpage
{
\footnotesize
\let\originalthebibliography\thebibliography
\renewcommand{\thebibliography}[1]{\originalthebibliography{#1}\setlength{\itemsep}{0pt}}
\bibliographystyle{plain}
\bibliography{crossing-numbers}
}

\clearpage
\appendix
\linespread{0.96}\selectfont
\setlength{\abovedisplayskip}{5pt plus 1.5pt minus 1.5pt}
\setlength{\belowdisplayskip}{5pt plus 1.5pt minus 1.5pt}

\section{Forcing repeated squaring with line arrangements}\label{sec:robust-source-proof}

We prove Lemma~\ref{lem:robust-source}. All sign constraints are strict. A \emph{block} consists of four logical lines enclosing a quadrilateral and a fixed set of cell witnesses. An \emph{intersection gate} is a block with additional signs that force a join--intersection of four predecessor points into its quadrilateral. Thus one block corresponds to four graph modules after encoding; it is not a single graph vertex.

The proof has five steps: certify an intersection gate, assemble the frame and squaring operations, exhibit one simultaneous strict realization, recover arithmetic after row erasures, and count the constraints. Homogeneous coordinates describe exact projective points used to choose a realizing source; reconstructed points in an arbitrary realization are denoted by lowercase letters.

\subsection{Four-line gates that locate intersection points}

We use the four-line block of McDiarmid--M\"uller~\cite[proof of Theorem~3.2]{McDiarmidMuller2013}, and give its intersection property and local construction explicitly. Label its sides $1,2,3,4$, with opposite pairs $\{1,2\}$ and $\{3,4\}$, and orient them so their bounded quadrilateral cell $E$ is all-negative. Retain one witness in each of the eleven cells and all four signs of each witness. The nine cells incident with a corner of $E$ have sign vectors
\[
 \texttt{----},\quad \texttt{+---},\ \texttt{-+--},\ \texttt{--+-},\ \texttt{---+},\quad
 \texttt{+-+-},\ \texttt{+--+},\ \texttt{-++-},\ \texttt{-+-+}.
\]
The remaining two cell vectors are also retained, as determined by the block construction below. Reversing lines $2$ and $4$ turns the opposite unbounded cells \texttt{+-+-} and \texttt{-+-+} into \texttt{++++} and \texttt{----}. Thus this complete local table fixes the labeled arrangement by Proposition~\ref{prop:cell-sign-stretchability}. Write $Q^E$ for the nine corner-cell witnesses. In every realization,
\begin{equation}\label{eq:robust-containment}
 \operatorname{cl}(E)\subseteq\operatorname{conv}(Q^E).
\end{equation}
Indeed, the four incident-cell witnesses surround each corner: no line through that corner puts all four witnesses strictly on one side. Their convex hull therefore contains the corner. Taking all four corners proves the inclusion.

\begin{samepage}
\begin{lemma}[Four-cell intersection gate]\label{lem:four-cell-gate}
Let $E=\{f_1<0,f_2<0,f_3<0,f_4<0\}$ be a bounded quadrilateral with four nonredundant sides and opposite side pairs $\{1,2\}$ and $\{3,4\}$. Suppose four affine points have the following signs, allowing an independent reversal of all four signs in each column:
\begin{equation}\label{eq:four-cell-table}
\begin{array}{c|rrrr}
 &a&b&c&d\\\hline
 f_1&-&-&-&+\\
 f_2&-&-&+&-\\
 f_3&-&+&-&-\\
 f_4&+&-&-&-
\end{array}
\end{equation}
Then their full supporting lines have a unique finite intersection satisfying
\begin{equation}\label{eq:four-cell-gate}
 \ell(a,b)\cap\ell(c,d)=\{p\},\qquad p\in E.
\end{equation}
The conclusion does not require $p$ to lie in either original affine segment $ab$ or $cd$.
\end{lemma}
\end{samepage}
\begin{proof}
Homogenize the four affine forms. Their unique linear dependence has coefficients of one sign on $f_1,f_2$ and the opposite sign on $f_3,f_4$. To see this, evaluate the dependence at each quadrilateral vertex: its two vanishing forms are adjacent sides, and the other two are strictly negative, so their coefficients have opposite signs. Thus positive rescaling gives forms $g_j$ with
\[
 g_1+g_2=g_3+g_4.
\]
Use homogeneous coordinates $(-g_1:-g_3:w)$, where $w=-(g_1+g_2)$. This is an invertible projective change of coordinates. In its affine chart put $X=-g_1/w$, $Y=-g_3/w$. It maps $\operatorname{cl}(E)$ onto $[0,1]^2$: the four vertices map to the four square corners, and the inverse affine-chart denominator is positive at those corners because $w>0$ at the original vertices, hence throughout the square.

Choose each point's homogeneous representative to have exactly its displayed column signs. For $a,b$, $w>0$ follows from $g_1,g_2<0$; for $c,d$, it follows from $g_3,g_4<0$. The images therefore satisfy
\[
\begin{array}{c|cc}
 &X&Y\\\hline
 a&(0,1)&>1\\
 b&(0,1)&<0\\
 c&>1&(0,1)\\
 d&<0&(0,1)
\end{array}
\]
The $ab$ line cuts a bottom-to-top chord of the square, and the $cd$ line cuts a left-to-right chord. These chords cross in the open square. Mapping back gives the unique intersection in $E$. Only full lines are mapped back; a change of affine chart need not preserve the original bounded predecessor segments.
\end{proof}

\paragraph{Realizing an arbitrarily small gate.}
Given four finite exact predecessors in projective general position with finite intersection $p=(ab)\cap(cd)$, use affine coordinates with
\[
 p=(0,0),\quad a=(\alpha,0),\quad b=(\beta,0),\quad
 c=(0,\gamma),\quad d=(0,\eta).
\]
All four scalars are nonzero, with $\alpha\ne\beta$ and $\gamma\ne\eta$. If $\alpha\beta<0$, choose $t>\max\{|\alpha|,|\beta|\}$; otherwise choose $t$ strictly between $\alpha,\beta$. Choose $u$ from $\gamma,\eta$ by the same rule. For small $\varepsilon,\delta>0$, put
\begin{equation}\label{eq:explicit-gate-lines}
\begin{aligned}
 f_1&=y-\varepsilon(1-x/t),&f_2&=-y-\varepsilon(1-x/t),\\
 f_3&=x-\delta(1-y/u),&f_4&=-x-\delta(1-y/u).
\end{aligned}
\end{equation}
These four lines are simple and bound a quadrilateral around $p$ that shrinks to $p$: after rescaling $x$ by $\delta$ and $y$ by $\varepsilon$, its inequalities approach those of a square. Explicitly, the inequalities imply
$|x|<\delta(1+|y|/|u|)$ and $|y|<\varepsilon(1+|x|/|t|)$, which bound both coordinates and tend to zero with $\varepsilon,\delta$.

At $a,b$, the first two signs agree, while the last two are opposite. After reversing all signs when the first pair is positive, the last pair is opposite between $a$ and $b$: this follows from the choice of $t$, whether $\alpha\beta<0$ or $\alpha\beta>0$. The same argument with $u$ applies to $c,d$. Thus, after possibly swapping the names within each predecessor pair, the signs are exactly~\eqref{eq:four-cell-table}, with its allowed column reversals. This verifies both the interior and exterior intersection cases directly.

The nine corner-cell witnesses can be chosen arbitrarily close to the four corners, hence inside any prescribed neighborhood of $p$; the other two local witnesses have no external uses.

\paragraph{The signs of a gate block.}
Retain the complete eleven-cell table, using $44$ signs. For each of the four predecessor blocks, prescribe its nine corner witnesses to have that predecessor's actual four signs against the gate lines. Convexity and~\eqref{eq:robust-containment} then put its entire closed quadrilateral in the required cell, and Lemma~\ref{lem:four-cell-gate} applies to every reconstructed choice of predecessors. This adds $4\cdot9\cdot4=144$ signs. A free block uses the same four-line certificate without predecessor constraints. No signs between arbitrary pairs of blocks are assumed.

\subsection{The frame, squaring gates, and comparators}

Start with free blocks at
\[
 O=(0:0:1),\quad I=(1:0:0),\quad Q=(0:1:0),\quad A=(1:1:1).
\]
Add four gate blocks at
\begin{align*}
 P_1&=(AQ)\cap(OI)=(1:0:1),&
 J&=(OA)\cap(IQ)=(1:1:0),\\
 T&=(P_1J)\cap(AI)=(2:1:1),&
 P_2&=(TQ)\cap(OI)=(2:0:1).
\end{align*}
Each gate has four distinct predecessors with no collinear triple. Protect the $32$ lines of these eight blocks. Protect an axis $L_*$ and add two witnesses in each of $E_O,E_I$, all-negative against its four block lines and on opposite sides of $L_*$. Thus $L_*$ meets both open quadrilaterals in every realization. Choose $o,i$ on those intersections and $q,a$ generically in their open blocks to form a projective frame; the derived points reconstruct $p_1,p_2\in L_*$ with coordinates $1,2$ relative to $o,i$.

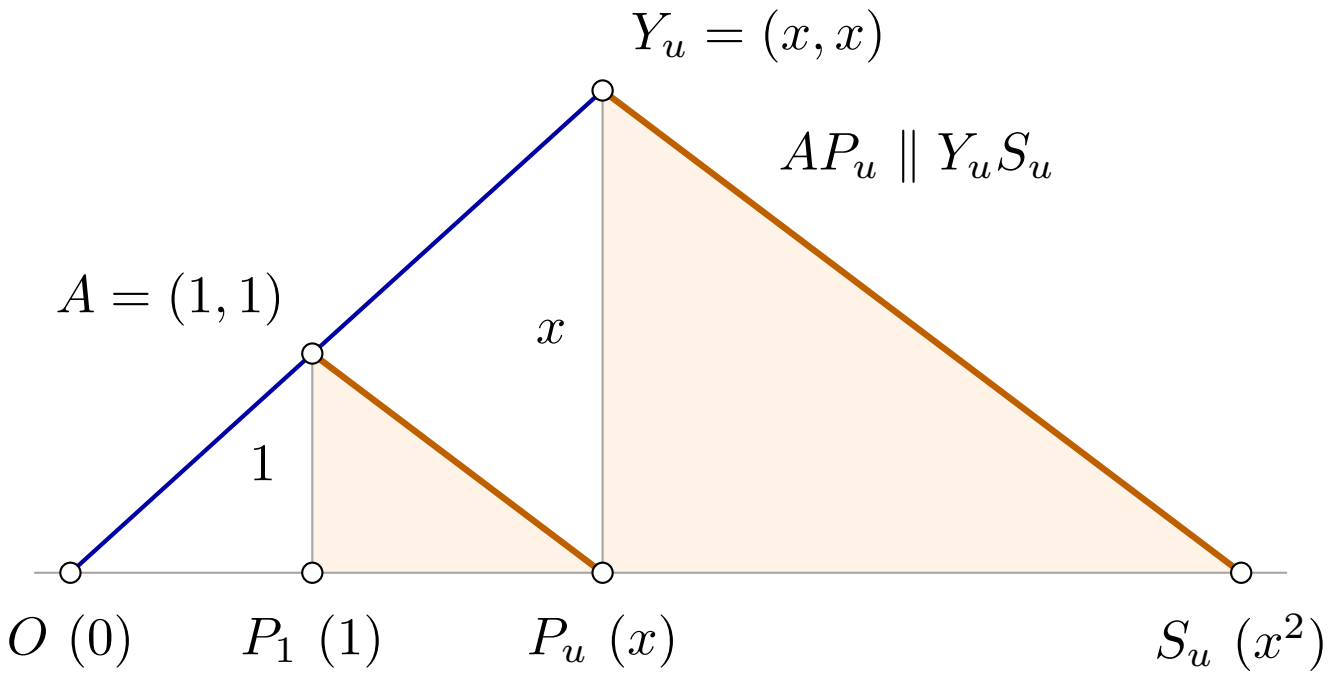
\begin{figure}[t]
\centering
\begin{tikzpicture}[x=1.60cm,y=1.45cm,every node/.style={font=\small}]
\coordinate (O) at (0,0); \coordinate (U) at (1,0);
\coordinate (A) at (1,1); \coordinate (X) at (2.2,0);
\coordinate (Y) at (2.2,2.2); \coordinate (S) at (4.84,0);
\fill[orange!10] (U)--(A)--(X)--cycle;
\fill[orange!10] (X)--(Y)--(S)--cycle;
\draw[gray!70] (-.15,0)--(5.03,0);
\draw[gray!70] (U)--(A) node[midway,left=3pt,text=black] {$1$};
\draw[gray!70] (X)--(Y) node[midway,left=3pt,text=black] {$x$};
\draw[blue!65!black,thick] (O)--(Y);
\draw[orange!75!black,very thick] (A)--(X);
\draw[orange!75!black,very thick] (Y)--(S);
\foreach \p in {O,U,A,X,Y,S}{\draw[fill=white] (\p) circle (1.9pt);}
\node[below=4pt] at (O) {$O\ (0)$};
\node[below=4pt] at (U) {$P_1\ (1)$};
\node[below=4pt] at (X) {$P_u\ (x)$};
\node[below=4pt] at (S) {$S_u\ (x^2)$};
\node[above left=2pt] at (A) {$A=(1,1)$};
\node[above right=2pt] at (Y) {$Y_u=(x,x)$};
\node at (3.5,1.9) {$AP_u\parallel Y_uS_u$};
\end{tikzpicture}
\caption{An affine view of the exact squaring construction. Open circles denote auxiliary arithmetic points, not graph vertices. The two shaded triangles are similar. The graph encodes regions containing the reconstructed points, rather than imposing these incidences directly on its vertices. The point $Z_u$ lies at infinity in this chart and is not shown.}
\label{fig:squaring}
\end{figure}

For each DAG vertex $u$, add a free block $E_u$ and two witnesses in it on opposite sides of $L_*$. Choose $p_u\in E_u\cap L_*$ in soundness. Add three gate blocks
\begin{align}
 Y_u&=(OA)\cap(P_uQ),&
 Z_u&=(P_uA)\cap(IQ),&
 S_u&=(Y_uZ_u)\cap(OI).\label{eq:square-gates}
\end{align}
Writing $P_u=(x:0:1)$, these are $(x:x:1)$, $(1-x:1:0)$, and $(x^2:0:1)$. Figure~\ref{fig:squaring} gives the affine interpretation: $Y_u$ is the vertical lift of $P_u$ to $OA$, and $Y_uS_u$ is parallel to $AP_u$. The triangles with vertices $P_1,A,P_u$ and $P_u,Y_u,S_u$ are similar, so their heights $1,x$ give $P_uS_u=x(x-1)$ and $OS_u=x+x(x-1)=x^2$. In projective notation $Z_u$ is their common direction point on $IQ$; hence the recipe uses only joins and intersections. The apparent parallelism is a feature of this coordinate chart.

In the displayed predecessor orders the triple determinants are respectively
\[
 (-x,1,x,x-1),\quad(-1,1-x,1,1),\quad(x^2,-1,x,1).
\]
They are nonzero for $x>2$, which verifies nondegeneracy uniformly.

Protect four further lines $C_{01},C_{12},C_{\rm lo},C_{\rm hi}$. Each places all nine corner witnesses of $E_O$ negatively and of $E_I$ positively. Their other prescriptions are as follows; each entry specifies all nine corner witnesses of every listed block.
\begin{center}
\begin{tabular}{c|l|l}
Cut & Further negative blocks & Further positive blocks\\\hline
$C_{01}$ & none & $E_{P_1},E_{P_2}$\\
$C_{12}$ & $E_{P_1}$ & $E_{P_2}$\\
$C_{\rm lo}$ & $E_{P_1},E_{P_2}$ & all $E_u,E_{S_u}$\\
$C_{\rm hi}$ & $E_{P_1},E_{P_2}$, all $E_u,E_{S_u}$ & none
\end{tabular}
\end{center}
By~\eqref{eq:robust-containment}, these are strict halfplane containments of the closed quadrilaterals. Orient the axis from $o$ toward $i$. Every cut has an initial negative halfline there, and together they force
\[
 o<p_1<p_2<p_u,p_{S_u}<i.
\]
The projective coordinate with values $0,1,\infty$ at $o,p_1,i$ is strictly increasing on this interval. Therefore every $x_u>2$, and~\eqref{eq:square-gates} reconstructs its exact square using the same chosen $p_u$ in all occurrences. A point with several consumers is chosen once and reused; no equality between independently chosen copies is assumed. The number of protected rows is $32+1+4=37$.

For each arc $u\to v$, add an ordinary comparator row $F_{uv}$ placing $Q^{E_O},Q^{E_{S_u}}$ negatively and $Q^{E_v},Q^{E_I}$ positively. It has $36$ signs. On the axis this forces $p_{S_u}<p_v$, hence $x_v>x_u^2$.

\subsection{Realizing all signs simultaneously}

Label the DAG vertices topologically and choose $x_u=3^{3^u}$. Every required arc inequality is strict. Construct all exact frame and gate points. The affine chart with denominator $z+x+\tfrac12y$ makes every listed point finite: the denominator at $Z_u$ is $3/2-x_u\ne0$, and the others are also nonzero. On the axis the coordinate is $x/(1+x)$, so the positive interval is the finite segment from $O$ to $I$.

Fix the axis, cuts, and comparators using these exact points. Construct the blocks in reverse gate-dependency order. When a block is chosen, every line of a consumer gate is already fixed. Intersect its prescribed consumer cells and cut/comparator halfplanes. This is an open neighborhood of its exact point. Choose the block and its nine corner witnesses inside it, using the local construction above. Its exact predecessors remain in the required open cells, and their own blocks will be chosen later. Free variables and the initial frame are processed after their consumers. The arc separators were fixed first, so they create no circular scale requirement. Finally insert the axis witnesses into the relevant open quadrilaterals. All signs hold simultaneously; generic perturbations preserve them.

\subsection{Large span survives row erasures}

If an erased ordinary row belongs to one of the four blocks for $u$, delete $u$ from the DAG. If it is $F_{uv}$, delete $v$. At most one vertex is deleted per erased row. Every surviving vertex has all sixteen block lines, and every arc with surviving endpoints retains its comparator. All protected lines remain. Choose the frame as above and each surviving $p_u$ once on the axis. Convex containment and the gate property recover all the displayed arithmetic relations on the surviving graph.

For a path $u_0\to\cdots\to u_d$, induction gives $x_{u_d}>2^{2^d}$. On the realizing affine axis,
\[
 x_{u_d}=\frac{|p_{u_d}-o|}{|p_{u_d}-i|}
             \frac{|p_1-i|}{|p_1-o|}.
\]
Intersect the closed quadrilaterals for these four points with $L_*$. Their endpoints are unique finite intersections of retained lines. The cut $C_{01}$ strictly separates the intervals for $o,p_1$, and $C_{\rm hi}$ separates those for $p_{u_d},i$. Each numerator is at most an interval-endpoint distance, and each denominator is at least a positive interval gap. Each quotient is therefore at most the retained arrangement span. Thus $x_{u_d}\le\operatorname{span}^2$, proving the claimed lower bound. This is the link to the original graph: the interval endpoints use the retained logical lines, each of which the decoder obtains from a graph edge. No height bound for the auxiliary points is used, and span itself need not be projectively invariant.

\subsection{Size of the construction}

There are $8+4m$ blocks, $a$ comparator rows, the axis, and four cuts. Local certificates contribute $11(8+4m)$ witnesses and $44(8+4m)$ signs. The four frame gates add $576$ signs, and the square gates add $432m$. Axis witnesses add $2m+4$ witnesses and $10m+20$ signs. Cuts add $144+36m$ signs; comparators add $36a$. In total there are $16m+a+37$ rows, $46m+92$ witnesses and $654m+36a+1092$ signs. For the DAG of Lemma~\ref{lem:depth-robust} we have $m=4r-2$ and $a=5r-4$, so these numbers are $69r+1$, $184r$ and $2796r-360$. This proves the size bounds in Lemma~\ref{lem:robust-source}. An ordinary variable-block row has $13$ incidences, a square-gate row $47$, and a comparator row $36$. A predecessor's high fan-out increases the degree of its corner witnesses, not that of its own block rows. This proves the lemma.

\section{Near-optimal drawings with small coordinates: upper bounds on precision}\label{sec:small-coordinates}

We prove the grid and template statements used in Theorem~\ref{thm:transition}.

\subsection{Preserving crossings on a polynomial grid}

\begin{lemma}[Preserving crossings on a polynomial grid]\label{lem:polynomial-grid}
Let $N\ge3$ vertices have preliminary integer positions, possibly coincident, with coordinate magnitudes at most an integer $h_0\ge1$. Then there are distinct integer positions with coordinate magnitudes at most $5h_0^2N^3$, no three of them collinear, that retain every proper crossing pair of the preliminary positions. In particular, polynomially bounded preliminary coordinates yield $O(\log N)$ bits per coordinate.
\end{lemma}
\begin{proof}
Move vertex $i$ from its position $d_i$ to $td_i+(i,i^2)$, where $t=4h_0N^3$. The new orientation determinant of vertices $i,j,k$ is $t^2D_0+tD_1+D_2$ with integers $D_0,D_1,D_2$. Here $D_0$ is the old determinant, $|D_1|\le8h_0N^2$, and $D_2=(j-i)(k-i)(k-j)$ is nonzero with $|D_2|\le N^3$. Thus $t>|D_1|+|D_2|$, so the sign of the new determinant is that of the first nonzero number among $D_0,D_1,D_2$. Hence no three new positions are collinear, and in particular all are distinct. Every nonzero old orientation keeps its sign, and four such signs certify a proper crossing. The new coordinates are at most $th_0+N^2\le5h_0^2N^3$.
\end{proof}

\subsection{Upper bound on precision at intermediate accuracies}\label{sec:intermediate-upper}

We justify the upper bound of Theorem~\ref{thm:transition}. The issue is to draw a fixed graph at several accuracies. We must reuse the same signs, including the same row reversals, even when the ranks change.

\paragraph{Choose the signs once.}
Apply Appendix~\ref{sec:robust-source-proof} first to a long auxiliary sequence of positions $j$ with $x_j=3^{3^j}$. At each position choose a comparator placing $O,S_j$ negatively and $I$ and \emph{all} later variable blocks positively. This is possible by placing its axis cut between $x_j^2$ and $x_{j+1}$ before the reverse construction. Include a spare last position. Normalize all rows by a common $P,M$.

Color a position by the local sign tables of its four blocks, including signs to and from the frame, axis and cuts, and the reversal flags for its sixteen lines and its outgoing comparator. Use relative labels within the position. There are only constantly many colors: all local tables and the frame have fixed size, and the unflipped comparator pattern is fixed. With a sufficiently large constant times $m$ positions, some $m$ have the same color. Use them in topological order to define the actual sign specification, retaining one copy of the tail's comparator per arc with just its required signs. No auxiliary constraints enter the graph.

Now for any $d$ occupied ranks use just the first $d$ selected positions, identifying all inputs of the same rank provisionally. Each arc going forward in rank has the correct signs against its tail's comparator, even if it skips ranks. For other arcs use the same rule but disregard their signs. The frame, $P,M$, one comparator and four blocks per rank use $O(d)$ points and lines in total. This construction is existential, as is the family in Theorem~\ref{thm:coordinates}.

\paragraph{Expanding a template without paying for every copy.}
Perturb these prototype lines and points generically, preserving the required strict tests. Cut the lines by a disk containing all their intersections and all reader vertices (the witnesses and $P,M$) in its interior. At each chord endpoint add a second point on its tangent to specify a guide line. All reader vertices and all other chord endpoints are strictly on the inner side of each guide. All distinct prototype chords cross. Make the resulting $O(d)$ points generic while keeping these strict properties, the chord signs and the transverse guide directions. Realize their order type on an integer grid of height $D$ with $\log D=2^{O(d)}$~\cite{GoodmanPollackSturmfels1989}. This preserves all the stated tests.

Near each endpoint place a short row of sites along its guide. Allocate consecutive disjoint intervals of sites to copies of the prototype, in the same cyclic boundary order at the two ends. Thus joins between the two intervals of one copy cross all joins belonging to any other copy: for a common prototype this follows from the two opposed linear orders (reading the guides in a common transverse direction reverses the boundary order at one end), and for different prototypes from strict chord crossings. All sites away from a given guide remain strictly on its inner side. A useful observation is that the part of each joining line in its two closed inner halfplanes is exactly the segment between its sites. A segment with endpoints in those halfplanes and on opposite strict sides of the joining line therefore crosses the join properly whenever its interior is strictly inside both halfplanes.

In the unweighted graph put each class on its interval with the prescribed extreme ports. The usual two-line order gives the internal count; the guide observation gives the own-reader crossings for every required sign and all $PM$ crossings. Each foreign core edge separates the two ports of every reader pair, so exactly one leg crosses, regardless of the reader's own sign. This includes copies of the same prototype.

For Appendix~\ref{sec:weighted}, put $a_i,u_i$ at the centers of the two intervals and $p_i^\sigma$ in the far interval on side $\sigma$ of the core. Both direct edges join the two intervals, so they cross every foreign core. The required nonincident literals cross as well. Move the two polarity vertices a common small fraction toward the core midpoint: their join now crosses the core in its interior, and the earlier proper crossings persist. Duplicate protected leaves provisionally at $u_i$. This loses at most the own nonincident literals of ignored comparators.

\paragraph{Number of bits.}
These choices cost only $O(\log D+\log N)$ bits. Use integer guide vectors, site offsets of the form $j\eta$ with $|j|=O(N)$, and a common inward fraction $\eta'$ for the polarity vertices. All required strict tests for the first step are signs of bounded-degree polynomials in $\eta$ with integer coefficients bounded by $(ND)^{O(1)}$. Their first nonzero coefficient has magnitude at least one, so one sufficiently small inverse power of $ND$ works simultaneously. After clearing denominators the same argument applies to $\eta'$. Take $\eta$ and $\eta'$ to be reciprocals of integers. Multiplying all coordinates by twice the product of these two integers clears every fraction; the factor of two accounts for the core midpoints. Lemma~\ref{lem:polynomial-grid} then separates coincident copies and removes degeneracies. Taking $d=O(2^k)$ proves the asserted bit bound.

\subsection{Polynomial grids for dense encodings and for half the optimum}\label{sec:grid-half}

Applying the guide construction of Appendix~\ref{sec:intermediate-upper} with just one dummy bipolar line and the two reference points gives a polynomial grid for any dense encoding. Put all ordinary witnesses provisionally on one open side inside the disk. Even ignoring all their prescribed signs, the only potential loss from $U$ is at most $2\sum_i d_i q_i(q_i-1)$. In particular in the stretchability reduction $q=2R+3$ and $U=\Theta(n^2R^4)$, so the relative loss from the optimum is $O(1/(n^2 R))$, compared with the promise gap of order $1/(n^2 R^2)$. No realizability is needed for this upper estimate.

For the universal guarantee in Proposition~\ref{prop:bitonic}, put a chosen cyclic order on $(i,i^2)$, $1\le i\le N$. No three of these points are collinear, so this is an integer drawing with $O(\log N)$ bits per coordinate, preserving at least half the pseudolinear optimum, including for positive weights.

\section{\texorpdfstring{$\ER$}{ER}-completeness for weighted graphs and graphs of large girth}\label{sec:weighted}

A weighted core needs only one edge per logical line. Its weight is the price of losing that row's signs. We keep the shared witness vertices of the unweighted encoding, but add readers only for prescribed signs.

\subsection{A weighted encoding with one edge per line}

\begin{proposition}[Weighted row deficits]\label{prop:weighted-compact}
Consider a strict partial sidedness specification with $n$ rows, $p$ witnesses, $d_i$ signs in row $i$, and $\gamma=\sum_i d_i$. Given positive integer core weights $w_i$, one can construct a simple weighted graph on $p+4n$ vertices with $4n+2\gamma$ edges and compute integers $U,B$ in polynomial time. A realizable specification admits a drawing of score at least $U$. From any drawing $D$ one can read rows on actual edge supports, with the original witness vertices, such that all signs hold outside a set $I$ and
\[
 \operatorname{cr}_w(D)\le U+B-\sum_{i\in I}w_i,\qquad
 B=\binom{4\gamma+3n}{2}.
\]
\end{proposition}
\begin{proof}
Make one vertex $q_v$ per witness. Row $i$ has four private vertices: a center $a_i$, a leaf $u_i$ and two polarity vertices $p_i^+,p_i^-$. Add the core $e_i=a_iu_i$ of weight $w_i$, the two direct edges $a_ip_i^\sigma$, $\sigma\in\{+,-\}$, of weight $t_i=d_i+1$, the unit polarity edge $p_i^+p_i^-$ and, for each specified sign $s_i(v)$, the two unit edges $q_va_i$ and $q_vp_i^{-s_i(v)}$. These counts give the stated sizes. All noncore edges together have weight $T=\sum_i(2t_i+1+2d_i)=4\gamma+3n$; their mutual crossings contribute at most $\binom T2=B$.

Fix a core $e_j$ and count its crossings before multiplying by $w_j$. In its own row all edges incident to $a_j$ are ineligible. The polarity edge and one literal per sign contribute at most $o_j=d_j+1$. Equality forces the polarity vertices strictly apart and each $q_v$ strictly opposite $p_j^{-s_j(v)}$ on the original support. Orienting that support toward $p_j^+$ reads exactly the prescribed signs.

For an external row $i$, a proper crossing has its endpoints strictly on opposite sides of the support. If the core crosses both direct edges, then $p_i^+$ and $p_i^-$ lie strictly on the same side, opposite $a_i$. The polarity edge cannot cross, and at most one edge of each literal pair can, so the total is at most $2t_i+d_i$. Otherwise at most one direct edge crosses, and the total is at most $t_i+1+2d_i$. Both bounds equal $h_i=3d_i+2$.

Set $A_j=o_j+\sum_{i\ne j}h_i$ and
\[
 U=\sum_{i<j}w_iw_j+\sum_j w_j A_j .
\]
The first sum bounds core--core crossings and the second bounds core--noncore crossings. Take $I$ to be the rows falling short of their own bound $o_j$. Integrality costs at least $w_j$ per such row, independently of other deficits. Adding the residual $B$ proves the inequality. This argument uses the given drawing, so it also decodes its coordinates without perturbation.

For attainment, perturb a strict realization to avoid unspecified incidences, parallel lines and triple intersections. Enclose all witnesses and line intersections inside a disk. On the chord of row $i$, put $a_i$ at one boundary endpoint and choose $c_i$ near the other, beyond every line intersection. Thus $a_i,c_i$ lie on opposite sides of every external line. Inside the disk place $p_i^\sigma$ near $c_i$ on side $\sigma$ of the row line. Against an external line both direct edges cross and exactly one edge of each literal pair crosses. Against its own line the polarity edge and the prescribed nonincident literals cross. Choose $u_i$ on the chord beyond all required intersections but before its far endpoint. In particular, the own polarity and literal crossings are interior: the relevant endpoints are inside the disk, strictly on opposite sides, and the excluded start $a_i$ is on its boundary. All core pairs and all local maxima are now attained. A generic perturbation preserves these proper crossings.
\end{proof}

For a full table, take all $w_i=B+1$. Then reaching $U$ forces every row to decode, so realizability is equivalent to $\maxrcr(G,w)\ge U$. In particular this recovers the compact reduction from planar halfspace hypergraph recognition~\cite[CG33]{SchaeferCardinalMiltzowPreprint}, with $p+4n$ vertices and $n(2p+4)$ edges. Closed halfplanes and strict signs are equivalent here: move each boundary slightly toward its excluded points, by less than their minimum distance when any exist. All included points are then interior and all excluded points remain outside.

\subsection{Weighted graphs of maximum degree 18}\label{sec:bounded-degree}

\begin{lemma}[Bounded incidence]\label{lem:bounded-incidence}
A strict partial sidedness specification, given by lists of its $n$ lines,
$p$ witnesses and $\gamma$ signs, can be transformed in polynomial time into one of
size $O(n+p+\gamma)$ with at most $12$ signs per row and at most $9$
occurrences per witness. Realizability is equivalent. Each original point
can be read as an output witness and each original line as the join
of two output witnesses.
\end{lemma}
\begin{proof}
Represent each original point by a witness and each line $i$ by four
witnesses $A_i,B_i,P_i^+,P_i^-$. Require the following proper crossings:
\[
 A_iB_i\ \text{with}\ P_i^+P_i^-,
 \qquad A_iB_i\ \text{with}\ vP_i^{-s_i(v)}
 \quad ((i,v)\in\Gamma).
\]
These tests suffice: take the side of $A_iB_i$ containing $P_i^+$ to be positive.
Conversely, in a realization choose references on opposite sides and
endpoints on the line far enough apart to include all the required
intersections strictly between them.

For each witness make a full binary tree with one leaf per use,
keeping the witness itself at the root. A single use needs no copies;
omit the tree for an unused witness. Every nonroot node carries three
witnesses. At each internal node add three rows. Give its own witnesses pattern \texttt{---}, and the three witnesses of \emph{each} child
patterns \texttt{-++}, \texttt{+-+}, \texttt{++-}, respectively. Add three private witnesses with
patterns \texttt{+--}, \texttt{-+-}, \texttt{--+}. We show that these
seven patterns put every parent point inside each child's triangle.

Let $f_1,f_2,f_3$ be affine forms defining the three rows. Their linear parts
are dependent, so some nontrivial combination $\sum_i\lambda_if_i$ is
constant. All $\lambda_i$ are nonzero and have the same sign. Otherwise there is a
sign vector $\sigma$ that agrees with the signs of the nonzero $\lambda_i$
and is neither $+++$ nor $---$. Both $\sigma$ and $-\sigma$ occur as patterns, so
the constant would be both positive and negative. Take all $\lambda_i>0$.
A parent point has pattern \texttt{---}, so the constant is $-\kappa$ for
some $\kappa>0$.

Let $c_1,c_2,c_3$ be the points of one child, where $c_j$ has its minus
sign in row $j$. Put $M_{ij}=-\lambda_if_i(c_j)$. The entries off the
diagonal are negative and every column sums to $\kappa>0$. For such a
matrix, $Mt\ge0$ implies $t\ge0$. Indeed, suppose that
$N=\{j:t_j<0\}$ is nonempty, and add the rows in $N$. The coefficient of
$t_j$ in the sum is at least $\kappa$ for $j\in N$ and at most $0$ for $j\notin N$, so
the sum is negative, a contradiction.

If $\sum_jt_j=0$ and $\sum_jt_jc_j=0$, then $Mt=0$, so $t\ge0$ and
$-t\ge0$, hence $t=0$. Thus $c_1,c_2,c_3$ are not collinear. Write a
parent point as $x=\sum_jt_jc_j$ with $\sum_jt_j=1$. Then
$(Mt)_i=-\lambda_if_i(x)>0$, so $t\ge0$ and $x$ lies in the triangle.

Conversely, choose a small triangle around the parent's points and let the
three rows be its sides, negative inside. Place both children's points just beyond
its vertices; the private witnesses exist in the three indicated cells.

To test a crossing $ab$ with $cd$, use its four designated leaves. Add
one row for each of the six unordered nontrivial bipartitions of
$a,b,c,d$ other than $ab\mid cd$, placing the witnesses of each leaf
on its specified side. Thus the same separations hold for the four
original root points. Four planar points have an affine dependence;
its positive and negative parts, normalized, give intersecting convex
hulls. No coefficient can vanish, as assigning a zero coefficient to
either part would give two nonseparable partitions. Therefore the points
are in general position and the only possible intersection is a proper
crossing of $ab$ and $cd$. Conversely, for a proper crossing the other
six partitions are strictly separable (separate each singleton and the
two pairs of opposite sides of the convex quadrilateral). Fix these
separators first. The finite trees can be built outward from sufficiently
small initial scales to keep every descendant in the required open
neighborhood of its root.

There are $4(n+\gamma)$ uses. A copy row has at most $3+6+3=12$
witnesses and a crossing row at most $4\cdot3=12$. A witness occurs
in at most three incoming rows and either three outgoing rows or six
crossing rows. All sizes and bounds follow.
\end{proof}

\begin{corollary}[Weighted graphs of maximum degree 18]\label{cor:weighted-bounded}
Positive-integer weighted MRCN is $\ER$-complete even for graphs of
maximum degree at most $18$ with weights in $\{1,\ldots,13,W\}$ for
one common integer $W$ with $1\le W\le2601N^2+1$, where $N$ is the number of vertices. On this class there are infinitely many orders
$N$ for which every rational optimum needs $2^{\Omega(N)}$ bits in
some coordinate.
\end{corollary}
\begin{proof}
Apply Lemma~\ref{lem:bounded-incidence} and then
Proposition~\ref{prop:weighted-compact} with every core weight
$W=B+1$, where $B$ is computed from the transformed specification.
Score at least $U$ is equivalent to realizability, giving hardness from
the complete cell signs of simple stretchability. Each center has degree at most $3+12=15$, each
polarity vertex at most $2+12=14$, each witness at most $2\cdot9=18$,
and each leaf has degree one. Noncore weights are $d_i+1\le13$ or one. If the transformed specification has $n$ rows, then $\gamma\le12n$ and $N\ge4n$, so
\[
 W=\binom{4\gamma+3n}2+1\le(51n)^2+1\le2601N^2+1 .
\]

For membership, first test the class. Check that the input encodes a simple graph with positive integer weights. Compute the degrees of the vertices that occur in edges, and check that they are at most $18$. Check that all weights above $13$ are equal and at most $2601N^2+1$; if there are none, $W=1$ will do. Reject the input if a check fails. All this takes polynomial time, even if $N$ is written in binary. Then discard the isolated vertices and weight
the selectors in the threshold sum of Lemma~\ref{lem:mrc-er} by the
edge-weight products, as for Corollary~\ref{cor:weighted}.

For the coordinate claim start instead with the specification of Lemma~\ref{lem:robust-source}. Then $N=\Theta(r)$ and every optimum reaches $U$, so no row fails. By Lemma~\ref{lem:depth-robust} with $t=0$ the DAG contains a path of at least $r$ edges.
The recovered lines pass through pairs of graph vertices, so Lemma~\ref{lem:height-span} applies.
The required span gives $2^{\Omega(r)}$ bits, as claimed.
\end{proof}

\paragraph{Retaining the tolerance at bounded degree.}
One common core weight already tolerates a relative error of $c/N^4$ for some constant $c>0$. To see this, take $W=2B+1$, which also satisfies the bound $2601N^2+1$. A failed row then costs more than the residual $B$ and a further loss of $B$ together, while the optimum is at most $N^2W^2/2=O(N^4B)$.
If we allow different core weights, the weighted bound of Theorem~\ref{thm:coordinates} holds at maximum degree $18$ even for relative error $c/(N^2\log^2 N)$. Apply the incidence reduction to the
binary bypass source with $r$ leaves. We assign each row of the new
specification to a tree node $x$, writing $s_x$ for its number of leaves.
Each node will receive $O(1)$ rows. Moreover failure at $x$ can spoil
only tests assigned within its subtree.

Assign the six rows of each crossing test together. For an ordinary
logical row, assign all its tests to the tree node of its owning
terminal (the head for a comparator), including its reference crossing. For a protected row, assign tests
of ordinary witnesses to their own nodes and all other tests to the
root. Since each node has two terminals with bounded indegree and a
constant number of local witnesses, this assigns $O(1)$ tests per node.

Apart from the constant number of frame witnesses and endpoint and
reference points for protected rows, each point originates at a node
$x$ and occurs only in tests of $x$, its parent, sibling or children:
these are all possible endpoints of incident bypass-graph arcs. Charge
all of this point's copying rows to the parent of $x$, or the root if
$x$ is the root. This costs $O(1)$ rows per node. For each exceptional
point, distribute uses from the root down the bypass tree. At $x$, split
the incoming copy among the individual local uses and one branch for
each child subtree containing uses, using a binary tree of constant
size. Omit empty branches and pass a single copy through without a split
when necessary. Charge the splitting rows to $x$. Thus every crossing
test uses only its own rows and copying rows charged to its node or
ancestors.

In Proposition~\ref{prop:weighted-compact} give rows charged to $x$
core weight $\lceil8B s_x/r\rceil$. At score at least $U-B$, mark
every node charged a failed row. The sum of $s_x$ over marked nodes is
at most $r/4$. The root survives. Discard the subtrees rooted at marked
nodes. Every test assigned outside them still holds on the original
root witnesses. This gives all frame signs and the required signs for
surviving terminals and arcs; signs of discarded ordinary witnesses
against the protected rows are no longer needed. Taking a parent bypass
whenever a child subtree root is marked skips at most $r/2$ leaves.
The surviving path therefore forces $2^{\Omega(r)}$ bits as before.
There are $\Theta(r)$ vertices and edges, $B=\Theta(r^2)$, and
$\Theta(1)$ rows per node (each terminal has its own polarity tests).
Thus the maximum core weight is $O(r^2)$ and their sum is
$\Theta(r^2\log r)$, giving the same relative tolerance.

\subsection{Unweighted graphs of large girth}\label{sec:girth-proof}

We now prove Theorem~\ref{thm:girth}. Parallel paths replace the noncore weights of Proposition~\ref{prop:weighted-compact}, and pendant stars replace the core weights.

\begin{lemma}[Odd paths]\label{lem:odd-path}
Let $\ell$ be a line and $P$ a straight-line path with ends $s,t$ and an odd number $L$ of edges. At most $L-1$ edges of $P$ cross $\ell$ properly, unless all $L$ do. In that case $s$ and $t$ lie strictly on opposite sides of $\ell$.
\end{lemma}
\begin{proof}
An edge crossing $\ell$ properly has its endpoints strictly on opposite sides of $\ell$. If all $L$ edges cross, consecutive vertices of $P$ lie strictly on opposite sides, and $L$ is odd.
\end{proof}

\paragraph{Construction.}
Let $\mathcal A$ be a wiring diagram with $n\ge4$ pseudolines and take the complete cell-sign system of Proposition~\ref{prop:cell-sign-stretchability}. It has $m=1+n+\binom n2$ witnesses and $d_i=m$ signs in each row. Fix an odd $L\ge3$ and start from the graph of Proposition~\ref{prop:weighted-compact}. Replace each direct edge $a_ip_i^\sigma$ by $t_i=m+1$ paths from $a_i$ to $p_i^\sigma$, and every other noncore edge by one path, all with $L$ edges and new interior vertices. These are the $T=\sum_i(2t_i+1+2d_i)=n(4m+3)$ \emph{noncore paths}, with $M=LT$ edges in all. Replace each core $a_iu_i$ by $W=\binom M2+1$ edges from $a_i$ to new leaves, the \emph{candidates} of row $i$. With $A_j$ as in Proposition~\ref{prop:weighted-compact}, the threshold is
\[
 U'=\binom n2W^2+W\sum_j\bigl(A_j+(L-1)T\bigr).
\]
The graph is connected, since every witness has a sign in every row and is therefore joined to every center. It is $2$-degenerate: interior vertices have degree two, leaves degree one, and the remaining vertices are pairwise nonadjacent. A cycle avoids the leaves, so it runs along at least two whole noncore paths. Two of the $t_i\ge2$ parallel paths form a cycle, so the girth is exactly $2L$.

\paragraph{Soundness.}
Fix a straight-line drawing, a candidate $c$ of row $j$ and its support $\ell$. For a noncore path $P_f$ replacing an edge $f$ of the original graph, let $\beta_f=1$ if all $L$ edges of $P_f$ cross $c$, and $\beta_f=0$ otherwise. By Lemma~\ref{lem:odd-path}, $c$ crosses at most $L-1+\beta_f$ edges of $P_f$. If $f$ is incident with $a_j$, the first edge of $P_f$ is adjacent to $c$, so $\beta_f=0$. If $\beta_f=1$, the ends of $f$ lie strictly on opposite sides of $\ell$. The bounds $o_j$ and $h_i$ in the proof of Proposition~\ref{prop:weighted-compact} use only these two properties of crossing edges. There, read ``the core crosses a direct edge'' as ``some copy of it has $\beta_f=1$''. Hence $\sum_f\beta_f\le A_j$, and $c$ crosses at most $A_j+(L-1)T$ noncore edges. Equality forces the own-row count $o_j$. As in that proof, the polarity vertices are then strictly apart and each $q_v$ is strictly opposite $p_j^{-s_j(v)}$, so orienting $\ell$ toward $p_j^+$ reads the row correctly. A candidate that does not decode its row thus loses at least one.

Candidates of one row share a vertex and do not cross. Two rows contribute at most $W^2$ crossing candidate pairs, and the noncore edges cross each other at most $\binom M2<W$ times. A drawing with at least $U'$ crossings therefore has a decoding candidate in every row. Their supports and the witnesses realize the complete cell-sign system, so $\mathcal A$ is stretchable by Proposition~\ref{prop:cell-sign-stretchability}.

\paragraph{Completeness.}
Suppose that $\mathcal A$ is stretchable, and start from the placement in the proof of Proposition~\ref{prop:weighted-compact}. Each $a_i$ is one end of the chord of row $i$, and each $p_i^\sigma$ lies near the other end $b_i$, on side $\sigma$, beyond every line intersection. Let $A_i$ and $C_i$ be small regions of the disk near $a_i$ and near this position. Every other line separates $A_i$ from $C_i$, and both regions meet both sides of line $i$.

\begin{figure}[t]
\centering
\begin{tikzpicture}[scale=0.92,
  vtx/.style={circle,fill,inner sep=1.3pt},
  pth/.style={blue!70!black,thick},
  leaf/.style={gray!70,line width=0.5pt}]
\draw[gray!40] (-0.35,-2.1) arc[start angle=200,end angle=160,radius=6.2];
\draw[gray!40] (12.35,-2.1) arc[start angle=-20,end angle=20,radius=6.2];
\fill[orange!12] (1.3,0) ellipse (1.2 and 1.0);
\fill[orange!12] (10.5,0) ellipse (1.2 and 1.0);
\node[orange!60!black] at (2.3,-1.15) {$A_i$};
\node[orange!60!black] at (9.4,-1.1) {$C_i$};
\draw[black!70] (0,0) -- (12,0);
\node[right] at (12,0) {$b_i$};
\draw[dashed,black!60] (5.2,-2.2) -- (6.8,2.2) node[above] {line $j$};
\foreach \y in {-0.07,0,0.07} \draw[leaf] (0,0) -- (11.75,\y);
\node[gray!70!black,below] at (11.3,-0.1) {\small leaves};
\coordinate (s) at (10.1,0.75);
\coordinate (v1) at (1.9,-0.55);
\coordinate (v2) at (11.2,0.35);
\coordinate (v3) at (0.9,-0.7);
\coordinate (v4) at (10.55,0.55);
\coordinate (t) at (7.6,-1.9);
\draw[pth] (s) -- (v1) -- (v2) -- (v3) -- (v4) -- (t);
\foreach \p in {v1,v2,v3,v4} \node[vtx,blue!70!black] at (\p) {};
\node[vtx] at (s) {}; \node[vtx] at (t) {};
\node[above left] at (s) {$s=p_i^{+}$};
\node[below] at (t) {$t=q_v$};
\node[below=1pt,xshift=-6pt] at (v1) {\small $v_1$};
\node[below left=-1pt] at (v3) {\small $v_3$};
\node[right] at (v2) {\small $v_2$};
\node[above right=-1pt] at (v4) {\small $v_4$};
\node[vtx] at (0,0) {}; \node[left] at (0,0) {$a_i$};
\end{tikzpicture}
\caption{Placing one noncore path, here with $L=5$, a reader $q_vp_i^{+}$. The interior vertices alternate between the regions $A_i$ and $C_i$ and between the two sides of line $i$; $v_4$ lies next to $s$. The first four edges cross every other line, such as line $j$, and line $i$. The last edge crosses a line exactly when the original edge $sq_v$ does. The candidates of row $i$ run from $a_i$ almost to $b_i$, so they meet all these crossings.}
\label{fig:girth-zigzag}
\end{figure}
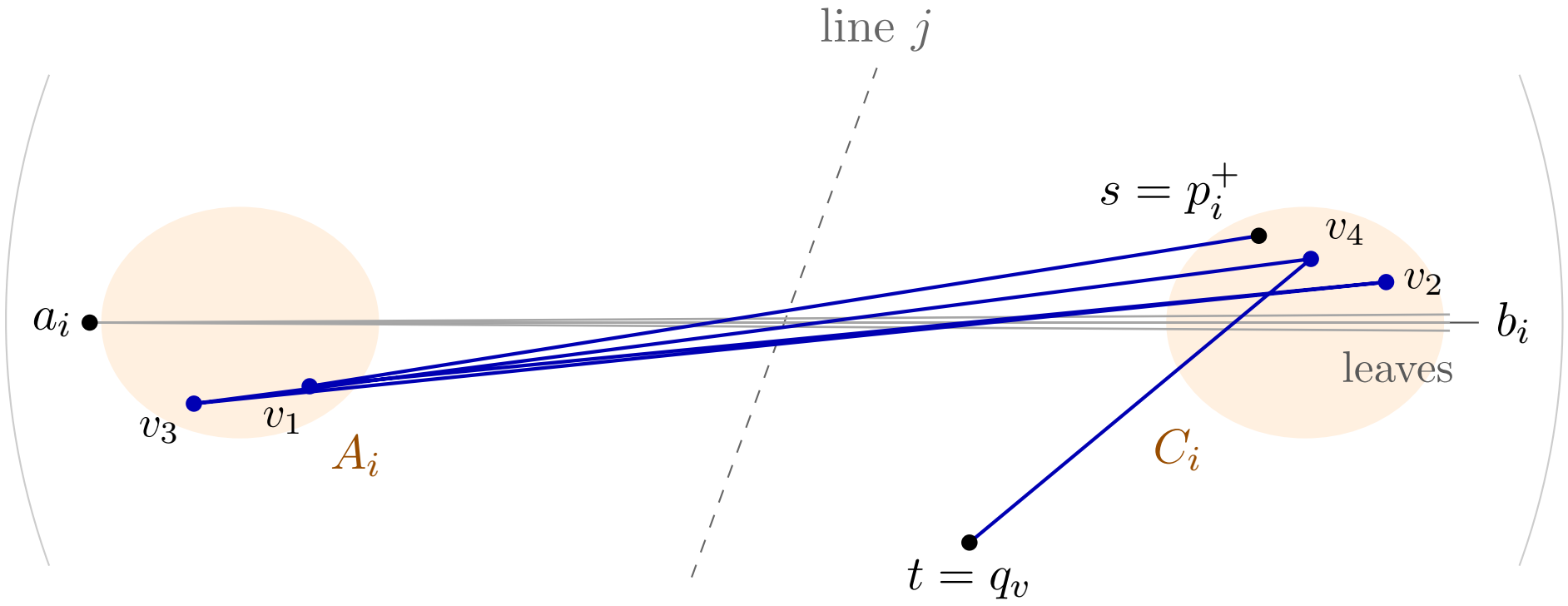

Each noncore path (Figure~\ref{fig:girth-zigzag}) has an end $s\in\{a_i,p_i^+,p_i^-\}$ for some $i$, lying in $A_i$ or $C_i$, and another end $t$. Take $s=a_i$ whenever $a_i$ is an end of the path. Place its interior vertices $v_1,\dots,v_{L-1}$ alternately in the other region and in the region of $s$. Put $v_{L-1}$ so close to $s$ that, among the lines other than line $i$, $v_{L-1}t$ is strictly separated by exactly the same lines as $st$. Choose the sides of line $i$ alternately, with $v_{L-1}$ opposite $t$. This is consistent at $v_0=s$: either $s=a_i$ lies on line $i$, or the original edge is the polarity edge or a reader $q_vp_i^{-s_i(v)}$, whose ends lie strictly on opposite sides of line $i$. Now each of the first $L-1$ edges has its ends strictly on opposite sides of every line, except the first edge when $s=a_i$, which is adjacent to the candidates of row $i$. The last edge has its ends strictly on opposite sides of line $i$ and is separated by the other lines exactly as $st$.

Next choose $u_i$ so close to $b_i$ that every intersection of an edge with line $i$ inside the disk lies between $a_i$ and $u_i$. Replace $u_i$ by $W$ leaves within a small radius. Each choice was made after the earlier ones, within the open set where all strict conditions already imposed still hold, and a final generic perturbation is chosen within that set as well. Each candidate of row $j$ now crosses $L$ edges of every path whose original edge contributes to $A_j$ in Proposition~\ref{prop:weighted-compact}, and $L-1$ edges of every other path. Candidates of different rows cross. Hence the score is at least $U'$.

\paragraph{Size and girth.}
For $n\ge4$, $T=n(2n^2+2n+7)\le3n^3$. Hence the number of vertices is
\[
 N=m+3n+nW+(L-1)T\le nL^2T^2\le9L^2n^7.
\]
Given rational $\varepsilon>0$, let $L$ be the least odd integer with $L\ge3$ and $L\ge(2n^{7/2})^{1/(2\varepsilon)}$, and also $L\ge g$ for the second statement. This is polynomial in $n$. The girth is $2L$. If $\varepsilon\ge1/2$, then $N^{1/2-\varepsilon}\le1<2L$. Otherwise
\[
 N^{1/2-\varepsilon}\le(9L^2n^7)^{1/2-\varepsilon}\le3L^{1-2\varepsilon}n^{7/2}\le2L.
\]
Every simple arrangement of at most three pseudolines is stretchable. For such inputs output an odd cycle $C_k$ with $k\ge\max(5,g)$ and threshold $0$. For malformed inputs output the same cycle with threshold $\binom k2+1$. A cycle has girth equal to its order, so it lies in both classes. Hardness for a real $\varepsilon>0$ follows by running this reduction for a rational $\varepsilon'\in(0,\varepsilon]$, since $N^{1/2-\varepsilon'}\ge N^{1/2-\varepsilon}$.

\paragraph{Membership.}
Membership in $\ER$ follows from Lemma~\ref{lem:mrc-er} once the class is decidable in polynomial time. Connectivity is checked first. It gives $N\le|E|+1$, so $N$ is polynomial in the input length even if it is written in binary. Degeneracy and the girth $\gamma$ are then computable in polynomial time. A graph without a cycle has infinite girth, so the girth condition holds. Write $\varepsilon=a/b$ with positive integers $a,b$. Then $\gamma\ge N^{1/2-\varepsilon}$ if and only if $\gamma^{2b}\ge N^{b-2a}$, which holds trivially if $2a\ge b$. This is a comparison of integers with polynomially many bits. For a noncomputable real $\varepsilon$ the class can be undecidable, which is why the theorem asks for rational $\varepsilon$.

\section{The nonstretchable arrangement for the separation: proof and data}\label{sec:ringel-data}

We give all data needed for Lemma~\ref{lem:obstruction}. In Carroll's labeling~\cite{CarrollRingelData,Carroll2007} of Ringel's example let $\chi(0,i,j)=+$ for $1\le i<j\le8$. On increasing triples of $[8]$ the negative signs are
\[
\begin{gathered}
123,124,125,126,128,156,158,178,278,356,\\
358,378,456,457,458,467,468,478,578,678;
\end{gathered}
\]
the others are positive. Extend by alternation. The three products of Corollary~\ref{cor:np} contain both signs on every ordered five-tuple. Thus this is a uniform rank-three chirotope and has a projective pseudoline representation~\cite{BjornerEtAl1999}. For the affine cells, prepend $+$ to an eight-string and multiply its entries on each $a<b<c<d$ by the respective entries of
$(\chi(b,c,d),-\chi(a,c,d),\chi(a,b,d),-\chi(a,b,c))$.
Both signs must occur in each product vector; this is the circuit orthogonality test for topes. It holds for both reference strings and for the following extensions, in the order of Section~\ref{sec:separation}:
\begin{center}\ttfamily
-------+\quad --++++++\quad -+---+++\quad -+--+-+-\quad +-----+-\\
++-+++++\quad +++---+-\quad +++-+-++\quad +++-++--\quad ++++----
\end{center}

\paragraph{Why the partial strings force the signs.}
Suppose the lines were straight. Take the direction from $M$ to $P$ as vertical, so every positive halfplane lies above its line $y=m_i x+b_i$. Perturb generically preserving the strict signs. Denote the crossing abscissae by $x_{ij}$. Here are two short closure computations; only explicitly prescribed entries of the ten strings may be used.

\begin{enumerate}[leftmargin=*,itemsep=2pt]
\item If both \texttt{+-+} and \texttt{-+-} occur on distinct columns $i,j,k$, taken in any order, line $j$ is above both other lines somewhere and below both elsewhere. Thus $m_j$ cannot be between $m_i$ and $m_k$: the two differences would have opposite slopes. Start with $m_1<m_8$ by horizontal reflection. For each such triple transfer the comparison of $m_i$ with $m_j$ to that of $m_k$ with $m_j$, and conversely. Closing under transitivity and repeating gives all $28$ comparisons $m_i<m_j$ for $i<j$.
\item For $i<j<k$, the abscissa $x_{ik}$ is a strict weighted average of $x_{ij},x_{jk}$ with weights $m_j-m_i,m_k-m_j$. A prescribed \texttt{+-+} gives $x_{ij}<x_{jk}$; \texttt{-+-} gives the reverse. Close these comparisons under transitivity, and whenever any two of $x_{ij},x_{ik},x_{jk}$ are ordered, insert the entire order with $x_{ik}$ in the middle. Repeating to stability orders all $56$ triples. The ones with $x_{ij}>x_{jk}$ are exactly the twenty listed above.
\end{enumerate}
Indeed the determinant of rows $(-m_i,1,-b_i),(-m_j,1,-b_j),(-m_k,1,-b_k)$ has sign $\operatorname{sgn}(x_{jk}-x_{ij})$. Row $0=(0,0,1)$ gives the asserted signs at infinity.

\paragraph{A direct contradiction.}
Write $ijk$ for the absolute determinant of rows $i,j,k$, and $a\cdot b$ for the product of two such brackets. In each row below the first product equals the \emph{sum} of the other two by the three-term Grassmann--Pl\"ucker identity with the signs just forced. This is a biquadratic final-polynomial certificate~\cite{BokowskiRichterSturmfels1990}.
\[
\begin{array}{ccc@{\qquad}ccc}
124\cdot167&126\cdot147&127\cdot146 &036\cdot268&068\cdot236&026\cdot368\\
034\cdot236&036\cdot234&023\cdot346 &126\cdot568&156\cdot268&168\cdot256\\
048\cdot345&034\cdot458&045\cdot348 &147\cdot678&167\cdot478&178\cdot467\\
145\cdot234&124\cdot345&134\cdot245 &068\cdot478&048\cdot678&078\cdot468\\
156\cdot458&145\cdot568&158\cdot456 &&&
\end{array}
\]
Read the left and right groups of three columns separately. Each first product strictly exceeds the second, but multiplying all nine comparisons cancels every factor, a contradiction.

\paragraph{Reproduction.}
Use labels $0,1$ for $P,M$, $2,\ldots,11$ for the ten patterns, and consecutive blocks of $144$ labels from $12$ onward for rows $1$ through $8$. Split each into two consecutive classes of $72$, with the first and last labels of each class as minus and plus ports. The script \texttt{scripts/certificate.py} in our repository (Section~\ref{sec:intro}) checks the signs, closures, bracket identities and graph counts and exports the edge list.

\section{NP-hardness of MaxCut on cubic graphs: reduction from 3SAT}\label{sec:cubic-gadget}

MaxCut on cubic graphs is known to be APX-complete~\cite[Theorem~4.2 and p.~133]{AlimontiKann2000}. For $3$-regular graphs Berman and Karpinski~\cite[Theorem~10]{BermanKarpinski2001} also state a gap between two thresholds, with randomized reductions. We include a short direct reduction from \textsc{3SAT} because it is deterministic and gives exactly what we need. Applied to the formulas of the known gap theorem for \textsc{3SAT}, it produces simple cubic graphs whose maximum cut contains either exactly $\tfrac{23}{24}$ of the edges or fewer by at least a fixed fraction of all edges. With this gap, the single reduction in Section~\ref{sec:np} gives both the NP-hardness and the hardness of approximation in Theorem~\ref{thm:npcomplete}. It also shows that approximating just the value of any of the three optima within some fixed factor is NP-hard, even when no drawing has to be returned.

\begin{lemma}[From \textsc{3SAT} to cubic MaxCut]\label{lem:sat-cubic}
Let $\Phi$ be a list of $n\ge1$ clauses with three literals each, in which no variable occurs more than $b$ times. In polynomial time we can construct a simple cubic graph $G$ with $64n$ vertices and $96n$ edges such that
\begin{enumerate}[label=(\roman*),nosep]
\item $\operatorname{mc}(G)\le92n$, with equality if and only if $\Phi$ is satisfiable;
\item if some cut of $G$ has $92n-D$ edges, then some assignment violates at most $3bD$ clauses.
\end{enumerate}
\end{lemma}
\begin{proof}
\emph{Construction.} For each of the $3n$ occurrences $o$ of variables, take two paths $p_o^0p_o^1p_o^2p_o^3$ and $r_o^0r_o^1r_o^2r_o^3$. Order the occurrences of each variable cyclically. If $o'$ follows $o$, add the edges $p_o^3p_{o'}^0$ and $r_o^3r_{o'}^0$. A variable with one occurrence has $o'=o$. For each clause, let $1,2,3$ be its three occurrences. Add eight vertices $x_1,x_2,x_3,y,y',z_0,z_1,z_2$, the two triangles $x_1x_2y$ and $y'x_3z_0$, and the edges
\[
 yy',\quad z_0z_1,\quad z_1z_2,\quad z_1r_1^0,\quad z_2r_2^1,\quad z_2r_3^1 .
\]
Finally join $x_i$ to $p_i^0$ if the $i$th literal is a variable, and to $p_i^1$ if it is a negated variable. The resulting graph is simple. Each clause accounts for $32$ vertices and $39$ edges, where an edge between two occurrences is assigned to the clause of $o$. All degrees are three, except that each occurrence has six vertices of degree two, namely three on each of its paths. Take two copies of this graph and join the two copies of every vertex of degree two. This gives $G$, with $2\cdot39+18=96$ edges for each clause.

\emph{Upper bound.} The triangles are edge-disjoint, there are four for each clause, and a cut misses an edge of every triangle. So at most $92$ of the $96$ edges of a clause are cut. Call the clause \emph{full} if exactly $92$ are cut. Then exactly one edge of each of its triangles is uncut, and all its other edges are cut. Describe a cut by colors $0,1$ on the vertices, taken modulo two.

\emph{From an assignment to a cut.} Suppose that an assignment with values in $\{0,1\}$ satisfies $\Phi$. In the first copy, give $p_o^i$ the color $\alpha+i$, where $\alpha$ is the value of the variable of $o$, and give $r_o^i$ the color $1+i$. In each clause give $z_0,z_1,z_2$ the colors $1,0,1$ and let $x_i$ differ from its neighbor on $p_i$. Then $x_i$ has color $0$ exactly when the $i$th literal is true. Give $y$ the color $0$ if $x_1,x_2$ both have color $1$, and otherwise the color $1$. Let $y'$ have the other color. The triangle $x_1x_2y$ has both colors. So does $y'x_3z_0$: if $y'$ has color $1$, the first two literals are false, so the third is true and $x_3$ has color $0$. All edges outside the triangles are cut. Reverse all colors in the second copy. Then the edges between the copies are cut as well, and every clause is full.

\emph{From a cut to an assignment.} Fix a cut and consider the first copy only. Say that an occurrence $o$ has value $1$ if $p_o^0$ and $r_o^0$ have the same color, and value $0$ otherwise. If the clause of $o$ is full, the four edges from $p_o^0$ along the path to $p_{o'}^0$ are cut, and so are those from $r_o^0$ to $r_{o'}^0$. Hence $o$ and $o'$ have the same value.

A full clause has a true literal under the values of its own occurrences. Indeed, the cut edges at $z_0,z_1,z_2$ and the edges $r_2^0r_2^1$ and $r_3^0r_3^1$ show that $z_0,r_1^0,r_2^0,r_3^0$ have the same color. We may assume that it is $1$. Then $x_i$ has color $1$ exactly when the $i$th literal is false. If all three were false, the first triangle would force color $0$ on $y$. Then $y'$ would have color $1$, and the triangle $y'x_3z_0$ would have only one color, a contradiction.

Give each variable the value of one of its occurrences. If all clauses that contain a variable are full, then all its occurrences have the same value. Therefore a clause is satisfied whenever every clause that shares a variable with it, including itself, is full. If the cut has $92n-D$ edges, at most $D$ clauses are not full. Each of them shares a variable with at most $3b$ clauses, so at most $3bD$ clauses are violated. This proves~(ii), and the case $D=0$ gives the remaining direction of~(i).
\end{proof}

\end{document}